\documentclass[reqno,11pt]{article}
\usepackage{mathrsfs}
\usepackage{amssymb}
\usepackage{amsthm}
\usepackage{amsmath}
\usepackage{amsfonts}
\usepackage{mathtools}
\usepackage{enumerate}
\usepackage{bm}

\usepackage{graphicx}

\usepackage{bbm}
\usepackage{mathrsfs}
\usepackage{amssymb}
\usepackage[thicklines]{cancel}

\UseRawInputEncoding

\usepackage[usenames,dvipsnames]{xcolor}
\usepackage{soul}

\usepackage{txfonts}

\usepackage{psfrag}
\usepackage[numbers,sort&compress]{natbib}
\usepackage{setspace,color,wrapfig}
\usepackage[colorlinks,linkcolor=blue,citecolor=cyan]{hyperref}

\numberwithin{equation}{section}
\newtheorem{theorem}{Theorem}[section]
\newtheorem{lemma}[theorem]{Lemma}
\newtheorem{corollary}[theorem]{Corollary}
\newtheorem{proposition}[theorem]{Proposition}
\newtheorem{problem}[theorem]{Problem}
\theoremstyle{definition}
\newtheorem{definition}[theorem]{Definition}

\newtheorem{remark}[theorem]{Remark}
\theoremstyle{remark}

\begin{document}
\title{ Structural stability of subsonic flows with self-gravitation   in     three-dimensional cylinders }
\author{
Zihao Zhang\thanks{School of Mathematics, Jilin University, Changchun, Jilin Province, China, 130012. Email: zhangzihao@jlu.edu.cn}}
\date{}
\maketitle
\newcommand{\de}{{\mathrm{d}}}
\def\div{{\rm div\,}}
\def\curl{{\rm curl\,}}
\def\om{\omega}
\def\th{\theta}
\def\la{\lambda}
\newcommand{\ro}{{\rm rot}}
\newcommand{\sr}{{\rm supp}}
\newcommand{\sa}{{\rm sup}}
\newcommand{\va}{{\varphi}}
\newcommand{\me}{\mathcal{M}}
\newcommand{\ml}{\mathcal{V}}
\newcommand{\Md}{\mathcal{D}}
\newcommand{\mg}{\mathcal{G}}
\newcommand{\mh}{\mathcal{H}}
\newcommand{\mf}{\mathcal{F}}
\newcommand{\ms}{\mathcal{S}}
\newcommand{\mt}{\mathcal{T}}
\newcommand{\mn}{\mathcal{N}}
\newcommand{\mb}{\mathcal{P}}
\newcommand{\mm}{\mathcal{B}}
\newcommand{\mj}{\mathcal{J}}
\newcommand{\mk}{\mathcal{K}}
\newcommand{\my}{\mathcal{U}}
\newcommand{\mw}{\mathcal{W}}
\newcommand{\mq}{\mathcal{Q}}
\newcommand{\ma}{\mathcal{L}}
\newcommand{\mc}{\mathcal{C}}
\newcommand{\mi}{\mathcal{I}}
\newcommand{\n}{\nabla}
\newcommand{\e}{\tilde}
\newcommand{\m}{\Omega}
\newcommand{\h}{\hat}
\newcommand{\x}{\bar}
 \newcommand{\q}{{\rm R}}
\newcommand{\p}{{\partial}}
\newcommand{\z}{{\varepsilon}}
\renewcommand\figurename{\scriptsize Fig}
\pagestyle{myheadings} \markboth{\hfill Three-dimensional subsonic flows with self-gravitation \hfill}{\hfill Three-dimensional subsonic flows with self-gravitation \hfill}\maketitle
\begin{abstract}
 This paper concerns the structural stability of subsonic flows with self-gravitation   in   cylinders. On the one hand, we establish the existence and uniqueness of three-dimensional subsonic flows with nonzero  vorticity for the steady  self-gravitating Euler-Poisson system in a   cylinder with an arbitrary cross section. On  the other hand, we prove the   unique existence of three-dimensional axisymmetric  subsonic flows with nonzero  swirl velocity and vorticity for the  steady self-gravitating Euler-Poisson system in  a circular  cylinder. The solution shares the same regularity
for the velocity,  the pressure,  the entropy  and  the gravitational potential. The
Euler-Poisson system for self-gravitating flows is a hyperbolic-elliptic mixed nonlinear system. In terms of the deformation tensor and vorticity,
the steady Euler-Poisson system   	can be reformulated as a deformation-curl-Poisson
system and three transport equations.   One of  the crucial ingredients of
the analysis in a   cylinder with an arbitrary cross section  is to establish
precise estimates for the mixed terms in the   linearized elliptic system, which is essential for obtaining the basic energy
estimate. Another one is to utilize  the method of separation of variables to  derive higher-order weighted Sobolev estimates for the
linearized elliptic system. For axisymmetric flows with swirl, the main difficulty  is the  singularity along the
symmetric axis. We reformulate the associated linearized problem in higher-dimensional domains to remove this singularity and derive the delicate estimates to  establish the  structural  stability of subsonic  axisymmetric flows with self-gravitation.
\end{abstract}
\begin{center}
\begin{minipage}{5.5in}
\end{minipage}
\end{center}
\tableofcontents
\section{Introduction and  main results }\noindent
\par  The motion of    self-gravitating flows
can be described  by the following  Euler-Poisson system:
\begin{equation}\label{1-1-ep}
\begin{cases}
\begin{aligned}
&\rho_t+\mathrm{div}(\rho \mathbf{u})=0,\\
&(\rho\mathbf{u})_t+\mathrm{div}(\rho \mathbf{u}\otimes\mathbf{u})+\n P=-\rho \nabla\Phi,\\
&(\rho\mathcal{E})_t+\mathrm{div}(\rho\mathcal{E}\mathbf{u}+P\mathbf{u})=-\rho\mathbf{u}\cdot \nabla\Phi,\\
&\Delta\Phi=\rho,
\end{aligned}
\end{cases}
\end{equation}
  where $\rho$, ${\bf u}$, $P $, $ \mathcal{E}$ and $\Phi$ represent the  density, the
 velocity,   the pressure, the total energy and the gravitational  potential, respectively.  The system \eqref{1-1-ep} is closed with  aid of  the definition of specific total energy and the equation of state
\begin{equation*}
\mathcal{E}=\frac{|{\bf u}|^2}{2}+\mathfrak{e} \quad \text{and}\quad P=P(\rho, \mathfrak{e}),
\end{equation*}
where $\mathfrak{e}$ is the internal energy.
 For  ideal polytropic gas, the total energy and the pressure are given by
\begin{equation*}
  \mathcal{E}=\frac1 2|{\bf u}|^2+\frac{  e^S\rho^{\gamma-1}}{\gamma-1}
\quad{\rm {and}}\quad P(\rho,S)= e^{S}\rho^{\gamma},
\end{equation*}
where $S$ is  the entropy and $ \gamma> 1 $ is the adiabatic exponent.
\par The Euler-Poisson system stands as one of the fundamental hydrodynamical models to describe the motion of compressible
fluids under a self-consistent gravitational field. Owing to the strong hyperbolicity and nonlinearity, the smooth solutions of
\eqref{1-1} may break down in a finite time, see \cite{MT92,WD99}. Consequently,  two important classes
of stationary solutions of \eqref{1-1} have attracted significant interest. The first is the  rotating star solutions which  represent a star undergoing rotation about an axis with prescribed angular momentum or angular velocity. The author in \cite{Li91} established the  existence of the solution if the angular velocity is less than certain constant.  In \cite{LS04}, the authors proved that the radius of a rotating spherically symmetric star, with given constant angular velocity and constant entropy, is uniformly bounded independent of the central density.    The nonlinear
dynamical stability of rotating star solutions was established via the  variational method  in \cite{LS08,LS09}.  The second  is the  non-rotating star solutions which   represent a  stationary spherical symmetric configuration with a zero velocity
field.  The author in  \cite{LS97} proved the linear stability of  stationary solutions for gaseous stars   in spherically symmetric motions. Furthermore, the  conditional nonlinear stability was addressed in \cite{RG03} for various equations of state, and \cite{D02} established the existence of stationary solutions with compactly supported density.
 \par In this paper, we are concerned with the structural stability of  subsonic  flows with self-gravitation in three-dimensional cylinders, which is governed by
 \begin{equation}\label{1-1}
\begin{cases}
\p_{x_1}(\rho u_1)+\p_{x_2}(\rho u_2)+\p_{x_3}(\rho u_3)=0,\\
\p_{x_1}(\rho u_1^2)+\p_{x_2}(\rho u_1u_2)+\p_{x_3}(\rho u_1u_3)+\p_{x_1}P=-\rho\p_{x_1}\Phi,\\
\p_{x_1}(\rho u_1u_2)+\p_{x_2}(\rho u_2^2)+\p_{x_3}(\rho u_2u_3)+\p_{x_2}P=-\rho\p_{x_2}\Phi,\\
\p_{x_1}(\rho u_1u_3)+\p_{x_2}(\rho u_2u_3)+\p_{x_3}(\rho u_3^2)+\p_{x_3}P=-\rho\p_{x_3}\Phi,\\
\mathrm{div}(\rho\mathcal{E}\mathbf{u}+P\mathbf{u})=-\rho{\bf u}\cdot\nabla\Phi,\\
\Delta\Phi=\rho.
\end{cases}
\end{equation}
  We define the pseudo-Bernoulli function $K$  and the Mach number $M $ by
$$K=\frac{1}{2}|{\bf u}|^2+\frac{\gamma e^S\rho^{\gamma-1}}{\gamma-1}+\Phi \ \ {\rm{and}} \ \  M=\frac{|{\bf u}|}{{c(\rho, S)}}, $$
where
$ c(\rho, S)={\sqrt{P_\rho(\rho, S)}}$ is called the local sound speed. The flow is subsonic if $M<1$, sonic if $M=1$,
and supersonic if $M>1$.
\par There have been a few significant progress on  the well-posedness of steady solutions to the  Euler-Poisson system for hydrodynamical model in semiconductor devices and plasmas. The one-dimensional and radially symmetric transonic shock solutions and their structural stability and
dynamical stability  were proved
 in \cite{Luo1,Luo2,Bae7,DLY23}. Furthermore, the authors in \cite{LMZ1, LMZ2} investigated different flow patterns for  one-dimensional  steady Euler-Poisson equations with relaxation effect supplemented with sonic boundary condition. For multi-dimensional steady solutions, the structural stability of subsonic flows with
 large variations for the Euler-Poisson system in nozzles under perturbations of suitable boundary conditions  was proved in \cite{BDX14,BDX16,BW18,WZ26-1,WZ26-2,WS19} by finding a coercive estimate for the linearized second order elliptic system. The authors in \cite{BDXJ21,BP21,DWY23,WZ25-1,WZ26-1} established the structural stability of supersonic solutions for the Euler-Poisson system in bounded domains  under  perturbations of boundary conditions. Recently, the structural stability for one-dimensional smooth transonic flows
with positive acceleration to the steady Euler-Poisson system was proved in \cite{Bae1}.   These works specifically focus on flows influenced
by electrical force, where each particle exerts a repulsive force on all other particles.  For  the self-gravitating Euler-Poisson system, the unique existence  of two-dimensional and three-dimensional axisymmetric subsonic flows
with self-gravitation  was established in  \cite{BDX15,Cao,DLW25,WZ25} via the stream function formulation.   However, there are no works on the well-posedness of three-dimensional subsonic flows
with self-gravitation. Hence a natural question is to
 investigate the existence and stability of  subsonic solutions with nonzero  vorticity for the three-dimensional self-gravitating Euler-Poisson system.
 \par  Our main concern in this paper is  the structural stability of one-dimensional subsonic solutions with self-gravitation  under multi-dimensional perturbations of suitable boundary conditions. We aim to
 establish the  existence and uniqueness  of three-dimensional  subsonic flows with nonzero vorticity  to the full self-gravitating Euler-Poisson system in cylinders.
  \subsection{ One-dimensional subsonic
 flows with      self-gravitation  }\noindent
\par
 We first construct a  class of smooth one-dimensional subsonic
 solutions  to \eqref{1-1}. For a given constant $L>0 $, the background solution is described by
\begin{equation*}
\bar{\bf u}({\textbf x})=(\bar u(x_1),0,0),
 \ \ {\bar\rho}({\textbf x})=\bar\rho(x_1),\ \
 {\bar S}({\textbf x})=\bar S(x_1),\ \
 {\bar\Phi}({\textbf x})=\bar \Phi(x_1), \ \  x_1\in[0, L],
\end{equation*}
which solves the following system:
\begin{eqnarray}\label{1-3}\begin{cases}
\begin{aligned}
&(\bar\rho \bar u)'(x_1)=0,\ \ &x_1\in(0, L),\\
&\bigg(\bar u \bar u'+ \frac{\bar P'}{\bar\rho}\bigg) (x_1)= -\bar G(x_1),\ \ &x_1\in(0, L),\\
&\bar S'(x_1)=0,\ \ &x_1\in(0, L),\\
&\bar G'(x_1)=\bar \rho(x_1), \ \ &x_1\in(0, L),
\end{aligned}
\end{cases}\end{eqnarray}
with the boundary conditions at the entrance $ x_1 = 0 $:
\begin{equation}\label{1-4-b}
\bar\rho(0)=\rho_0,\quad
\bar u(0)=u_{0},\quad
 \bar S(0)=S_0, \quad
\bar G(0)=G_0.
\end{equation}
Here
$$ \bar P(x_1)=(e^{\bar S}\bar \rho^\gamma)(x_1)\ \ {\rm{and}} \ \ \bar G(x_1)=\bar\Phi'(x_1), \ \  x_1\in[0, L].$$
Define $J_0=\rho_0u_{0}$.
Then one has
\begin{equation*}
(\bar\rho\bar u)(x_1)=J_0 \ \ {\rm{and}} \ \
\bar S(x_1) = S_0, \ \  x_1\in[0, L].
\end{equation*}
Hence  \eqref{1-3} can be reduced to the following ODE system for $(\bar \rho, \bar G)$:
\begin{eqnarray}\label{1-4} \begin{cases}
\begin{aligned}
&\bar \rho'(x_1)=\frac{-(\bar \rho\bar  G)(x_1)}{\bar c^2(x_1)-\bar u^2(x_1)},\ \ &x_1\in(0, L),\\
&\bar G'(x_1)=\bar \rho(x_1),\ \ &x_1\in(0, L),\\
\end{aligned}
\end{cases}
\end{eqnarray}
where
\begin{equation*}
\bar c^2(x_1)=\gamma  e^{ S_0} \bar\rho^{\gamma-1}(x_1), \ \  \bar u(x_1)=\frac{J_0}{\bar\rho(x_1)},\  \ x_1\in[0, L].
\end{equation*}
The first
equation in \eqref{1-4} has a singularity at $ \rho =\rho_s $ which is given by
\begin{eqnarray}\label{1-4-sonic}
\rho_s=\bigg(\frac{J_{0}^2}{\gamma e^{S_0}}\bigg)^{\frac{1}{\gamma+1}}. \end{eqnarray}
It is easy to check that the solution $(\bar\rho,\bar  u,  \bar S, \bar G)$ to \eqref{1-3} is {\emph{subsonic}} if and only if $\bar\rho>\rho_s$, {\emph{supersonic}} if and only if $\bar\rho<\rho_s$, and {\emph{sonic}} if and only if $\bar\rho=\rho_s$.
\par We have the following well-posedness, which has been established  in  \cite{BDX15}.
\begin{proposition}
Fix $\gamma>1$.  Given positive constants $\rho_0$, $u_0$, $ S_{0}$ and a constant $ G_{0}\in \mathbb{R}$ satisfying $\rho_{0}>\rho_s$,
{there exists a positive constant $ L_0$ such that
for any fixed $L\in(0, L_0)$}, the initial value problem \eqref{1-4} with
\begin{eqnarray}\label{1-4-p}
(\bar\rho,\bar G)(0)=(\rho_{0},  G_{0})
\end{eqnarray}
has a unique smooth solution $(\bar\rho, \bar G)(x_1)$ on the interval $[0, L]$ satisfying
\begin{eqnarray}\label{1-5-p}
\rho_s<\bar\rho_{\sharp}\leq \bar\rho(x_1) \leq \bar\rho^{\sharp}\ \ {\rm{and}} \ \
\bar c^2(x_1)-\frac{J_{0}^2}{\bar\rho^2(x_1)}\geq \nu_0,\ \ x_1\in [0, L].
\end{eqnarray}
{Here $\bar\rho_{\sharp}$, $\bar\rho^{\sharp}$, and $\nu_0$
are positive constants depending on
$(\gamma,\rho_0,u_0,S_0,G_0,L)$.}
Furthermore,
\begin{eqnarray}\label{1-5-p-lim}
\lim_{x_1 \to \bar L_0^-}
{(\bar\rho,\bar G)}
= (\rho_s, G_s),
\end{eqnarray}
where
$$G_s=\sqrt{2\bigg( e^{S_0} \rho^\gamma_0 + \frac{J^2_0} {\rho_0} - \frac{\gamma+1}{\gamma} \bigg(\frac{{J_0^2}}{ \gamma e^{S_0}}\bigg)^{ - \frac{1}{\gamma+1}} J_0^2\bigg) + G_0^2}.$$
\end{proposition}
Define
\begin{eqnarray}\label{1-5}
\bar P(x_1)=e^{S_0} \bar\rho^{\gamma}(x_1) \ \ {\rm{and}} \ \ \bar\Phi(x_1)= \int_0^{x_1} \bar G(s) \de s, \ \ x_1\in[0,L].
\end{eqnarray}
The one-dimensional solution $(\bar\rho, \bar u,\bar P, \bar\Phi)$ is called the background subsonic  solution associated with the data $(\rho_0,u_0, S_0,  G_0)$. For this background solution, the pseudo-Bernoulli function is given by
$$\bar K(x_1)=\frac{1}{2}\bar u^2(x_1)+\frac{\gamma e^{S_0}\bar\rho^{\gamma-1}(x_1)}{\gamma-1}+\bar\Phi(x_1), \ \ x_1\in[0,L].$$
Then it follows from \eqref{1-3} that
\begin{eqnarray}\label{1-6}
\bar K(x_1)=K_0, \ \ K_0=\frac{1}{2} u_0^2+\frac{\gamma e^{S_0}\rho_0^{\gamma-1}}{\gamma-1}, \ \ x_1\in[0,L].
\end{eqnarray}
\subsection{3-D subsonic    flows with self-gravitation  in  a  cylinder with an arbitrary cross section}\noindent
\par
\begin{figure}
  \centering
  \includegraphics[width=10cm,height=5cm]{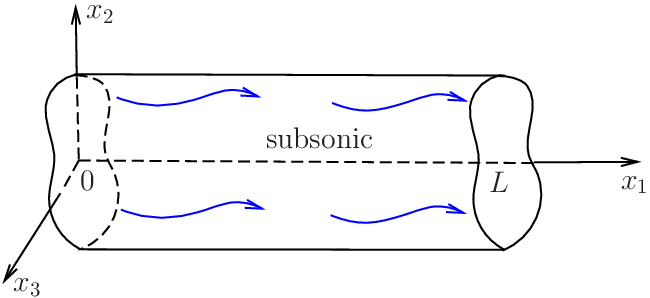}
  \caption{The cylinder with an arbitrary cross section}
  {\color{red}\label{fig:cy2-sub}}
\end{figure}

 Define a three-dimensional cylinder (Fig.~\ref{fig:cy2-sub}) by
\begin{equation}\label{cy1}
\m=\bigg\{{\bf x}=(x_1,x_2,x_3): 0<x_1 <L,\ x'=(x_2,x_3) \in \Md\bigg\},
\end{equation}
where \(\Md \subset \mathbb{R}^2\) is a bounded simply-connected domain with smooth boundary \( \p \Md \). The entrance, nozzle wall, and exit of $\m$ are denoted by
\begin{equation*}
  \Gamma_{0} = \{0\}\times\Md,\quad
    \Gamma_w = (0,L)\times\p\Md,\quad
    \Gamma_{L} = \{L\}\times\Md.
\end{equation*}
 Next, we investigate the following problem.
\begin{problem}\label{pro1}
For given functions $(K_{en},S_{en},u_{2,en},u_{3,en},
\Phi_{en},u_{1,ex},\Phi_{ex})$ sufficiently close to
$(K_0,S_0,0,0,$\\$0,\bar u(L),G(L))$, find a solution
$(\rho,u_1,u_2,u_3,P,\Phi)$
to the steady Euler-Poisson system \eqref{1-1} satisfying the following properties.
\begin{enumerate}[\rm (1)]
\item
$\rho>0$ and $u_1>0$ on $\overline{\m}$.
\item
$(\rho,u_1,u_2,u_3,P,\Phi)$ satisfies the boundary conditions:
\begin{equation}\label{1-c-n}
\begin{cases}
(K,S,u_2,u_3,\Phi)(0,x')
=(K_{en},S_{en},u_{2,en},u_{3,en},\Phi_{en})(x'),
&{\rm{on}}\ \Gamma_0,\\
(u_1,\Phi)(L,x')=(u_{1,ex},\Phi_{ex})(x'),
&{\rm{on}}\ \Gamma_L,\\
(n_2u_2+n_3u_3)(x_1,x')
=(n_2\p_{x_2}\Phi+n_3\p_{x_3}\Phi)(x_1,x')=0,
&{\rm{on}}\ \Gamma_w,
\end{cases}
\end{equation}
where  $(0,n_2,n_3)$ is the unit outer normal to \(\Gamma_w\).
\item
$u_1^2+u_2^2+u_3^2<c^2(\rho,S)$ on $\overline{\m}$,
i.e., the flow corresponding to
$(\rho,u_1,u_2,u_3,P,\Phi)$ is subsonic.
\end{enumerate}
\end{problem}
Before stating the main result,  we introduce the standard and
weighted Sobolev norms, as well as the H\"older norms used below.
For an integer $k\geq 0$, let $H^k(\m)$ be the space of functions
in $L^2(\m)$ whose weak derivatives of order at most $k$ belong
to $L^2(\m)$, equipped with the norm
\begin{equation*}
\|u\|_{H^k(\m)}
:=
\bigg(\sum_{|\beta|\leq k}
\|D^\beta u\|_{L^2(\m)}^2\bigg)^{1/2},
\ \
D^\beta
=\p_{x_1}^{\beta_1}\p_{x_2}^{\beta_2}\p_{x_3}^{\beta_3}.
\end{equation*}
We define $H^k(\Md)$ similarly, using only derivatives with
respect to $x'=(x_2,x_3)$, and denote by $H_0^k(\Md)$ the closure
of $C_c^\infty(\Md)$ in $H^k(\Md)$.
For $0<\varepsilon<1$, let $H^{k+\varepsilon}(\Md)$ be the space
of functions $u\in H^k(\Md)$ for which the following norm is finite:
\begin{equation*}
\|u\|_{H^{k+\varepsilon}(\Md)}
:=
\bigg(
\|u\|_{H^k(\Md)}^2
+
\sum_{|\beta|=k}
\iint_{\Md\times\Md}
\frac{
|D_{x'}^\beta u(x')-D_{x'}^\beta u(y')|^2
}{
|x'-y'|^{2+2\varepsilon}
}
\de x'\de y'
\bigg)^{1/2}.
\end{equation*}
For $0<t\leq L$, set
$\m_t=(0,t)\times\Md
$ and $ \m_L=\m.
$
For an integer $k\geq1$, let $H_*^k(\m)$ be the space of functions
$u\in H^{k-1}(\m)$ such that $u\in H^k(\m_t)$ for every $0<t<L$
and the following norm is finite:
\begin{equation*}
\|u\|_{H_*^k(\m)}
:=
\|u\|_{H^{k-1}(\m)}
+
\sup_{0<d<L}d^{1/2}
\|D^k u\|_{L^2(\m_{L-d})},
\end{equation*}
where
\[
\|D^k u\|_{L^2(\m_t)}
=
\bigg(\sum_{|\beta|=k}
\|D^\beta u\|_{L^2(\m_t)}^2\bigg)^{1/2}.
\]
For $0<\alpha<1$, define the H\"older norms by
\begin{equation*}
\begin{aligned}
\|u\|_{C^k(\overline{\m})}
:=
\sum_{|\beta|\leq k}
\sup_{x\in\overline{\m}}|D^\beta u(x)|,\ \
\|u\|_{C^{k,\alpha}(\overline{\m})}
:=
\|u\|_{C^k(\overline{\m})}
+
\sum_{|\beta|=k}
\sup_{\substack{x,y\in\overline{\m}\\ x\neq y}}
\frac{|D^\beta u(x)-D^\beta u(y)|}{|x-y|^\alpha}.
\end{aligned}
\end{equation*}
Next, the following notation is introduced: a constant is said to depend only on the data if it depends only on
$(\gamma,\rho_0,u_0,S_0,G_0,L,\Md)$.
\par
The first result in this paper states the structural stability of the background subsonic solution under three-dimensional perturbations of suitable boundary conditions on the entrance and exit of the cylinder $\m$, which also yields the existence and uniqueness
of smooth subsonic flows with  nonzero vorticity
to the system \eqref{1-1}.
\begin{theorem}\label{th1}
Let $(\bar\rho,\bar u,\bar P,\bar\Phi)$ be the background subsonic solution associated with the entrance data
$(\rho_0,u_0,S_0,G_0)$.
Suppose that the background solution satisfies
\begin{equation}\label{bck}
\frac{\bar\rho(x_1)L^2}
 {\bar c^2(x_1)-\bar u^2(x_1)}
 \leq1-\delta_{sub},
 \quad x_1\in[0,L],
\end{equation}
for some constant $\delta_{sub}\in(0,1)$.
\par Given boundary data   $(   K_{ en}-K_0,S_{ en}-S_0, u_{2,en}, u_{3,en},\Phi_{ en}, u_{1, ex},\Phi_{ ex})\in \left(H_0^{4}(\Md)\right)^4\times  H^{4}(\Md) \times\left(H^{3}(\Md)\right)^2  $ with $\displaystyle{\min_{x'\in\Md  }u_{1, ex}>0 }$, set
 \begin{equation}\label{1-a}
 \begin{aligned}
\sigma_p
&:=
\|  (K_{ en},S_{ en},u_{2,en}, u_{3,en})-(K_0,S_0,0,0)\|_{H_0^{4}( \Md)} \\
&\quad\ \ +\|\Phi_{en}\|_{ H^{4}(\Md)}+\|(u_{1,ex},\Phi_{ex})-(\bar u(L),\bar \Phi(L))\|_{ H^{3}(\Md)}.
\end{aligned}
\end{equation}
There exist  positive constants $\sigma_0 $ and $\mc_0^\ast$  depending only on the data and $\delta_{sub}$ so that   if
 the boundary data  satisfy
 \begin{equation}\label{1-t-1}
\sigma_p\leq\sigma_0
\end{equation}
and the compatibility conditions
\begin{equation}\label{1-t-2}
 (n_2\p_{x_2}+n_3\p_{x_3})(\Phi_{en},\Delta_{x'}\Phi_{en},u_{1,ex},\Phi_{ex})=0
 \ \ {\rm{on}}\ \ \p\Md,
\end{equation}
then Problem \ref{pro1} has a unique subsonic solution
$(\rho,u_1,u_2,u_3,P,\Phi)\in\bigg(H_\ast^4(\m)\bigg)^6$
with nonzero vorticity, which satisfies
\begin{equation}\label{1-20}
 \|(\rho,u_1,u_2,u_3,P,\Phi)
 -(\bar\rho,\bar u,0,0,\bar P,\bar\Phi)\|_{H_\ast^4(\m)}
 \leq\mc_0^\ast\sigma_p.
\end{equation}
For each $\alpha\in(0,1/2)$ and each $d\in(0,L)$, it follows from \eqref{1-20} that
$(\rho,u_1,u_2,u_3,P,\Phi)
\in\bigg(C^{1,\alpha}(\overline\m)\cap C^{2,\alpha}(\overline{\m_{L-d}})\bigg)^6$ satisfies
\begin{equation}\label{1-20-cc}
 \|(\rho,u_1,u_2,u_3,P,\Phi)
 -(\bar\rho,\bar u,0,0,\bar P,\bar\Phi)\|_{C^{2,\alpha}(\overline{\m_{L-d}})}
 \leq\mc_1^\ast\sigma_p
\end{equation}
for some constant $\mc_1^\ast>0$ depending only on the data and
$(\delta_{sub},d,\alpha)$.
\end{theorem}
\begin{remark}\label{re-sup1}
{\it  Theorem \ref{th1} is the first result on three-dimensional smooth subsonic flows with nonzero vorticity for the steady self-gravitating Euler-Poisson system in a cylinder.}
\end{remark}
\begin{remark}\label{re1}
{\it For the steady Euler--Poisson system modeling flows in
semiconductor devices, the structural stability of
three-dimensional subsonic flows with nonzero vorticity
was studied in \cite{W14,WX19}. It should be noted that
the domains considered in \cite{W14,WX19} are rectangular
cylinders. Thus, the corner singularities near the
intersections of the entrance and the exit with the nozzle
walls can be avoided by the reflection method.
In this paper, we consider a cylinder with an arbitrary
smooth cross section, where the nozzle wall $\Gamma_w$ is
generally non-flat. Consequently, the reflection method
across the nozzle wall is no longer directly applicable.
Inspired by \cite{SS16}, we use separation of variables to
establish higher-order Sobolev regularity near the entrance
and derive weighted Sobolev estimates near the exit, without
imposing additional compatibility conditions at the
intersection of the exit and the nozzle wall.}
\end{remark}
\begin{remark}\label{re2}
{\it The restriction \eqref{bck}  essentially follows from the unique solvability of the linearized  second order elliptic system with mixed boundary conditions. There is a large class of background solutions for which  the condition \eqref{bck} holds. Here several cases are given as follows.
\begin{itemize}
\item[(\rm 1)]
  Given positive constants $\rho_0$, $u_0$, $ S_{0}$ and $ G_{0}\in \mathbb{R}$ satisfying $\rho_{0}>\rho_s$, one can choose $ L $ sufficiently small   so that \eqref{bck} holds.
\item[(\rm 2)] Suppose that $\gamma>2 $ and $ G_{0}\leq 0$. Then
\begin{equation*}
\frac{\bar \rho(x_1)}{\bar c^2(x_1)-\bar u^2(x_1)}=\frac{1}{\gamma e^{S_0}\bar \rho^{\gamma-2}(x_1)-\frac{J_0^2}{\bar \rho(x_1)}}\leq \frac{1}{\gamma e^{S_0} \rho_0^{\gamma-2}-\frac{J_0^2}{ \rho_0}}, \ \ x_1\in[0,L].
\end{equation*}
Note that
\begin{equation*}
\frac{1}{\gamma e^{S_0} \rho_0^{\gamma-2}-\frac{J_0^2}{ \rho_0}}\rightarrow 0,  \ \ {\rm{as}} \ \ \rho_0\rightarrow +\infty.
\end{equation*} Therefore,
the condition \eqref{bck}  can be satisfied  by choosing $\rho_0>\rho_s$ suitably
large.
\end{itemize}}
\end{remark}
\subsection{3-D  axisymmetric subsonic    flows with self-gravitation  in  a circular  cylinder }\noindent
\par
\begin{figure}
  \centering
  \includegraphics[width=10cm,height=5cm]{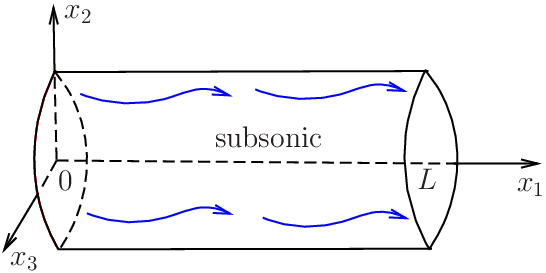}
  \caption{The  circular cylinder }
  \label{fig:circular-cylinder}
\end{figure}

 Define a three-dimensional  cylinder (see Fig.~\ref{fig:circular-cylinder}) by
\begin{equation}\label{cy2}
\mn=\bigg\{{\bf x}=(x_1,x_2,x_3): 0<x_1< L,\ {x_2^2+x_3^2}< 1\bigg\}.
\end{equation}
Introduce the cylindrical coordinates $(x, r, \theta)$:
\begin{equation*}
x = x_1, \quad r = \sqrt{x_2^2 + x_3^2}, \quad \theta = \arctan \frac{x_3}{x_2},
\end{equation*}
Any function $f({\bf x})$ can be represented as $f({\bf x})=f(x,r,\theta)$, and a vector-valued function ${\bf F}({\bf x})$ can be represented as ${\bf F}({\bf x})=F_1(x,r,\theta)\,{\bf e}_x+ F_2(x,r,\theta)\,{\bf e}_r+ F_{3}(x,r,\theta)\,{\bf e}_{\theta}$, where
\begin{equation*}
{\bf e}_x =
\begin{pmatrix}
 1 \\
  0 \\
  0
\end{pmatrix}, \quad
{\bf e}_r =
\begin{pmatrix}
  0 \\
  \cos \th  \\
  \sin \th
\end{pmatrix}, \quad
{\bf e}_{\th } =
\begin{pmatrix}
  0 \\
  - \sin \th  \\
  \cos \th
\end{pmatrix}.
\end{equation*}
We say that a function $f({\bf x})$ is  axisymmetric if its value is independent of $\th$ and that a vector-valued function ${\bf F}= (F_1, F_2, F_{3})$ is axisymmetric  if functions $F_1({\bf x}), F_{2}({\bf x})$ and $F_{3}({\bf x})$ is axisymmetric.
\par Assume that the density, the pressure, the gravitational potential and the velocity are of the form
\begin{equation*}
\begin{aligned}
&\rho({\textbf x})=\rho(x,r),\ P({\textbf x})=P(x,r),\ \Phi({\textbf x})=\Phi(x,r), \\
&{\bf u}({\textbf x})= u(x,r) {\bf e}_{x}+ v(x,r) {\bf e}_{r}+ w(x,r) {\bf e}_{\theta}.
\end{aligned}
\end{equation*}
Then \eqref{1-1} can be  rewritten as
\begin{equation}\label{1-2}
\begin{cases}
\begin{aligned}
&\p_x (r\rho u) + \p_r (r\rho v) =0,\\
&\rho (u\p_x + v \p_r ) u + \p_x P = -\rho \p_x \Phi,\\
&\rho (u\p_x + v\p_r )v - \frac{\rho w^2}{r} + \p_r P=-\rho \p_r \Phi,\\
&\rho (u\p_x + v\p_r )w+ \frac{\rho v w}{r} = 0,\\
&\rho (u\p_x + v \p_r ) K=0,\\
&\bigg(\p_x^2+\p_r^2+\frac1r\p_r\bigg) \Phi = \rho.
\end{aligned}
\end{cases}
\end{equation}
The cylinder
  $\mn $ in the cylindrical coordinates can be written as
\begin{equation*}
\mn=\{(x,r)\in \mathbb{R}^2:0<x<L,\ 0< r<1\}.
\end{equation*}
The entrance and the exit of $\mn $ are defined as
\begin{equation*}
\begin{aligned}
\Gamma_{0}=\{(x,r):   x=0,\ 0< r<1\}, \quad \Gamma_{L}=\{(x,r):   x=L,\ 0< r<1\}.
\end{aligned}
\end{equation*}
The axis and the nozzle wall are denoted by $ \Gamma_a $ and $ \Gamma_w $, i.e.,
\begin{equation}\label{1-9}
\Gamma_a=\{(x,r): 0\leq x \leq L,\  r=0\},\quad
\Gamma_w=\{(x,r): 0\leq x \leq L,\  r=1\}.
\end{equation}
\par Next, we study the following problem.
  \begin{problem}\label{pro2}
For given functions $(  K_{ en},S_{ en}, v_{en}, w_{en},\Phi_{ en}, \Phi_{ ex},u_{ ex})$ sufficiently close to $(K_0,S_0,0,0,0,$\\$\bar \Phi(L),\bar u(L))$, find a solution
$( \rho,u,v,w,P, \Phi)$
 to the  steady axisymmetric   self-gravitating Euler-Poisson system   \eqref{1-2}  satisfying  the following properties.
\begin{enumerate}[ \rm (1)]
 \item
 $\rho>0$ and $   u>0 $ on $ \overline{\mn}$.
 \item $( \rho,u,v,w,P, \Phi) $ satisfies the boundary conditions:
\begin{equation}\label{1-c-n-ax}
\begin{cases}
( K,S, v, w, \Phi)(0,r)=(  K_{en},S_{en},v_{en}, w_{en},\Phi_{en})(r),\ \ &{\rm{on}}\ \ \Gamma_{0},\\
(\Phi,u)(L,r)=(\Phi_{ex},u_{ex})(r), \ \ &{\rm{on}}\ \ \Gamma_{L},\\
v(x,1) = \p_r\Phi(x,1)=0,\ \ &{\rm{on}}\ \ \Gamma_{w}.\\
\end{cases}
\end{equation}
\item $( \rho,u,v,w,P, \Phi) $ satisfies the compatibility conditions:
\begin{equation}\label{1-15-ax}
v(x,0)=w(x,0)=\p_r\Phi(x,0)=0, \ \  x\in[0,L].
\end{equation}
\item
$u^2+v^2+w^2<c^2(\rho,S)$ on $ \overline{\mn}$, i.e., the flow  is subsonic.
\end{enumerate}
\end{problem}
 \par  The second result in this paper states  the structural stability of  the background subsonic solution under axisymmetric
perturbations of suitable boundary conditions on the entrance and exit of the cylinder $\mn$, which also yields existence and uniqueness of axisymmetric subsonic solutions
to \eqref{1-2}.
\begin{theorem}\label{th2}
Let $(\bar\rho, \bar u,  \bar P, \bar\Phi)$ be the background subsonic solution associated with the entrance data $(  \rho_{0},u_0,S_0, G_{0})$. Suppose that the background solution satisfies \eqref{bck}.
\par Fix $ \alpha \in (0,1) $. Given boundary data  $(   K_{ en},S_{ en}, v_{en}, w_{en},\Phi_{ en}, \Phi_{ ex},u_{ ex})\in \left(C^{2,\alpha}([0,1])\right)^7$ with $\displaystyle{\min_{[0,1]  }u_{ex}>0 }$, set
 \begin{equation}\label{1-a-ax}
 \sigma_v
:=
\|  ( K_{ en},S_{ en}, v_{en}, w_{en},\Phi_{ en}, \Phi_{ ex},u_{ ex})-(K_0,S_0,0,0,0,\bar \Phi(L),\bar u(L))\|_{C^{2,\alpha}([0,1])}
.
\end{equation}
There exist  positive constants $\sigma_1 $ and $\mc_2^\ast$  depending only on the data and $(\delta_{sub},\alpha)$  so that   if
the boundary data satisfy
\begin{equation}\label{1-t-1-ax}
\sigma_v\leq \sigma_1,
\end{equation}
and the  compatibility conditions
\begin{equation}\label{1-t-2-ax}
\begin{cases}
K_{en}'(0)=S_{en}'(0)=v_{en}(0)=v_{en}''(0)=w_{en}(0)=w_{en}''(0)=\Phi_{ en}' (0) =\Phi_{ ex}'(0)=u_{ ex}'(0)=0,\\
K_{en}'(1)=S_{en}'(1)=v_{en}(1)=v_{en}''(1)+v_{en}'(1)=w_{en}(1)=\Phi_{ en}' (1) =\Phi_{ ex}'(1)=u_{ ex}'(1)=0,
\end{cases}
\end{equation}
then  Problem  \ref{pro2} has a unique axisymmetric subsonic solution  $(\rho,u,v,w,P,\Phi)\in \left(C^{2,\alpha}(\overline\mn)\right)^6$ with nonzero vorticity  satisfying
\begin{equation}\label{1-20-ax}
\|(\rho,u,v,w,P,\Phi)-(\bar\rho, \bar u,0,0,\bar P,\bar \Phi)\|_{C^{2,\alpha}(\overline\mn)}\leq \mc_2^\ast\sigma_v.
\end{equation}
\end{theorem}
\subsection{Key ideas for the proof}\label{pr}\noindent
\par  Now we give the key ideas for the proof of the main results in
this paper.   The first work of this paper is  to establish the structural stability of one-dimensional subsonic flows with self-gravitation  under three-dimensional perturbations of  boundary conditions in a   cylinder with an arbitrary cross section.  To obtain the well-posedness of three-dimensional  subsonic    flows with  self-gravitation, an effective decomposition of elliptic and hyperbolic modes is crucial for the solvability of the nonlinear
boundary problem. The previous work in \cite{BDX15,Cao,DLW25,WZ25} is based on a stream function formulation to decompose the two-dimensional and three-dimensional axisymmetric self-gravitating Euler-Poisson system    into   a second-order nonlinear elliptic
 system coupled with several transport equations.  However,  in the
 three-dimensional case, such a
stream function formulation is  inapplicable in general. Here we use the deformation-curl decomposition developed in
\cite{WS19,WX19} to separate the hyperbolic and elliptic modes and transform the self-gravitating Euler-Poisson system into three transport equations for the pseudo-Bernoulli quantity, the entropy and the first component of the
vorticity and a deformation-curl-Poisson system for the velocity field and the gravitational potential.
\par  Note that
after linearization, we first solve the div-curl system with normal boundary
conditions, and then introduce a potential function to reduce the deformation-curl-Poisson
system  into { a second-order linear elliptic}
system with mixed boundary conditions.  To get the  well-posedness of the linearized  problem,  the key ingredient  { is to establish an a priori $H^1$ energy estimate}.  For the
self-gravitating flows, we discover that the associated elliptic system {has mixed terms in its bilinear form that do not cancel}. Furthermore,  the linearized   Poisson equation
 contains {a zero-order term with a positive coefficient}.  This is different from the analysis of subsonic Euler-Poisson  flows in semiconductor devices \cite{BDX14,BDX16,BW18,WZ26-1,WZ26-2,WS19}. Therefore, we  establish some precise estimates for the mixed terms  and require the background solution to satisfy \eqref{bck} such that the coercive estimate for the bilinear operator  holds (see {subsection \ref{3-1}}), from which {one gets  a priori $H^1$}
estimate. Based on the $H^1$ estimate,  we derive the {higher-order derivative estimates} for weak solutions.  Since the nozzle wall $\Gamma_w $ is non-flat,  the     method of reflection across it is no longer applicable.  To
overcome this difficulty, {we use the method of  separation of variables to establish higher-order Sobolev
regularity near the entrance and derive weighted Sobolev estimates
near the exit, without imposing additional compatibility conditions
at the intersection of the exit and the nozzle wall.} Furthermore,  an interesting issue that deserves attention is that when using the stream function to reformulate the two-dimensional  self-gravitating Euler-Poisson system, the mixed terms      in the  energy identity of the bilinear operator can be cancelled. However, due to  the positivity of the zero-order coefficient in the Poisson equation, the restriction of the  background solution, similar to \eqref{bck}, is still needed  needed to
ensure coercivity in \cite{BDX15,Cao,DLW25,WZ25}.

   \par The second work of this paper is  to establish the structural stability of one-dimensional subsonic flows with self-gravitation  under {axisymmetric} perturbations of  boundary conditions in a circular   cylinder. For axisymmetric self-gravitating flows with swirl, the main difficulty  is the  singularity along the
symmetric axis.
      With the aid of the good properties of the coefficients for    the associated  linearized elliptic system, we  reformulate  the  problem in three-dimensional spaces to remove the singularity and {obtain an a priori $H^1(\mn)$}
estimate by requiring the background solution to satisfy \eqref{bck}.  Based on the $H^1(\mn)$ estimate,  we  establish the $C^{1,\alpha}(\overline\mn) $ estimate of the weak solution  and the   $ C^{2,\alpha}(\overline\mn) $ estimate can be derived  by  the symmetric extension technique and  {Schauder-type estimates}. Moreover,  the solution shares the same regularity for the velocity, the
pressure, the entropy and the gravitational potential, which is different from \cite{Cao,DLW25,WZ25}.
\par This paper will be arranged as follows.      Section 2 {is devoted to establishing} the structural stability of   the background   subsonic flow under  three-dimensional perturbations of suitable boundary conditions. In Section 3, we prove  the structural stability of the background   subsonic flow under  axisymmetric  perturbations of suitable boundary conditions.

\section{ The stability analysis in the cylinder with an arbitrary cross section }\noindent
\par In this section,  we first utilize  the deformation-curl-Poisson decomposition developed in \cite{WS19} to deal with the hyperbolic-elliptic coupled structure in the  self-gravitating  Euler-Poisson system. Then we establish the structural stability of one-dimensional  smooth  subsonic flows with self-gravitation under  three-dimensional perturbations of suitable boundary conditions.
\subsection{The reformulation of the   self-gravitating Euler-Poisson system}\noindent
\par  The three-dimensional  steady    Euler-Poisson system for self-gravitating  flows  is a hyperbolic-elliptic coupled  system. We decompose the hyperbolic and elliptic modes  in terms of the deformation tensor  and  vorticity.  Within this framework,  the   self-gravitating Euler-Poisson system can be reformulated into three transport equations for the pseudo-Bernoulli quantity, the entropy and the first component of the vorticity and a deformation-curl-Poisson system for the velocity field and the gravitational potential.
\par Firstly,   the pseudo-Bernoulli function and the entropy    are governed by the following transport equations:
\begin{align}\label{2-1}
 &\left(\p_{x_1}+\frac{u_2}{u_1}\p_{x_2} +\frac{u_3}{u_1}\p_{x_3}\right) K =0 , \\\label{2-3}
  &\left(\p_{x_1}+\frac{u_2}{u_1}\p_{x_2} +\frac{u_3}{u_1}\p_{x_3}\right)  S=0 .
  \end{align}
   The vorticity has the form $\text{curl }{\bf u}=(\omega_1,\omega_2,\omega_3)$, where
\begin{equation*}
    \omega_1 = \p_{x_2}u_3 - \p_{x_3}u_2,\; \omega_2 = \p_{x_3}u_1 - \p_{x_1}u_3,\; \omega_3 = \p_{x_1}u_2 - \p_{x_2}u_1.
\end{equation*}
It  follows from the third and fourth equations in \eqref{1-1} that
\begin{equation}\label{om2}
 \begin{cases}
 \begin{aligned}
&\omega_2 = \frac {u_2 \omega_1 + \p_{x_3}K}{u_1}-\frac{K-\Phi-\frac12|{\bf u}|^2}{\gamma u_1} \p_{x_3}S , \\
    &\omega_3 = \frac {u_3 \omega_1 - \p_{x_2} K}{u_1}+\frac{K-\Phi-\frac12|{\bf u}|^2}{\gamma u_1} \p_{x_2}S .\end{aligned}
  \end{cases}
\end{equation}
Note that
\begin{equation}\label{om0}
 \div \curl {\bf u}=\p_{x_1}\omega_1+\p_{x_2}\omega_2+\p_{x_3}\omega_3= 0.
\end{equation}
Substituting \eqref{om2}  into the equation  \eqref{om0} yields that
\begin{equation}\label{om3}
\begin{aligned}
 &\bigg(
	\p_{x_1}+\frac{u_2}{u_1}\p_{x_2}+\frac{u_3}{u_1}\p_{x_3}
	\bigg)\omega_1
	+\bigg(
	\p_{x_2}\bigg(\frac{u_2}{u_1}\bigg)+\p_{x_3}\bigg
(\frac{u_3}{u_1}\bigg)
	\bigg)\omega_1
	+\p_{x_2}\bigg(\frac{1}{u_1}\bigg)\p_{x_3}K
	-\p_{x_3}\bigg(\frac{1}{u_1}\bigg)\p_{x_2}K\\
&-
\p_{x_2}\bigg(\frac{K-\Phi-\frac12|{\bf u}|^2}{\gamma u_1}\bigg)\p_{x_3}S
+\p_{x_3}\bigg(\frac{K-\Phi-\frac12|{\bf u}|^2}{\gamma u_1}\bigg)\p_{x_2}S=0.
\end{aligned}
\end{equation}
\par Next, using the pseudo-Bernoulli quantity, the density can be represented as
\begin{equation}\label{rho1}
\rho = \mh (K, S,\Phi,{\bf u}) = \bigg( \frac {\gamma -1}{\gamma e^S } \bigg)^{\frac 1 {\gamma - 1}} \bigg( K-\Phi - \frac 12 |{\bf u}|^2 \bigg)^{\frac 1 {\gamma -1}}.
\end{equation}
Substituting \eqref{rho1} into the continuity equation yields
 the deformation form of the density
\begin{eqnarray}\nonumber
 \mh (K, S,\Phi,{\bf u})\text{div }{\bf u} + 2 \frac{\partial \mh}{\partial |{\bf u}|^2} (K, S,\Phi,{\bf u}) u_i u_j \partial_i u_j+\frac{\partial \mh}{\partial \Phi}(K, S,\Phi,{\bf u}) {\bf u}\cdot\nabla \Phi=0,
\end{eqnarray}
which can be written as
\begin{eqnarray}\label{rho2}
\sum_{i,j=1}^3 \bigg(\delta_{ij}-\frac{u_i u_j}{c^2(\rho,S)}\bigg)\mathbb{D}_{ij} ({\bf u})-\frac{{\bf u}\cdot\nabla\Phi}{c^2(\rho,S)}=0.
\end{eqnarray}
Here $\mathbb{D}({\bf u})=(\mathbb{D}_{ij}({\bf u}))_{i,j=1}^3= (\frac{\partial_i u_j + \partial_j u_i}{2})_{i,j=1}^3$ is the deformation matrix.
This, together with the vorticity equations and the Poisson equation, gives a deformation-curl-Poisson system:
\begin{equation}\label{dc}
\begin{cases}
\begin{aligned}
&\sum_{i,j=1}^3 \bigg(\delta_{ij}-\frac{u_i u_j}{c^2(\rho,S)}\bigg)\mathbb{D}_{ij} ({\bf u})-\frac{{\bf u}\cdot\nabla\Phi}{c^2(\rho,S)}=0,\\
 &\p_{x_2}u_3 - \p_{x_3}u_2=\omega_1,\\
  &\p_{x_3}u_1 - \p_{x_1}u_3= \omega_2,\\
  & \p_{x_1}u_2 - \p_{x_2}u_1=\omega_3 ,\\
     &\Delta \Phi= \mh (K, S,\Phi,{\bf u}).
   \end{aligned}
\end{cases}
\end{equation}
\begin{lemma}\label{equiv}({\bf Equivalence})
 Assume that  $(\rho, u_1,u_2, u_3,P,\Phi)\in \left(H^1(\m)\right)^5 \times H^{2}(\m) $  defined on the domain $\m$ satisfying  $\rho>0$ and $u_1>0$ in $\m$. Then the following two statements are equivalent:
\begin{enumerate}[\rm(i)]
  \item $(\rho, u_1,u_2, u_3,P,\Phi)$ satisfies the steady self-gravitating Euler-Poisson system \eqref{1-1} in $\m$;
  \item $(u_1,u_2, u_3, K,S,\Phi)$ satisfies the equations \eqref{2-1}, \eqref{2-3},  and \eqref{dc} in $\m$.
\end{enumerate}
\end{lemma}

 \par Set
\begin{gather*}
(V_1,V_2,V_3) (x_1, x') = (u_1,u_2,u_3) (x_1, x') - (\bar{u}(x_1),0,0), \ \ (x_1, x')\in \m,\\
 (V_4,V_5,V_6) (x_1, x') =(K,S,\Phi) (x_1, x') - (K_0 ,{S}_0,\bar{\Phi}(x_1)), \ \
 (x_1, x')\in \m
.
\end{gather*}
Define the solution space $\mj$  which consists of ${\bf V}=(V_1, \cdots,V_6)\in\left(H_\ast^{4}(\m)\right)^6 $ satisfying the estimate
\begin{equation}\label{3-1-a}
\| {\bf V} \|_{H_\ast^{4}(\m)}:=\bigg(\sum_{i=1}^{6}\| V_i\|_{H_\ast^{4}(\m)}^2\bigg)^{1/2}\le \delta
\end{equation}
and the following compatibility conditions
\begin{equation}\label{3-2}
\begin{cases}
(V_2,V_3,V_4,V_5,V_6)
=(u_{2,en},u_{3,en},K_{en}-K_0,S_{en}-S_0,\Phi_{en}),
 \ \ &{\rm{on}}\ \Gamma_0,\\
(V_1,V_6)=(u_{1,ex}-\bar u(L),
\Phi_{ex}-\bar \Phi(L)),
 \ \ &{\rm{on}} \ \Gamma_L,\\
n_2V_2+n_3V_3
=\p_{x_2}V_3-\p_{x_3}V_2
=(n_2\p_{x_2}+n_3\p_{x_3})V_1
=(n_2\p_{x_2}+n_3\p_{x_3})V_6=0,
\ \ &{\rm{on}}\ \Gamma_w.
\end{cases}
\end{equation}
    where  $\delta$ is a  positive constant to be determined later.
     \par For any given $\hat {{\bf V}}\in \mj$, we will construct an iterative procedure that generates a new ${{\bf V}}\in \mj$, and thus one defines a mapping $\mt$ from $\mj$ to itself by choosing a suitably small positive constant $\delta$.  We first solve the transport equations for $V_4$ and $V_5$  to obtain their expression. Using   the expressions of  $V_4$ and $V_5$, we can  solve the  transport equation the
first component of the vorticity.  Substituting these into \eqref{om2} and \eqref{dc} together with  \eqref{1-c-n}, we derive a deformation-curl-Poisson system for $(V_1, V_2,V_3,V_6)$ with mixed  boundary conditions from
which $(V_1, V_2,V_3,V_6)$ can be solved uniquely. Now we give a detailed derivation of this procedure.
 \subsection{ Solving the    pseudo-Bernoulli quantity and the entropy}\noindent
    \par  The  pseudo-Bernoulli quantity and the entropy  will be determined by the following linearized transport equations:
\begin{equation}\label{3-3}
    \begin{cases}
    \begin{aligned}
       & \p_{x_1}V_4 + \frac{\h{V}_2}{\bar u + \h{V}_1}\p_{x_2}V_4 + \frac{\h{V}_3}{\bar u + \h{V}_1}\p_{x_3}V_4 = 0, \ \ {\rm{in}} \ \ \m,\\
       & V_4(0,x') = K_{en}(x')-K_0,\ \ {\rm{on}} \ \ \Gamma_{0},\\
    \end{aligned}
    \end{cases}
\end{equation}
\begin{equation}\label{3-4}
    \begin{cases}
    \begin{aligned}
       & \p_{x_1}V_5 + \frac{\h{V}_2}{\bar u + \h{V}_1}\p_{x_2}V_5 + \frac{\h{V}_3}{\bar u + \h{V}_1}\p_{x_3}V_5 = 0,\ \ {\rm{in}} \ \ \m,\\
       & V_5(0,x') = S_{en}(x')-S_0,\ \ {\rm{on}} \ \ \Gamma_{0}.\\
    \end{aligned}
    \end{cases}
\end{equation}
To solve \eqref{3-3} and \eqref{3-4}, we first consider the following {transport equation}:
\begin{align}\label{3-5}
    \begin{cases}
        \p_{x_1}f
        + q_2\p_{x_2}f
        + q_3\p_{x_3}f = 0,
        \ \ &{\rm{in}} \ \ \m,\\
        f(0,x') = \eta(x^{\prime}),
        \ \ &{\rm{on}} \ \ \Gamma_{0},\\
    \end{cases}
\end{align}
where
\begin{align*}
q_i(x_1,x')
=\frac{\h{V}_i}{\bar u + \h{V}_1},
\quad i=2,3,\quad (x_1,x')\in\m.
\end{align*}
\par For the problem \eqref{3-5}, we have the following conclusion.
\begin{lemma}\label{proposition3-1}
For given
$(q_2,q_3)\in\left(H_\ast^4({\m})\right)^2$
satisfying $q_2n_2+q_3n_3=0$ on $\Gamma_w$
and $\eta\in H_0^4(\Md)$,
the problem \eqref{3-5} has a unique solution
\[
f\in H_\ast^4({\m})
\cap L^\infty([0,L];H_0^3(\Md))
\]
satisfying
\begin{equation}\label{3-6}
\|f\|_{L^\infty(0,L;H^3(\Md))}
+\|f\|_{H_*^4(\m)}
\leq \mc\left(L,\Md,
\|(q_2,q_3)\|_{H_\ast^4({\m})}\right)\|\eta\|_{H_0^4(\Md)}
\end{equation}
Furthermore,
for almost every $x_1\in[0,L]$,
the first equation in \eqref{3-5} holds as an equality
in $H^3(\Md)$ and
$f|_{x_1=\xi}\in H_0^4(\Md)$
for all $\xi\in[0,L)$.
\end{lemma}
\begin{proof}
By \cite[Lemma~3.2 and Proposition~3.3]{WY24}, there exists a
unique solution
$f\in H^3(\m)\cap L^\infty(0,L;$\\$H_0^3(\Md))$ satisfying
\begin{equation}\label{transport-H3}
\|f\|_{H^3(\m)}
+\|f\|_{L^\infty(0,L;H^3(\Md))}
\leq
\mc\|\eta\|_{H^3(\Md)}.
\end{equation}
where $ \mc$ is a positive constant depending only on $L,$ $\Md$ and $\|(q_2,q_3)\|_{H^3(\m)}$.
Fix $0<d<L$. For $0\leq k\leq4$, differentiating \eqref{3-5} to order $k$ in $x'$, multiplying
each equation by the corresponding derivative of $f$, and
integrating by parts over $\Md$ yield
\[
\begin{aligned}
\frac12\frac{\de}{\de x_1}\|D_{x'}^k f\|_{L^2(\Md)}^2
&\leq
\mc\sum_{i=2}^3\|q_i\|_{H^3(\Md)}
        \|D_{x'}^k f\|_{L^2(\Md)}^2+
\mc\sum_{i=2}^3\sum_{j=1}^k
\big\||D_{x'}^j q_i|\,|D_{x'}^{k-j}\p_{x_i}f|\big\|_{L^2(\Md)}
\|D_{x'}^k f\|_{L^2(\Md)}.
\end{aligned}
\]
For $i=2,3$ and $1\leq j\leq k\leq4$, one can apply H\"older's inequality to obtain that
\[
\big\||D_{x'}^j q_i|\,|D_{x'}^{k-j}\p_{x_i}f|\big\|_{L^2(\Md)}
\leq
\begin{cases}
\|D_{x'}q_i\|_{L^\infty(\Md)}
\|D_{x'}^{k-1}\p_{x_i}f\|_{L^2(\Md)}, & j=1,\\[2pt]
\|D_{x'}^2q_i\|_{L^4(\Md)}
\|D_{x'}^{k-2}\p_{x_i}f\|_{L^4(\Md)}, & j=2,\\[2pt]
\|D_{x'}^3q_i\|_{L^2(\Md)}
\|D_{x'}^{k-3}\p_{x_i}f\|_{L^\infty(\Md)}, & j=3,\\[2pt]
\|D_{x'}^4q_i\|_{L^2(\Md)}
\|\p_{x_i}f\|_{L^\infty(\Md)}, & j=4.
\end{cases}
\]
The Sobolev embeddings $H^1(\Md)\hookrightarrow L^4(\Md)$ and
$H^2(\Md)\hookrightarrow L^\infty(\Md)$ give
\[
\begin{aligned}
&\|D_{x'}q_i\|_{L^\infty(\Md)}
+\|D_{x'}^2q_i\|_{L^4(\Md)}
\leq \mc\|q_i\|_{H^3(\Md)},\ \ \|\p_{x_i}f\|_{L^\infty(\Md)}
\leq \mc\|f\|_{H^3(\Md)},\\
&\|D_{x'}^{k-2}\p_{x_i}f\|_{L^4(\Md)}
\leq \mc\|f\|_{H^k(\Md)}, \ \ 2\leq k\leq4,\ \
\|D_{x'}^{k-3}\p_{x_i}f\|_{L^\infty(\Md)}
\leq \mc\|f\|_{H^k(\Md)}, \ \ 3\leq k\leq4.
\end{aligned}
\]
Summing the above inequalities over $0\leq k\leq4$ yields
\begin{equation}\label{transport-H3-1}
\frac{\de}{\de x_1}\|f\|_{H^4(\Md)}
\leq
\mc\sum_{i=2}^3\|q_i\|_{H^3(\Md)}\|f\|_{H^4(\Md)}
+\mc\sum_{i=2}^3\|q_i\|_{H^4(\Md)}\|f\|_{H^3(\Md)}.
\end{equation}
By \eqref{transport-H3} and the Cauchy-Schwarz inequality, it holds that
\[
\begin{aligned}
\|f\|_{L^\infty(0,L;H^3(\Md))}
\leq \mc\|\eta\|_{H^3(\Md)},\ \
\int_0^L\sum_{i=2}^3\|q_i(x_1,\cdot)\|_{H^3(\Md)}\de x_1
\leq L^{1/2}\sum_{i=2}^3\|q_i\|_{H^3(\m)}.
\end{aligned}
\]
Then Gronwall's inequality gives
\begin{equation}\label{transport-transverse-H4}
\begin{aligned}
\sup_{0\leq x_1\leq L-d}\|f(x_1,\cdot)\|_{H^4(\Md)}
&\leq
\mc\left(
\|\eta\|_{H^4(\Md)}
+\|\eta\|_{H^3(\Md)}
 \int_0^{L-d}\|q(x_1,\cdot)\|_{H^4(\Md)}\de x_1
\right)\\
&\leq
\mc\left(
\|\eta\|_{H^4(\Md)}
+\|\eta\|_{H^3(\Md)}\|q\|_{H^4(\m_{L-d})}
\right).
\end{aligned}
\end{equation}
For $k_1,k_2\geq0$ with $k_1+k_2=3$,  one can  differentiate
$\p_{x_1}f=-\sum_{i=2}^3 q_i\p_{x_i}f$ by
$\p_{x_1}^{k_1}D_{x'}^{k_2}$ to obtain  that
\[
\begin{aligned}
\|\p_{x_1}^{k_1+1}D_{x'}^{k_2}f\|_{L^2(\m_{L-d})}
&\leq
\mc\sum_{i=2}^3\|q_i\|_{L^\infty(\m)}
\|\p_{x_1}^{k_1}D_{x'}^{k_2+1}f\|_{L^2(\m_{L-d})}+
\mc\sum_{i=2}^3\|q_i\|_{H^3(\m)}\|f\|_{H^3(\m)}.
\end{aligned}
\]
Taking $k_1=0,1,2,3$  and using
\eqref{transport-H3}-\eqref{transport-transverse-H4} lead to
\begin{equation}\label{transport-transverse-H45}
\begin{aligned}
\|D^4 f\|_{L^2(\m_{L-d})}
&\leq \mc\bigg(
\sup_{0\leq x_1\leq L-d}\|f(x_1,\cdot)\|_{H^4(\Md)}
+\sum_{i=2}^3\|q_i\|_{H^3(\m)}\|f\|_{H^3(\m)}
\bigg)\\
&\leq \mc\bigg(
\|\eta\|_{H^4(\Md)}
+\|\eta\|_{H^3(\Md)}
 \sum_{i=2}^3\|q_i\|_{H^4(\m_{L-d})}
\bigg).
\end{aligned}
\end{equation}
Multiplying the above inequality by $d^{1/2}$  yields
\[
\sup_{0<d<L}d^{1/2}\|D^4 f\|_{L^2(\m_{L-d})}
\leq
\mc\bigg(1+\sum_{i=2}^3\|q_i\|_{H_*^4(\m)}\bigg)
\|\eta\|_{H^4(\Md)}.
\]
This, together with \eqref{transport-H3}, yields \eqref{3-6}.

\par
Fix $0\leq\xi<L$ and choose $d\in(0,L)$ such that $\xi<L-d$.
Choose $\eta_j\in C_c^\infty(\Md)$ such that
$\eta_j\to\eta$ in $H^4(\Md)$, and let $f_j$ solve
\eqref{3-5} with $\eta$ replaced by $\eta_j$.
Then the argument in the proof of  \cite[Proposition~3.3]{WY24} gives
$\operatorname{supp} f_j(\xi,\cdot)\Subset\Md$
for $ \xi\in[0,L)$.
Together with \eqref{transport-transverse-H4} yields
$f_j(\xi,\cdot)\in H_0^4(\Md)$.
Applying \eqref{transport-transverse-H4} to $f_j-f$ yields
\[
\|f_j(\xi,\cdot)-f(\xi,\cdot)\|_{H^4(\Md)}
\leq C_d\|\eta_j-\eta\|_{H^4(\Md)}
\longrightarrow 0.
\]
Since $H_0^4(\Md)$ is closed in $H^4(\Md)$, we have
$f(\xi,\cdot)\in H_0^4(\Md),
$ for $ \xi\in[0,L)$
Finally, for every $d\in(0,L)$, $f,q_2,q_3\in H^4(\m_{L-d})$.
Thus
\[
\p_{x_1}f\in L^2(0,L-d;H^3(\Md))\ \ {\rm{and}} \ \ q_2\p_{x_2}f+q_3\p_{x_3}f
\in L^2(0,L-d;H^3(\Md)).
\]
Since $d$ is arbitrary, \eqref{3-5} holds in $H^3(\Md)$
for almost every $x_1\in(0,L)$.
\end{proof}

It follows from Lemma \ref{proposition3-1}
that \eqref{3-3} and \eqref{3-4} have a unique solution
$(V_4,V_5)\in\left(H_\ast^4({\m})\right)^2$,
which satisfies
$(V_4,V_5)|_{x_1=\xi}\in\left(H_0^4(\Md)\right)^2$
for all $\xi\in[0,L)$ and
\begin{equation}\label{3-a}
\begin{aligned}
\|(V_4,V_5)\|_{H_\ast^4({\m})}
&\leq
\mc\left(L,\Md,
\bigg\|\bigg(\frac{\h{V}_2}{\bar u + \h{V}_1},\frac{\h{V}_3}{\bar u + \h{V}_1}\bigg)\bigg\|_{H_\ast^4({\m})}\right)
\|(K_{en},S_{en})-(K_0,S_0)\|_{H_0^4(\Md)}\\
&\leq\mc_1^\star
\left(\delta^2+\delta\sigma_p+\sigma_p\right)
\end{aligned}
\end{equation}
for some positive constant $\mc_1^\star$
depending only {on} the data.
\subsection{ Solving the vorticity field}\noindent
\par It follows from \eqref{om3} that $\om_1$ satisfies
\begin{equation}\label{3-13}
\begin{cases}
\begin{aligned}
&\p_{x_1}\om_1
+\frac{\h V_2}{\bar u+\h V_1}\p_{x_2}\om_1
+\frac{\h V_3}{\bar u+\h V_1}\p_{x_3}\om_1
+\mu\om_1
=F_1,
\quad {\rm{in}}\ \m,\\
&\om_1(0,x')
=\left(\partial_{x_2}u_{3,en}
-\partial_{x_3}u_{2,en}\right)(x'),
\quad {\rm{on}}\ \Gamma_0,
\end{aligned}
\end{cases}
\end{equation}
where
\begin{equation*}
\begin{aligned}
\mu(x_1,x')
&=\p_{x_2}\bigg(\frac{\h V_2}{\bar u+\h V_1}\bigg)
+\p_{x_3}\bigg(\frac{\h V_3}{\bar u+\h V_1}\bigg),
\quad (x_1,x')\in\m,\\
F_1(x_1,x')
&=-\p_{x_2}\bigg(\frac{1}{\bar u+\h V_1}\bigg)
  \p_{x_3}V_4
+\p_{x_3}\bigg(\frac{1}{\bar u+\h V_1}\bigg)
  \p_{x_2}V_4\\
&\quad+
\p_{x_2}\bigg(
\frac{K_0+V_4-(\bar\Phi+\h V_6)
-\frac12\left((\h V_1+\bar u)^2+\h V_2^2+\h V_3^2\right)}
{\gamma(\bar u+\h V_1)}
\bigg)\p_{x_3}V_5\\
&\quad-
\p_{x_3}\bigg(
\frac{K_0+V_4-(\bar\Phi+\h V_6)
-\frac12\left((\h V_1+\bar u)^2+\h V_2^2+\h V_3^2\right)}
{\gamma(\bar u+\h V_1)}
\bigg)\p_{x_2}V_5,
\quad (x_1,x')\in\m.
\end{aligned}
\end{equation*}
By Lemma \ref{proposition3-1} and \eqref{transport-transverse-H4},
for every $0<d<L$,
$$
(V_4,V_5)\in
\left(
H_\ast^4(\m)
\cap L^\infty(0,L;H_0^3(\Md))
\cap L^\infty(0,L-d;H_0^4(\Md))
\right)^2,
$$ from which one gets
\[
F_1\in H_\ast^3(\m)
\cap L^2(0,L;H_0^2(\Md))
\cap L^2(0,L-d;H_0^3(\Md)).
\]
\par Similar to \eqref{3-5}, we first consider the following
transport equation:
\begin{align}\label{3-21}
\begin{cases}
\p_{x_1}f+
q_2\p_{x_2}f
+q_3\p_{x_3}f
+\mu f=F_1,
\quad &{\rm{in}}\ \m,\\
f(0,x')=\eta(x'),
\quad &{\rm{on}}\ \Gamma_0.
\end{cases}
\end{align}
\begin{lemma}\label{proposition3-2}
Let $(q_2,q_3)\in\bigg(H_\ast^4(\m)\bigg)^2$ satisfy
$q_2n_2+q_3n_3=0$ on $\Gamma_w$. Assume that
$\mu\in H_\ast^3(\m)$, $\eta\in H_0^3(\Md)$, and
$
F_1\in H_\ast^3(\m)
\cap L^2(0,L;H_0^2(\Md))
\cap L^2(0,L-d;H_0^3(\Md))$
{for every } $0<d<L$.
Then problem \eqref{3-21} has a unique solution
$f\in H_\ast^3(\m)\cap L^\infty(0,L;H_0^2(\Md))$ satisfying
\begin{equation}\label{3-6-vo}
\begin{aligned}
\|f\|_{H_\ast^3(\m)}
+\|f\|_{L^\infty(0,L;H^2(\Md))}
&\leq
\mc\left(
L,\Md,\|(q_2,q_3)\|_{H_\ast^4(\m)},
\|\mu\|_{H_\ast^3(\m)}
\right)
\left(\|F_1\|_{H_\ast^3(\m)}+\|\eta\|_{H^3(\Md)}\right).
\end{aligned}
\end{equation}
Moreover, the transport equation in \eqref{3-21} holds in
$H^2(\Md)$ for almost every $x_1\in(0,L)$, and
$f|_{x_1=\xi}\in H_0^3(\Md)$
for all $\xi\in[0,L)$.
In addition, there holds
$\p_{x_1}f(0,\cdot)\in H_0^2(\Md).
$
\end{lemma}

\begin{proof}
By \cite[Lemma~3.4 and Proposition~3.5]{WY24},
there exists a unique solution
$f\in H^2(\m)\cap L^\infty(0,L;$\\$H_0^2(\Md))$ satisfying
\begin{equation}\label{vorticity-H2}
\|f\|_{H^2(\m)}
+\|f\|_{L^\infty(0,L;H^2(\Md))}
\leq
\mc\left(\|\eta\|_{H^2(\Md)}+\|F_1\|_{H^2(\m)}\right).
\end{equation}
Fix $0<d<L$. Differentiating
\eqref{3-21} in $x'$ up to order three, multiplying each
equation by the corresponding derivative of $f$, and
integrating by parts over $\Md$ yield
\[
\begin{aligned}
\frac{\de}{\de x_1}\|f\|_{H^3(\Md)}
&\leq
\mc\bigg(
\sum_{i=2}^3\|q_i\|_{H^3(\Md)}
+\|\mu\|_{H^2(\Md)}
\bigg)\|f\|_{H^3(\Md)}+
\mc\|\mu\|_{H^3(\Md)}\|f\|_{H^2(\Md)}
+\|F_1\|_{H^3(\Md)}.
\end{aligned}
\]
Note that
\[
\begin{aligned}
&\int_0^{L-d}\bigg(
\sum_{i=2}^3\|q_i(x_1,\cdot)\|_{H^3(\Md)}
+\|\mu(x_1,\cdot)\|_{H^2(\Md)}
\bigg)\de x_1\leq
L^{1/2}\bigg(
\sum_{i=2}^3\|q_i\|_{H^3(\m)}+\|\mu\|_{H^2(\m)}
\bigg).
\end{aligned}
\]
Then one can apply Gronwall's inequality to derive
\begin{equation}\label{vorticity-transverse-H3}
\begin{aligned}
\sup_{0\leq x_1\leq L-d}\|f(x_1,\cdot)\|_{H^3(\Md)}
\leq\mc\bigg(
\|\eta\|_{H^3(\Md)}
+\|F_1\|_{H^3(\m_{L-d})}+\|\mu\|_{H^3(\m_{L-d})}
  \|f\|_{L^\infty(0,L;H^2(\Md))}
\bigg).
\end{aligned}
\end{equation}
For $k_1+k_2=2$, differentiating \eqref{3-21} by
$\p_{x_1}^{k_1}D_{x'}^{k_2}$ yields
\[
\begin{aligned}
\|\p_{x_1}^{k_1+1}D_{x'}^{k_2}f\|_{L^2(\m_{L-d})}
&\leq
\mc\sum_{i=2}^3\|q_i\|_{L^\infty(\m)}
\|\p_{x_1}^{k_1}D_{x'}^{k_2+1}f\|_{L^2(\m_{L-d})}+
\mc\bigg(
\sum_{i=2}^3\|q_i\|_{H^3(\m)}\\
&\quad+\|\mu\|_{H^2(\m)}
\bigg)\|f\|_{H^2(\m)}
+\|F_1\|_{H^2(\m)}.
\end{aligned}
\]
Taking $k_1=0,1,2$  and using
\eqref{vorticity-H2}-\eqref{vorticity-transverse-H3} lead to
\[
\begin{aligned}
\|D^3f\|_{L^2(\m_{L-d})}
\leq\mc\bigg(
&\|\eta\|_{H^3(\Md)}
+\|F_1\|_{H^3(\m_{L-d})}+\|\mu\|_{H^3(\m_{L-d})}
  \|f\|_{L^\infty(0,L;H^2(\Md))}
\bigg).
\end{aligned}
\]
Multiplying the above inequality by $d^{1/2}$  obtains
\[
\sup_{0<d<L}d^{1/2}\|D^3f\|_{L^2(\m_{L-d})}
\leq
\mc\left(\|\eta\|_{H^3(\Md)}+\|F_1\|_{H_\ast^3(\m)}\right).
\]
This,  together with  \eqref{vorticity-H2}, gives \eqref{3-6-vo}.

\par By the approximation argument in the proof
of \cite[Proposition~3.5]{WY24} together with
\eqref{vorticity-transverse-H3},  one has
$f(\xi,\cdot)\in H_0^3(\Md)$ for $0\leq\xi<L-d$.
Since $d$ is arbitrary, this holds for every $0\leq\xi<L$.
Finally,
$F_1\in H^1(0,L-d;H^2(\Md))
\cap L^2(0,L-d;H_0^3(\Md))
$
implies $F_1(0,\cdot)\in H_0^2(\Md)$. Hence \eqref{3-21}
at $x_1=0$ yields
\[
\p_{x_1}f(0,\cdot)
=F_1(0,\cdot)
-q_2(0,\cdot)\p_{x_2}\eta
-q_3(0,\cdot)\p_{x_3}\eta
-\mu(0,\cdot)\eta
\in H_0^2(\Md).
\]
\end{proof}
By {Lemma \ref{proposition3-2}},
\eqref{3-13} has a unique solution
$
\om_1\in H_\ast^3(\m)\cap L^\infty(0,L;H_0^2(\Md))
$
and it satisfies
\begin{equation}\label{3-b-b}
\begin{aligned}
\|\om_1\|_{{H_\ast^3(\m)}}
&\leq
\mc\left(
L,\Md,
\|(q_2,q_3)\|_{{H_\ast^4(\m)}},
\|\mu\|_{{H_\ast^3(\m)}}
\right)
\left(
\|F_1\|_{{H_\ast^3(\m)}}
+\|(u_{2,en},u_{3,en})\|_{H_0^4(\Md)}
\right)\\
&\leq
\mc_2^\star
\left(\delta^2+\delta\sigma_p+\sigma_p\right)
\end{aligned}
\end{equation}
for some positive constant $\mc_2^\star$
depending only on the data.
Furthermore, there holds
\begin{equation}\label{3-b-b-b}
\om_1=0
\quad {\rm{on}}\ \Gamma_w.
\end{equation}
Then it follows from \eqref{om2} that
\begin{equation}\label{3-14-1}
\begin{cases}
\begin{aligned}
\omega_2
&=
\frac{\h V_2\omega_1+\p_{x_3}V_4}
{\bar u+\h V_1}-
\frac{K_0+V_4-(\bar\Phi+\h V_6)
-\frac12\left((\bar u+\h V_1)^2+\h V_2^2+\h V_3^2\right)}
{\gamma(\bar u+\h V_1)}
\p_{x_3}V_5,
\quad {\rm{in}}\ \m,\\
\omega_3
&=
\frac{\h V_3\omega_1-\p_{x_2}V_4}
{\bar u+\h V_1}+
\frac{K_0+V_4-(\bar\Phi+\h V_6)
-\frac12\left((\bar u+\h V_1)^2+\h V_2^2+\h V_3^2\right)}
{\gamma(\bar u+\h V_1)}
\p_{x_2}V_5,
\quad {\rm{in}}\ \m,
\end{aligned}
\end{cases}
\end{equation}
from which one obtains
\begin{equation}\label{3-b}
\|(\om_2,\om_3)\|_{{H_\ast^3(\m)}}
\leq
\mc_3^\star
\left(\delta^2+\delta\sigma_p+\sigma_p\right).
\end{equation}
Here $\mc_3^\star>0$ is a constant depending only on the data.
{Since}
$\omega_1|_{x_1=\xi}\in H_0^3(\Md)$
and
$(V_4,V_5)|_{x_1=\xi}\in(H_0^4(\Md))^2$
for all $\xi\in{[0,L)}$,
one can verify that
\begin{equation}\label{2332}
\begin{aligned}
n_2\omega_3-n_3\omega_2
&=
\frac{1}{\bar u+\h V_1}
\bigg(
n_2\h V_3\om_1
-n_2\p_{x_2}V_4
{+}
\frac{
K_0+V_4-(\bar\Phi+\h V_6)
-\frac12\left((\bar u+\h V_1)^2+\h V_2^2+\h V_3^2\right)}
{\gamma}
n_2\p_{x_2}V_5\\
&\quad-n_3\h V_2\om_1
-n_3\p_{x_3}V_4
+
\frac{
K_0+V_4-(\bar\Phi+\h V_6)
-\frac12\left((\bar u+\h V_1)^2+\h V_2^2+\h V_3^2\right)}
{\gamma}
n_3\p_{x_3}V_5
\bigg)\\
&=0
\quad {\rm{on}}\ \Gamma_w.
\end{aligned}
\end{equation}
Finally, one can directly check that
\begin{equation*}
\begin{aligned}
&\p_{x_1}\omega_1
+\p_{x_2}\omega_2
+\p_{x_3}\omega_3\\
&=\p_{x_1}\omega_1
+\p_{x_2}\bigg(
\frac{\h V_2\omega_1+\p_{x_3}V_4}
{\bar u+\h V_1}
-
\frac{
K_0+V_4-(\bar\Phi+\h V_6)
-\frac12\left((\bar u+\h V_1)^2+\h V_2^2+\h V_3^2\right)}
{\gamma(\bar u+\h V_1)}
\p_{x_3}V_5
\bigg)\\
&\quad+
\p_{x_3}\bigg(
\frac{\h V_3\omega_1-\p_{x_2}V_4}
{\bar u+\h V_1}
+
\frac{
K_0+V_4-(\bar\Phi+\h V_6)
-\frac12\left((\bar u+\h V_1)^2+\h V_2^2+\h V_3^2\right)}
{\gamma(\bar u+\h V_1)}
\p_{x_2}V_5
\bigg)\\
&=\p_{x_1}\omega_1
+\frac{\h V_2}{\bar u+\h V_1}\p_{x_2}\omega_1
+\frac{\h V_3}{\bar u+\h V_1}\p_{x_3}\omega_1+
\bigg\{
\p_{x_2}\bigg(\frac{\h V_2}{\bar u+\h V_1}\bigg)
+\p_{x_3}\bigg(\frac{\h V_3}{\bar u+\h V_1}\bigg)
\bigg\}\omega_1\\
&\quad+
\p_{x_2}\bigg(\frac{1}{\bar u+\h V_1}\bigg)
\p_{x_3}V_4
-
\p_{x_3}\bigg(\frac{1}{\bar u+\h V_1}\bigg)
\p_{x_2}V_4-
\p_{x_2}\bigg(
\frac{
K_0+V_4-(\bar\Phi+\h V_6)
-\frac12\left((\bar u+\h V_1)^2+\h V_2^2+\h V_3^2\right)}
{\gamma(\bar u+\h V_1)}
\bigg)\p_{x_3}V_5\\
&\quad+
\p_{x_3}\bigg(
\frac{
K_0+V_4-(\bar\Phi+\h V_6)
-\frac12\left((\bar u+\h V_1)^2+\h V_2^2+\h V_3^2\right)}
{\gamma(\bar u+\h V_1)}
\bigg)\p_{x_2}V_5
=0.
\end{aligned}
\end{equation*}
{This, together with Lemma \ref{proposition3-2},  yields}
\begin{equation}\label{23}
(\p_{x_2}\omega_2+\p_{x_3}\omega_3)
\big|_{x_1={0}}
=
-\p_{x_1}\omega_1\big|_{x_1={0}}
\in H_0^2(\Md).
\end{equation}
\subsection{ Solving the velocity  field and the gravitational potential}\noindent
\par Firstly, it follows from \eqref{rho1} that
\begin{equation}\label{3-16}
\begin{aligned}
\rho&=\mh(V_4+K_0, V_5+ S_0,V_6+\bar\Phi,V_1+\bar u,V_2,V_3 )\\
&=\bar \rho-\frac{\bar\rho\bar u}{\bar c^2}V_1+\frac{\bar \rho}{\bar c^2}V_4-\frac{\bar \rho}{\gamma-1}V_5-\frac{\bar \rho}{\bar c^2}V_6+O(|{\bf V}|^2) \ \ {\rm{in}} \ \ \m.
\end{aligned}
\end{equation}
Furthermore, \eqref{rho2} can be rewritten as
\begin{equation}\label{4-z}
\begin{aligned}
&\p_{x_1}\bigg(\mh(V_4+K_0, V_5+ S_0,V_6+\bar\Phi,V_1+\bar u,V_2,V_3 )(V_1+\bar u)\bigg)\\
& +\sum_{i=2}^3\p_{x_i}\bigg(\mh(V_4+K_0, V_5+ S_0,V_6+\bar\Phi,V_1+\bar u,V_2,V_3 )V_i\bigg)=0 \ \ {\rm{in}} \ \ \m.
\end{aligned}
\end{equation}
Then  substituting \eqref{3-16}  into \eqref{4-z} and combining the vorticity equations and the Poisson equation in \eqref{dc} yield that
\begin{equation}\label{3-17-3}
\begin{cases}
\partial_{x_1}(\bar a_1(x_1)V_1)+\partial_{x_2}( \bar a_2(x_1)V_2)+\p_{x_3}(\bar a_2(x_1) V_3)-\p_{x_1}(\bar a_3(x_1)V_6)\\
=\partial_{x_1}F_2+\p_{x_2}F_3+\p_{x_3}F_4, \  &{\rm{in}} \ \ \m,\\
\p_{x_2}V_3 - \p_{x_3}V_2=\omega_1,\  &{\rm{in}} \ \ \m,\\
  \p_{x_3}V_1 - \p_{x_1}V_3= \omega_2,\  &{\rm{in}} \ \ \m,\\
   \p_{x_1}V_2 - \p_{x_2}V_1=\omega_3 ,\  &{\rm{in}} \ \ \m,\\
\Delta V_6+\bar a_3(x_1)V_1+\bar a_4(x_1)V_6=F_5,\ \ &{\rm{in}} \ \ \m,\\
\end{cases}
\end{equation}
with the following boundary conditions:
\begin{equation}\label{3-18-3}
\begin{cases}
\begin{aligned}
&( V_2, V_3)(0,x')=(u_{2,en}, u_{3,en})(x'), \ \ V_6(0,x')=\Phi_{en}(x'), &{\rm{on}}\ \ \Gamma_{0},\\
&V_1(L,x')=u_{1,ex}(x')-\bar u(L), \ \ V_6(L,x')=\Phi_{ex}(x')-\bar \Phi(L), \ \ &{\rm{on}}\ \ \Gamma_{L},\\
&(n_2V_2 + n_3V_3)(x_1,x')=(n_2\p_{x_2}V_6 + n_3\p_{x_3}V_6)(x_1,x')=0, \ \ &{\rm{on}}\ \ \Gamma_{w},
\end{aligned}
\end{cases}
\end{equation}
where
\begin{equation*}
\begin{aligned}
&\x a_1(x_1)=\bar\rho (1-\bar M^2), \ \ \bar M^2(x_1)=\frac{\bar u^2}{\bar c^2}, \ \ \x a_2(x_1)=\bar \rho,\ \
\x a_3(x_1)=\frac{\bar \rho \bar u}{\bar c^2}, \ \
 \x a_4(x_1)=\frac{\bar \rho}{\bar c^2}, \ \ x_1\in [0,L],\\
 &F_2(x_1,x')=-\bar u\bigg(\mh( V_4+K_0, V_5+ S_0,\h V_6+\bar\Phi,\h V_1+\bar u,\h V_2,\h V_3 )
-\mh( K_0,S_0,\bar\Phi,\bar u )
+ \frac{\bar\rho\bar u}{\bar c^2}\h V_1
+\frac{\bar \rho}{\bar c^2}\h V_6\bigg)\\
&\quad\qquad\quad \ \ -\bigg(\mh( V_4+K_0, V_5+ S_0,\h V_6+\bar\Phi,\h V_1+\bar u,\h V_2,\h V_3)
-\mh(K_0,S_0,\bar\Phi,\bar u  )\bigg)\h V_1,\ \ (x_1,x')\in \m,\\
& F_3(x_1,x')
=-\bigg(\mh( V_4+K_0, V_5+ S_0,\h V_6+\bar\Phi,\h V_1+\bar u,\h V_2,\h V_3)
-\mh(K_0,S_0,\bar\Phi,\bar u )\bigg)\h V_2,\ \ (x_1,x')\in \m,\\
& F_4(x_1,x')
=-\bigg(\mh( V_4+K_0, V_5+ S_0,\h V_6+\bar\Phi,\h V_1+\bar u,\h V_2,\h V_3)
 -\mh(K_0,S_0,\bar\Phi,\bar u  )\bigg)\h V_3,\ \ (x_1,x')\in \m,\\
&F_5(x_1,x')
=\mh( V_4+K_0, V_5+ S_0,\h V_6+\bar\Phi,\h V_1+\bar u,\h V_2,\h V_3)-\mh(K_0,S_0,\bar\Phi,\bar u  )
+ \frac{\bar\rho\bar u}{\bar c^2}\h V_1+\frac{\bar \rho}{\bar c^2}\h V_6,\\
\end{aligned}
\end{equation*}
 With the formula of $ F_j $ $(j=2,3,4,5)$, one has
 \begin{equation}\label{3-b-est}
\begin{aligned}
\|(F_2,F_3,F_4,F_5)\|_{H_\ast^4(\Omega)}\leq  \mc_4^\star \left(\delta^2+\delta\sigma_p+\sigma_p\right)
    \end{aligned}
\end{equation}
for some positive constant $ \mc_4^\star  $ depending only the data.

 \par To solve \eqref{3-17-3}, we first consider the following div-curl system with homogeneous normal boundary conditions:
 \begin{equation}\label{3-17-4}
\begin{cases}
\partial_{x_1}N_1+\partial_{x_2}N_2+\p_{x_3}N_3=0, \  &{\rm{in}} \ \ \m,\\
\p_{x_2}N_3 - \p_{x_3}N_2=g_1,\  &{\rm{in}} \ \ \m,\\
  \p_{x_3}N_1 - \p_{x_1}N_3= g_2,\  &{\rm{in}} \ \ \m,\\
   \p_{x_1}N_2 - \p_{x_2}N_1=g_3 ,\  &{\rm{in}} \ \ \m,\\
N_1 (0, x')=0,\ \ &{\rm{on}} \ \Gamma_{0},\\
   N_1 (L,  x')=0,\ \ &{\rm{on}} \ \Gamma_{L},\\
   (n_2N_2 + n_3N_3)(x_1,x')=0, \ \ &{\rm{on}}\ \ \Gamma_{w}.
\end{cases}
\end{equation}
\begin{lemma}\label{lemma3-7}
Assume that
$
(g_1,g_2,g_3)\in
\left(
H_\ast^3(\Omega)
\cap L^2(0,L;H_0^2(\Md))
\cap L^2(0,L-d;H_0^3(\Md))
\right)^3
$ for $0<d<L$,
and  satisfies the divergence free condition $\p_{x_1}g_1+\p_{x_2}g_2+\p_{x_3}g_3= 0 $ in $\Omega$.
Then problem \eqref{3-17-4} has a unique solution
$\mathbf N=(N_1,N_2,N_3)\in\bigl(H_\ast^4(\Omega)\bigr)^3$ satisfying
\begin{equation}\label{v1}
\|(N_1,N_2,N_3)\|_{H_\ast^4(\Omega)}
\leq \mc\|(g_1,g_2,g_3)\|_{H_\ast^3(\Omega)},
\end{equation}
where $\mc=\mc(L,\Md)>0$.
\end{lemma}

\begin{proof}
Since $\mathbf g=(g_1,g_2,g_3)\in[H^2(\Omega)]^3$,
\cite[Theorem~4.19]{SS16} gives a unique solution
$\mathbf N\in[H^3(\Omega)]^3$ to \eqref{3-17-4}.
It remains to prove the weighted fourth-order estimate.
By \cite[Proposition~6.1]{WX24}, we consider the vector
potential $\mathbf U=(U_1,U_2,U_3)$ given by
\begin{equation}\label{dc-potential-1}
\begin{cases}
-\Delta U_1=g_1, & {\rm in}\ \Omega,\\
\p_{x_1}U_1=0, & {\rm on}\ \Gamma_0\cup\Gamma_L,\\
U_1=0, & {\rm on}\ \Gamma_w,
\end{cases}
\end{equation}
and
\begin{equation}\label{dc-potential-23}
\begin{cases}
-\Delta(U_2,U_3)=(g_2,g_3), & {\rm in}\ \Omega,\\
(U_2,U_3)=(0,0), & {\rm on}\ \Gamma_0\cup\Gamma_L,\\
n_2U_3-n_3U_2=\p_{x_2}U_2+\p_{x_3}U_3=0,
& {\rm on}\ \Gamma_w.
\end{cases}
\end{equation}
Consider the eigenvalue problem
\begin{equation}\label{dc-eigenvalue-1}
\begin{cases}
-(\p_{x_2}^2+\p_{x_3}^2)q(x')=\alpha q(x'),
& x'\in\Md,\\
q(x')=0, & x'\in\p\Md.
\end{cases}
\end{equation}
The eigenvalues satisfy
$0<\alpha_1\leq\alpha_2\leq\cdots$ and
$\alpha_m\to\infty$ as $m\to\infty$.
The corresponding eigenfunctions $\{q_m\}_{m=1}^\infty$
form an orthonormal basis of $L^2(\Md)$.
Consider also the eigenvalue problem
\begin{equation}\label{dc-eigenvalue-23}
\begin{cases}
-(\p_{x_2}^2+\p_{x_3}^2)\mathbf e(x')=\beta\mathbf e(x'),
& x'\in\Md,\\
n_2e_3-n_3e_2=\p_{x_2}e_2+\p_{x_3}e_3=0,
& x'\in\p\Md,
\end{cases}
\end{equation}
where $\mathbf e=(e_2,e_3)$. It follows from  \cite{SS16} that the eigenvalues
satisfy $0<\beta_1\leq\beta_2\leq\cdots$ and
$\beta_m\to\infty$ as $m\to\infty$.
The corresponding eigenfunctions $\{\mathbf e_m\}_{m=1}^\infty$
form an orthonormal basis of $[L^2(\Md)]^2$.

We write
\[
U_1(x_1,x')=\sum_{m=1}^\infty p_m(x_1)q_m(x'),
\qquad
(U_2,U_3)(x_1,x')=\sum_{m=1}^\infty c_m(x_1)\mathbf e_m(x').
\]
Substituting these expansions into \eqref{dc-potential-1}
and \eqref{dc-potential-23} yields
\[
\begin{cases}
-p_m''+\alpha_m p_m=g_{1m},\\
p_m'(0)=p_m'(L)=0,
\end{cases}
\qquad
\begin{cases}
-c_m''+\beta_m c_m=h_m,\\
c_m(0)=c_m(L)=0,
\end{cases}
\]
where
\[
g_{1m}(x_1)=\int_{\Md}g_1(x_1,x')q_m(x')\,\de x',
\qquad
h_m(x_1)=\int_{\Md}(g_2,g_3)(x_1,x')
                   \cdot\mathbf e_m(x')\,\de x'.
\]
Squaring the two equations and integrating by parts over
$(0,L)$ give
\[
\begin{aligned}
\int_0^L\left(
|p_m''|^2+2\alpha_m|p_m'|^2+\alpha_m^2|p_m|^2
\right)\de x_1
&=\int_0^L|g_{1m}|^2\,\de x_1,\\
\int_0^L\left(
|c_m''|^2+2\beta_m|c_m'|^2+\beta_m^2|c_m|^2
\right)\de x_1
&=\int_0^L|h_m|^2\,\de x_1.
\end{aligned}
\]
By multiplying these identities by $\alpha_m^s$ and $\beta_m^s$,
respectively, and using
$p_m^{(j+2)}=\alpha_m p_m^{(j)}-g_{1m}^{(j)}$ and
$ c_m^{(j+2)}=\beta_m c_m^{(j)}-h_m^{(j)}$, we  obtain
\begin{equation}\label{dc-modal-est}
\begin{cases}
\begin{aligned}
\int_0^L\sum_{j=0}^{s+2}
\alpha_m^{s+2-j}|p_m^{(j)}|^2\,\de x_1
&\leq
\mc\int_0^L\sum_{j=0}^s
\alpha_m^{s-j}|g_{1m}^{(j)}|^2\,\de x_1,\ \ s=0,2,3,\\
\int_0^L\sum_{j=0}^{s+2}
\beta_m^{s+2-j}|c_m^{(j)}|^2\,\de x_1
&\leq
\mc\int_0^L\sum_{j=0}^s
\beta_m^{s-j}|h_m^{(j)}|^2\,\de x_1, \ \ s=0,2,3.
\end{aligned}\end{cases}
\end{equation}
For  $x_1\in(0,L)$, $g_i(x_1,\cdot)\in H_0^3(\Md)$ for
$i=1,2,3$. Integration by parts gives
\[
\alpha_m g_{1m}
=\iint_{\Md}(-\Delta_{x'}g_1)q_m\,\de x',
\qquad
\beta_m h_m
=\iint_{\Md}\bigl(-\Delta_{x'}(g_2,g_3)\bigr)
             \cdot\mathbf e_m\,\de x'.
\]
Since $-\Delta_{x'}g_i(x_1,\cdot)\in H_0^1(\Md)$,
Parseval's identity and the first-order estimates give
\begin{equation}\label{dc-source-coefficients}
\begin{cases}
\begin{aligned}
&\sum_{m\geq1}\bigl(|g_{1m}|^2+|h_m|^2\bigr)
=\|\mathbf g\|_{L^2(\Md)}^2,\ \ \sum_{m\geq1}\bigl(\alpha_m^2|g_{1m}|^2+\beta_m^2|h_m|^2\bigr)
=\|\Delta_{x'}\mathbf g\|_{L^2(\Md)}^2,\\
&\sum_{m\geq1}\bigl(\alpha_m|g_{1m}|^2+\beta_m|h_m|^2\bigr)
\leq\mc\|\mathbf g\|_{H^1(\Md)}^2,\ \
\sum_{m\geq1}\bigl(\alpha_m^3|g_{1m}|^2+\beta_m^3|h_m|^2\bigr)
\leq\mc\|\Delta_{x'}\mathbf g\|_{H^1(\Md)}^2.
\end{aligned}
\end{cases}
\end{equation}
Noting that
\[
g_i\in L^2(0,L;H_0^2(\Md)),\quad
\p_{x_1}g_i\in L^2(0,L;H_0^1(\Md)),\quad
\p_{x_1}^2g_i\in L^2(\Omega),
\quad i=1,2,3.
\]
Applying \eqref{dc-source-coefficients} to $\mathbf g$,
$\p_{x_1}\mathbf g$, and $\p_{x_1}^2\mathbf g$, respectively,
gives
\begin{equation}\label{dc-source-spectral}
\int_0^L\sum_{m\geq1}\sum_{j=0}^2
\left(
\alpha_m^{2-j}|g_{1m}^{(j)}|^2
+\beta_m^{2-j}|h_m^{(j)}|^2
\right)\de x_1
\leq \mc\|\mathbf g\|_{H^2(\Omega)}^2.
\end{equation}
Then the elliptic estimates on $\Md$ and \eqref{dc-modal-est}
with $s=2$ yield
\begin{equation}\label{dc-potential-H4}
\begin{aligned}
&\|\mathbf U\|_{H^4(\Omega)}^2
\leq
\mc\int_0^L\sum_{m\geq1}\sum_{j=0}^4
\left(
\alpha_m^{4-j}|p_m^{(j)}|^2
+\beta_m^{4-j}|c_m^{(j)}|^2
\right)\de x_1\\
&\leq
\mc\int_0^L\sum_{m\geq1}\sum_{j=0}^2
\left(
\alpha_m^{2-j}|g_{1m}^{(j)}|^2
+\beta_m^{2-j}|h_m^{(j)}|^2
\right)\de x_1
\leq \mc\|\mathbf g\|_{H^2(\Omega)}^2,
\end{aligned}
\end{equation}
where the last inequality follows from \eqref{dc-source-spectral}.
\par We next estimate $\mathbf U$ in $H^5(\Omega_{L-d})$.
Fix $0<d<L/4$ and set $\tilde d=L-d/2$. Define
\[
\mathbf g^{(d)}(x_1,x')
=
\begin{cases}
\mathbf g(x_1,x'), & 0<x_1\leq\tilde d,\\[2pt]
\begin{aligned}
&6\mathbf g(\tilde d-(x_1-\tilde d),x')
-8\mathbf g(\tilde d-2(x_1-\tilde d),x')\\
&\ \ +3\mathbf g(\tilde d-3(x_1-\tilde d),x'),
\end{aligned}
& \tilde d<x_1<L.
\end{cases}
\]
Then one has
\[
\mathbf g^{(d)}
\in[H^3(\Omega)\cap L^2(0,L;H_0^3(\Md))]^3,
\ \ {\rm{and}} \ \
\|\mathbf g^{(d)}\|_{H^3(\Omega)}
\leq \mc\|\mathbf g\|_{H^3(\Omega_{\tilde d})}
\leq \mc d^{-1/2}\|\mathbf g\|_{H_\ast^3(\Omega)}.
\]
Let $\mathbf U^{(d)}$ solve \eqref{dc-potential-1} and
\eqref{dc-potential-23} with $\mathbf g$ replaced by
$\mathbf g^{(d)}$. Applying \eqref{dc-modal-est} with $s=3$
and summing as in \eqref{dc-potential-H4} give
\begin{equation}\label{dc-potential-extension}
\|\mathbf U^{(d)}\|_{H^5(\Omega)}
\leq \mc\|\mathbf g^{(d)}\|_{H^3(\Omega)}
\leq \mc d^{-1/2}\|\mathbf g\|_{H_\ast^3(\Omega)}.
\end{equation}
Set $\mathbf R=\mathbf g-\mathbf g^{(d)}$ and
$\mathbf W=\mathbf U-\mathbf U^{(d)}$. Then
$
\p_{x_1}^j\mathbf R(\tilde d,\cdot)=0$ for $j=0,1,2$.
Integrating  from $\tilde d$ to $x_1$ gives
\[
\mathbf R(x_1,\cdot)
=\frac12\int_{\tilde d}^{x_1}(x_1-y_1)^2
(\p_{x_1}^3\mathbf R)(y_1,\cdot)\,\de y_1,
\quad \tilde d<x_1<L.
\]
By Minkowski's inequality and $\mathbf R=0$ in $\Omega_{\tilde d}$, one gets
\[
\begin{aligned}
\|\mathbf R\|_{L^2(\Omega)}
&\leq \frac12\int_{\tilde d}^L
\left(\int_{y_1}^L (x_1-y_1)^4\,\de x_1\right)^{1/2}
\|(\p_{x_1}^3\mathbf R)(y_1,\cdot)\|_{L^2(\Md)}\,\de y_1\\
&=\frac{1}{2\sqrt{5}}\int_{\tilde d}^L (L-y_1)^{5/2}
\|(\p_{x_1}^3\mathbf R)(y_1,\cdot)\|_{L^2(\Md)}\,\de y_1.
\end{aligned}
\]
Let $\ell_j=2^{-j}d/2$ and $I_j=(L-\ell_j,L-\ell_j/2)$
for $j\geq0$. Then
$I_j\times\Md\subset\Omega_{L-\ell_j/2}.
$
Since $\mathbf R=\mathbf g-\mathbf g^{(d)}$, the definition
of $H_\ast^3(\Omega)$ and the estimate for $\mathbf g^{(d)}$
give
\begin{align*}
\|\p_{x_1}^3\mathbf R\|_{L^2(I_j\times\Md)}
&\leq
\|\p_{x_1}^3\mathbf g\|_{L^2(\Omega_{L-\ell_j/2})}
+\|\mathbf g^{(d)}\|_{H^3(\Omega)}
\leq
\left(\frac{\ell_j}{2}\right)^{-1/2}
\|\mathbf g\|_{H_\ast^3(\Omega)}
+\mc d^{-1/2}\|\mathbf g\|_{H_\ast^3(\Omega)}\leq
\mc\ell_j^{-1/2}\|\mathbf g\|_{H_\ast^3(\Omega)}.
\end{align*}
Note that $\ell_0=L-\tilde d=d/2$ and $\ell_{j+1}=\ell_j/2$.
Using $L-y_1\leq\ell_j$ on $I_j$ and $|I_j|=\ell_j/2$,
the Minkowski and Cauchy--Schwarz inequalities give
\begin{equation}\label{dc-source-remainder}
\begin{aligned}
\|\mathbf R\|_{L^2(\Omega)}
&\leq
\mc\sum_{j\geq0}\int_{I_j}
(L-y_1)^{5/2}
\|(\p_{x_1}^3\mathbf R)(y_1,\cdot)\|_{L^2(\Md)}
\,\de y_1
\leq
\mc\sum_{j\geq0}\ell_j^{5/2}
\left(\frac{\ell_j}{2}\right)^{1/2}
\|\p_{x_1}^3\mathbf R\|_{L^2(I_j\times\Md)}\\
&\leq
\mc\|\mathbf g\|_{H_\ast^3(\Omega)}
\sum_{j\geq0}\ell_j^{5/2}
=
\mc\|\mathbf g\|_{H_\ast^3(\Omega)}
\left(\frac d2\right)^{5/2}
\sum_{j\geq0}2^{-5j/2}
\leq
\mc d^{5/2}\|\mathbf g\|_{H_\ast^3(\Omega)}.
\end{aligned}
\end{equation}
\par Let $p_m^{(d)}$ and $c_m^{(d)}$ be the coefficients of
$U_1^{(d)}$ and $(U_2^{(d)},U_3^{(d)})$, respectively. Set
\[
P_m=p_m-p_m^{(d)},\qquad C_m=c_m-c_m^{(d)}.
\]
Then one has
\[
W_1=\sum_{m\geq1}P_m(x_1)q_m(x'),
\qquad
(W_2,W_3)=\sum_{m\geq1}C_m(x_1)\mathbf e_m(x').
\]
Since $\mathbf R=0$ in $\Omega_{\tilde d}$, subtracting the
modal equations for $\mathbf U$ and $\mathbf U^{(d)}$ gives
\[
\begin{cases}
P_m''=\alpha_m P_m, & 0<x_1<\tilde d,\\
P_m'(0)=0,
\end{cases}
\qquad
\begin{cases}
C_m''=\beta_m C_m, & 0<x_1<\tilde d,\\
C_m(0)=0.
\end{cases}
\]
Hence for $0<x_1<\tilde d$, it holds that
\[
\begin{aligned}
P_m(x_1)
=\frac{P_m(0)}{2}
\left(e^{\sqrt{\alpha_m}x_1}+e^{-\sqrt{\alpha_m}x_1}\right),\ \
C_m(x_1)
=\frac{C_m'(0)}{2\sqrt{\beta_m}}
\left(e^{\sqrt{\beta_m}x_1}-e^{-\sqrt{\beta_m}x_1}\right).
\end{aligned}
\]
For $t_1,t_2\geq0$, the following inequalities hold:
\[
\begin{aligned}
e^{t_1}+e^{-{t_1}}
\leq 2e^{-{t_2}}\left(e^{t_1+t_2}+e^{-(t_1+t_2)}\right),\ \
e^{t_1}-e^{-t_1}
\leq e^{-t_2}\left(e^{t_1+t_2}-e^{-(t_1+t_2)}\right).
\end{aligned}
\]
Substituting $t_1=\sqrt{\alpha_m}x_1$ and
$t_2=\sqrt{\alpha_m}d/2$ into the above inequalities gives
\[
|P_m(x_1)|
\leq 2e^{-\sqrt{\alpha_m}d/2}|P_m(x_1+d/2)|,
\quad
|P_m'(x_1)|
\leq e^{-\sqrt{\alpha_m}d/2}|P_m'(x_1+d/2)|.
\]
Thus
\[
\begin{aligned}
&\int_0^{L-d}|P_m^{(j)}(x_1)|^2\,\de x_1
\leq 4e^{-\sqrt{\alpha_m}d}
\int_0^{L-d}|P_m^{(j)}(x_1+d/2)|^2\,\de x_1\\
&=4e^{-\sqrt{\alpha_m}d}
\int_{d/2}^{\tilde d}|P_m^{(j)}(y_1)|^2\,\de y_1
\leq 4e^{-\sqrt{\alpha_m}d}
\int_0^{\tilde d}|P_m^{(j)}(y_1)|^2\,\de y_1,\ \  j=0,1.
\end{aligned}
\]
Similarly, taking $t_1=\sqrt{\beta_m}x_1$ and
$t_2=\sqrt{\beta_m}d/2$ gives
\[
\int_0^{L-d}|C_m^{(j)}|^2\,\de x_1
\leq 4e^{-\sqrt{\beta_m}d}
\int_0^{\tilde d}|C_m^{(j)}|^2\,\de x_1,
\ \ j=0,1.
\]
Then one can use $P_m''=\alpha_m P_m$ and $C_m''=\beta_m C_m$ to obtain
\[
\begin{aligned}
\sum_{j=0}^5\alpha_m^{5-j}|P_m^{(j)}|^2
=3\alpha_m^3
  \bigl(\alpha_m^2|P_m|^2+\alpha_m|P_m'|^2\bigr),\ \
\sum_{j=0}^5\beta_m^{5-j}|C_m^{(j)}|^2
=3\beta_m^3
  \bigl(\beta_m^2|C_m|^2+\beta_m|C_m'|^2\bigr).
\end{aligned}
\]
Substituting these identities  into the preceding integral
estimates yields
\begin{equation}\label{dc-modal-W}
\begin{aligned}
&\int_0^{L-d}\sum_{j=0}^5
\left(\alpha_m^{5-j}|P_m^{(j)}|^2
+\beta_m^{5-j}|C_m^{(j)}|^2\right)\de x_1\\
&\leq
\mc\alpha_m^3e^{-\sqrt{\alpha_m}d}
\int_0^{\tilde d}
\left(\alpha_m^2|P_m|^2+\alpha_m|P_m'|^2\right)\de x_1+
\mc\beta_m^3e^{-\sqrt{\beta_m}d}
\int_0^{\tilde d}
\left(\beta_m^2|C_m|^2+\beta_m|C_m'|^2\right)\de x_1\\
&\leq
\mc d^{-6}\int_0^{\tilde d}
\left(\alpha_m^2|P_m|^2+\alpha_m|P_m'|^2
+\beta_m^2|C_m|^2+\beta_m|C_m'|^2\right)\de x_1.
\end{aligned}
\end{equation}
Summing \eqref{dc-modal-W} over $m$ and using the elliptic
estimates on $\Md$ give
\begin{equation}\label{dc-W-H5}
\begin{aligned}
\|\mathbf W\|_{H^5(\Omega_{L-d})}^2
\leq \mc d^{-6}\int_0^{\tilde d}\sum_{m\geq1}
\left(
\alpha_m^2|P_m|^2+\alpha_m|P_m'|^2
+\beta_m^2|C_m|^2+\beta_m|C_m'|^2
\right)\de x_1\leq \mc d^{-6}\|\mathbf R\|_{L^2(\Omega)}^2.
\end{aligned}
\end{equation}
The last inequality follows from \eqref{dc-modal-est}
with $s=0$ applied to $\mathbf W$ with source $\mathbf R$.
By \eqref{dc-source-remainder},
\[
\|\mathbf W\|_{H^5(\Omega_{L-d})}
\leq \mc d^{-3}\|\mathbf R\|_{L^2(\Omega)}
\leq \mc d^{-1/2}\|\mathbf g\|_{H_\ast^3(\Omega)}.
\]
Since $\mathbf U=\mathbf U^{(d)}+\mathbf W$,
\eqref{dc-potential-extension} gives
\begin{equation}\label{dc-U-H5-local}
\begin{aligned}
d^{1/2}\|D^5\mathbf U\|_{L^2(\Omega_{L-d})}
&\leq d^{1/2}\left(
\|\mathbf U^{(d)}\|_{H^5(\Omega)}
+\|\mathbf W\|_{H^5(\Omega_{L-d})}
\right)
\leq \mc\|\mathbf g\|_{H_\ast^3(\Omega)},
\quad 0<d<L/4.
\end{aligned}
\end{equation}
For $L/4\leq d<L$, we use $\Omega_{L-d}\subset\Omega_{7L/8}$
and \eqref{dc-U-H5-local} with $d=L/8$ to get
\[
d^{1/2}\|D^5\mathbf U\|_{L^2(\Omega_{L-d})}
\leq L^{1/2}\|D^5\mathbf U\|_{L^2(\Omega_{7L/8})}
\leq \mc\|\mathbf g\|_{H_\ast^3(\Omega)}.
\]
Together with \eqref{dc-potential-H4} gives
\begin{equation}\label{dc-potential-weighted-H5}
\|\mathbf U\|_{H_\ast^5(\Omega)}
\leq \mc\|\mathbf g\|_{H_\ast^3(\Omega)}.
\end{equation}
\par  It follows from  $-\Delta\mathbf U=\mathbf g$,
$\operatorname{div}\mathbf g=0$ and the boundary conditions in
\eqref{dc-potential-1}-\eqref{dc-potential-23}  that
\begin{equation}\label{dc-potential-div}
\begin{cases}
\Delta(\operatorname{div}\mathbf U)=0, & {\rm in}\ \Omega,\\
\operatorname{div}\mathbf U=0, & {\rm on}\ \p\Omega.
\end{cases}
\end{equation}
Multiplying \eqref{dc-potential-div} by  $\operatorname{div}\mathbf U$
nd integrating over $\m$ yield
\[
\iiint_\Omega |\nabla(\operatorname{div}\mathbf U)|^2\,\de x=0.
\]
Since $\operatorname{div}\mathbf U=0$ on $\p\Omega$, it follows
that $\operatorname{div}\mathbf U=0$ in $\Omega$. Hence there hold
\[
\operatorname{div}(\operatorname{curl}\mathbf U)=0 \ \ {\rm{and}} \ \
\operatorname{curl}(\operatorname{curl}\mathbf U)
=\nabla(\operatorname{div}\mathbf U)-\Delta\mathbf U
=\mathbf g.
\]
Furthermore, due to $\mathbf U\times\mathbf n=0$ on $\p\Omega$,
integration by parts gives that for any
$\varphi\in C^\infty(\overline\Omega)$,
\[
\begin{aligned}
\iiint_{\p\Omega}\varphi
(\operatorname{curl}\mathbf U)\cdot\mathbf n\,\de S
=\iiint_\Omega\nabla\varphi\cdot
  \operatorname{curl}\mathbf U\,\de x
=\iint_{\p\Omega}\nabla\varphi\cdot
  (\mathbf n\times\mathbf U)\,\de S=0.
\end{aligned}
\]
Hence $(\operatorname{curl}\mathbf U)\cdot\mathbf n=0$
on $\p\Omega$ and then $\operatorname{curl}\mathbf U$ solves
\eqref{3-17-4}. The uniqueness gives
$\mathbf N=\operatorname{curl}\mathbf U$.
Therefore,
\eqref{dc-potential-weighted-H5} yields
\[
\|\mathbf N\|_{H_\ast^4(\Omega)}
\leq \mc\|\mathbf U\|_{H_\ast^5(\Omega)}
\leq \mc\|\mathbf g\|_{H_\ast^3(\Omega)}.
\]
\end{proof}
Since $(n_2,n_3)$ is independent of $x_1$,
the curl equations and \eqref{2332} imply that
\[
\begin{aligned}
(n_2\p_{x_2}+n_3\p_{x_3})N_1
=\p_{x_1}(n_2N_2+n_3N_3)
-(n_2\omega_3-n_3\omega_2)
=0
\ \ {\rm{on}}\ \ \Gamma_{w}.
\end{aligned}
\]
Differentiating this identity with respect to $x_1$
and using $\div{\bf N}=0$, we obtain
\begin{equation}\label{v1-cp}
 (n_2\p_{x_2} + n_3\p_{x_3})\p_{x_1}N_1=-
    (n_2\p_{x_2} + n_3\p_{x_3})(\partial_{x_2}N_2+\p_{x_3}N_3)=0\ \ {\rm{on}}\ \ \Gamma_{w}.
    \end{equation}
Set\begin{equation*}
 Q_i=V_i-N_i   \ \ i=1,2,3, \  V_6=\Psi \ \ {\rm{in}} \ \ \m.
 \end{equation*}
 Then the problem \eqref{3-17-3} and \eqref{3-18-3} can be transformed into
\begin{equation}\label{3-17-3-3}
\begin{cases}
\partial_{x_1}(\bar a_1(x_1)Q_1)+\bar a_2(x_1)(\partial_{x_2}Q_2+\p_{x_3} Q_3)-\p_{x_1}(\bar a_3(x_1)\Psi)\\
=\partial_{x_1}(F_2-\bar a_1(x_1)N_1)+\p_{x_2}(F_3-\bar a_2(x_1)N_2)+\p_{x_3}(F_4-\bar a_2(x_1)N_3), \  &{\rm{in}} \ \ \m,\\
\p_{x_2}Q_3 - \p_{x_3}Q_2=0,\  &{\rm{in}} \ \ \m,\\
  \p_{x_3}Q_1 - \p_{x_1}Q_3= 0,\  &{\rm{in}} \ \ \m,\\
   \p_{x_1}Q_2 - \p_{x_2}Q_1=0 ,\  &{\rm{in}} \ \ \m,\\
\Delta \Psi+\bar a_3(x_1)Q_1+\bar a_4(x_1)\Psi=F_5-\bar a_3(x_1)N_1,\ \ &{\rm{in}} \ \ \m,\\
( Q_2, Q_3)(0,x')=(u_{2,en}-N_2, u_{3,en}-N_3)(0,x'),\ \  \Psi(0,x')=\Phi_{en}(x'),&{\rm{on}}\ \ \Gamma_{0},\\
Q_1(L,x')=u_{1,ex}(x')-\bar u(L), \ \ \Psi(L,x')=\Phi_{ex}(x')-\bar \Phi(L), \ \ &{\rm{on}}\ \ \Gamma_{L},\\
(n_2Q_2 + n_3Q_3)(x_1,x')=(n_2\p_{x_2} + n_3\p_{x_3})\Psi(x_1,x')=0, \ \ &{\rm{on}}\ \ \Gamma_{w}.
\end{cases}
\end{equation}
 By the second, third and fourth equations in \eqref{3-17-3-3}, there exists a potential function $\psi(x_1,x') $ such that
\begin{equation*}
Q_i  = \p_{x_i} \psi, \ i=1,2,3, \ \ {\rm{in}} \ \ \m.
\end{equation*}
Then \eqref{3-17-3-3} becomes
\begin{equation}\label{3-17-3-4}
\begin{cases}
L_1( \psi,\Psi)
=\mf_1, \  &{\rm{in}} \ \ \m,\\
L_2( \psi,\Psi)=\mf_2,\ \ &{\rm{in}} \ \ \m,\\
( \p_{x_2}\psi, \p_{x_3}\psi)(0,x')=(u_{2,en}-N_2, u_{3,en}-N_3)(0,x'),\ \  \Psi(0,x')=\Phi_{en}(x'), &{\rm{on}}\ \ \Gamma_{0},\\
\p_{x_1}\psi(L,x')=u_{1,ex}(x')-\bar u(L), \ \ \Psi(L,x')=\Phi_{ex}(x')-\bar \Phi(L), \ \ &{\rm{on}}\ \ \Gamma_{L},\\
(n_2\p_{x_2} + n_3\p_{x_3})\psi(x_1,x')=(n_2\p_{x_2} + n_3\p_{x_3})\Psi(x_1,x')=0, \ \ &{\rm{on}}\ \ \Gamma_{w},
\end{cases}
\end{equation}
where the linear operators $L_1$ and $L_2$ are defined by
\begin{equation*}
\begin{aligned}
L_1( \psi,\Psi)&=\partial_{x_1}(\bar a_1(x_1)\p_{x_1} \psi)+\bar a_2(x_1)(\partial_{x_2}^2+\partial_{x_3}^2) \psi-\p_{x_1}(\bar a_3(x_1)\Psi),\\
L_2( \psi,\Psi)&=\Delta \Psi+\bar a_3(x_1)\p_{x_1}\psi+\bar a_4(x_1)\Psi,
\end{aligned}
\end{equation*}
and
\begin{equation*}
\begin{aligned}
\mf_1(x_1,x')=\partial_{x_1}(F_2-\bar a_1N_1)+\p_{x_2}(F_3-\bar a_2N_2)+\p_{x_3}(F_4-\bar a_2N_3), \ \mf_2(x_1,x')=F_5-\x a_3N_1,  \ (x_1,x')\in\m.
\end{aligned}
\end{equation*}
 \par It follows from trace theorem \cite[Theorem \rm{7.53}]{RA75} that $(N_2,N_3)(0,x')\in \left(H^{\frac72}(\Md)\right)^2$.
Since $\Md\subset \mathbb{R}^2$ is simply-connected, there exists a unique $f_1(x')\in H^{\frac92}(\Md)$ with zero mean $\iint_{\Md} f_1(x') \de x'=0$ such that $$(\p_{x_2} f_1,\p_{x_3}f_1)(x')=(u_{2,en}-N_2, u_{3,en}-N_3)(0,x'), \ \ x'\in \Md,$$
and it satisfies
\begin{equation}\label{dc21}
\begin{aligned}
\|f_1\|_{H^{\frac92}(\Md)}^2&=\|f_1\|_{L^2(\Md)}^2
+\|\n_{x'}f_1\|_{H^{\frac72}(\Md)}^2\leq  \mc(\Md)\|\n_{x'}f_1\|_{H^{\frac72}(\Md)}^2\\
&\leq \mc(\Md)\bigg(\|(N_2, N_3)\|_{H^{\frac72}(\Md)}+\|(u_{2,en}, u_{3,en})\|_{H_0^{4}(\Md)}\bigg)^2.
\end{aligned}
\end{equation}
Furthermore, one can verify
\begin{equation}\label{dc21-1}
 (n_2\p_{x_2} + n_3\p_{x_3})f_1=0 \ \ {\rm{on}}\ \ \p\Md.
 \end{equation}
Then \eqref{3-17-3-4} can be transformed into
\begin{equation}\label{3-ell}
\begin{cases}
L_1( \psi,\Psi)
=\mf_1, \  &{\rm{in}} \ \ \m,\\
L_2( \psi,\Psi)=\mf_2,\ \ &{\rm{in}} \ \ \m,\\
\psi(0,x')=f_1(x'),\ \  \Psi(0,x')=f_2(x'), &{\rm{on}}\ \ \Gamma_{0},\\
\p_{x_1}\psi(L,x')=f_3(x'), \ \ \Psi(L,x')=f_4(x'), \ \ &{\rm{on}}\ \ \Gamma_{L},\\
(n_2\p_{x_2} + n_3\p_{x_3})\psi(x_1,x')=(n_2\p_{x_2} + n_3\p_{x_3})\Psi(x_1,x')=0, \ \ &{\rm{on}}\ \ \Gamma_{w},
\end{cases}
\end{equation}
where
\begin{equation*}
f_2(x')=\Phi_{en}(x'), \ \ f_3(x')=u_{1,ex}(x')-\bar u(L),\ \   f_4(x')=\Phi_{ex}(x')-\bar \Phi(L), \ \ x'\in \Md.
\end{equation*}

\subsubsection{The $H^1$ energy estimates for the linearized elliptic system}
\label{3-1}\noindent
\par Define the following function space
\begin{equation*}
\mathbb H
=\left\{
(\zeta_1,\zeta_2)\in[H^1(\m)]^2:
\zeta_1=0\ \ {\rm{on}}\ \Gamma_0,\quad
\zeta_2=0\ \ {\rm{on}}\ \Gamma_0\cup\Gamma_L
\right\}.
\end{equation*}
For any $(\zeta_1,\zeta_2)\in \mathbb{H}$, there holds
\begin{equation}\label{3-31}
\iiint_{\m}
\bigg(
L_1(\psi,\Psi)\zeta_1+L_2(\psi,\Psi)\zeta_2
\bigg)\de x_1\de x'
=
\iiint_{\m}
\bigg(
\mf_1\zeta_1+\mf_2\zeta_2
\bigg)\de x_1\de x'.
\end{equation}
Set
\begin{equation*}
\h\psi=\psi-\psi_{bd}
\ \ {\rm{and}}\ \
\h\Psi=\Psi-\Psi_{bd}
\ \ {\rm{in}}\ \m
\end{equation*}
with
\begin{equation*}
\begin{aligned}
\psi_{bd}(x_1,x')&=f_1(x')+x_1f_3(x'),\ \
\Psi_{bd}(x_1,x')
={
\left(1-\frac{x_1}{L}\right)f_2(x')
+\frac{x_1}{L}f_4(x')},
\qquad (x_1,x')\in\m.
\end{aligned}
\end{equation*}
Then $(\h\psi,\h\Psi)$ satisfies
\begin{equation}\label{3-20}
\begin{cases}
L_1(\h\psi,\h\Psi)=\mf_3,
&{\rm{in}}\ \m,\\
L_2(\h\psi,\h\Psi)=\mf_4,
&{\rm{in}}\ \m,\\
\h\psi(0,x')=\h\Psi(0,x')=0,
&{\rm{on}}\ \Gamma_0,\\
\p_{x_1}\h\psi(L,x')=\h\Psi(L,x')=0,
&{\rm{on}}\ \Gamma_L,\\
(n_2\p_{x_2}+n_3\p_{x_3})\h\psi
=(n_2\p_{x_2}+n_3\p_{x_3})\h\Psi=0,
&{\rm{on}}\ \Gamma_w,
\end{cases}
\end{equation}
where
\begin{equation*}
\begin{aligned}
\mf_3(x_1,x')
&=\mf_1-L_1(\psi_{bd},\Psi_{bd}),\qquad
\mf_4(x_1,x')
=\mf_2-L_2(\psi_{bd},\Psi_{bd}),
\quad (x_1,x')\in\m.
\end{aligned}
\end{equation*}
For any $(\zeta_1,\zeta_2)\in\mathbb H$,
we have the following weak formulation for \eqref{3-20}:
\begin{equation}\label{3-34}
\mathcal B[(\h\psi,\h\Psi),(\zeta_1,\zeta_2)]
=
\langle(\mf_3,\mf_4),(\zeta_1,\zeta_2)\rangle,
\end{equation}
where
\begin{equation*}
\begin{aligned}
\mathcal B[(\h\psi,\h\Psi),(\zeta_1,\zeta_2)]
&=\iiint_{\m}
\bigg(
\x a_1(x_1)\p_{x_1}\h\psi\p_{x_1}\zeta_1
+\x a_2(x_1)
(\p_{x_2}\h\psi\p_{x_2}\zeta_1
+\p_{x_3}\h\psi\p_{x_3}\zeta_1)\\
&\qquad
-\x a_3(x_1)\h\Psi\p_{x_1}\zeta_1
+\p_{x_1}\h\Psi\p_{x_1}\zeta_2
+\p_{x_2}\h\Psi\p_{x_2}\zeta_2
+\p_{x_3}\h\Psi\p_{x_3}\zeta_2\\
&\qquad
-\x a_3(x_1)\p_{x_1}\h\psi\zeta_2
-\x a_4(x_1)\h\Psi\zeta_2
\bigg)\de x_1\de x',\\
\langle(\mf_3,\mf_4),(\zeta_1,\zeta_2)\rangle
&=-\iiint_{\m}
\bigg(\mf_3\zeta_1+\mf_4\zeta_2\bigg)\de x_1\de x'.
\end{aligned}
\end{equation*}

\begin{definition}
We call $(\psi,\Psi)$ a weak solution to \eqref{3-ell} if
$(\h\psi,\h\Psi)
=(\psi,\Psi)-(\psi_{bd},\Psi_{bd})\in\mathbb H$
satisfies \eqref{3-34} for any $(\zeta_1,\zeta_2)\in\mathbb H$.
\end{definition}

\begin{lemma}\label{le-h1}
Assume that the background solution satisfies the condition
\eqref{bck}. The linear boundary value problem
{\eqref{3-ell}} has a unique weak solution
$(\psi,\Psi)\in\left(H^1(\m)\right)^2$ satisfying
\begin{equation}\label{3-35}
\|(\psi,\Psi)\|_{H^1(\m)}
\leq \mc\left(
\|(\mf_1,\mf_2)\|_{L^2(\m)}
+\|f_2\|_{H^4(\Md)}
+\|(f_3,f_4)\|_{H^{3}(\Md)}
\right)
\end{equation}
for some positive constant $\mc$ depending only on the data
and $\delta_{sub}$.
\end{lemma}

\begin{proof}
The bilinear form $\mathcal B$ is bounded on
$\mathbb H\times\mathbb H$. We now show that it is coercive.
It is worth mentioning that, in contrast to previous works
on subsonic Euler-Poisson flows in semiconductor devices
\cite{BDX14,BDX16,BW18,WS19}, the mixed terms in
$\mathcal B[(\h\psi,\h\Psi),(\h\psi,\h\Psi)]$ cannot cancel
each other. Hence we first establish some precise estimates
for the mixed terms. It follows from the Cauchy inequality that
\begin{equation*}
\begin{aligned}
2\x a_3(x_1)\p_{x_1}\h\psi\h\Psi
&=2\frac{\bar\rho\bar u}{\bar c^2}\p_{x_1}\h\psi\h\Psi
=\sqrt{\bar\rho(1-\bar M^2)}\p_{x_1}\h\psi
\sqrt{\frac{\bar\rho}{1-\bar M^2}}
\frac{2\bar u}{\bar c^2}\h\Psi\\
&\leq \frac12\bar\rho(1-\bar M^2)(\p_{x_1}\h\psi)^2
+\frac{\bar\rho}{1-\bar M^2}
\frac{2\bar u^2}{(\bar c^2)^2}\h\Psi^2.
\end{aligned}
\end{equation*}
Then one has
\begin{equation}\label{3-36}
\begin{aligned}
&2\x a_3(x_1)\p_{x_1}\h\psi\h\Psi
+\x a_4(x_1){\h\Psi^2}=2\frac{\bar \rho \bar u}{\bar c^2}\p_{x_1}\h\psi\h\Psi+\frac{\bar \rho }{\bar c^2}\h\Psi^2\\
&\leq
\frac12\x a_1(x_1)(\p_{x_1}\h\psi)^2
+\frac{\bar\rho{(1+\bar M^2)}}
{(1-\bar M^2)\bar c^2}\h\Psi^2
\leq
\frac12\x a_1(x_1)(\p_{x_1}\h\psi)^2
+\frac{2\bar\rho}{\bar c^2-\bar u^2}\h\Psi^2.
\end{aligned}
\end{equation}
Note that $ \h\Psi(L,x')=0 $ for $x'\in \Md $, there holds
\begin{equation*}
\begin{aligned}
\h\Psi^2(x_1,x')
=\bigg(\int_{x_1}^{L}-\p_{x_1}\h\Psi(s,x')\de s\bigg)^2
\leq (L-x_1)\int_0^L(\p_{x_1}\h\Psi)^2(s,x')\de s,
\end{aligned}
\end{equation*}
from which one derives
\begin{equation}\label{3-37}
\iiint_{\m}\h\Psi^2\de x_1\de x'
\leq \frac{L^2}{2}\iiint_{\m}(\p_{x_1}\h\Psi)^2\de x_1\de x'.
\end{equation}
Then it follows from \eqref{bck}, \eqref{3-36}, and \eqref{3-37} that
\begin{equation*}
\begin{aligned}
\mathcal B[(\h\psi,\h\Psi),(\h\psi,\h\Psi)]
&=\iiint_{\m}
\bigg(
\x a_1(x_1)(\p_{x_1}\h\psi)^2
+\x a_2(x_1)(\p_{x_2}\h\psi)^2
+\x a_2(x_1)(\p_{x_3}\h\psi)^2\\
&\qquad
+(\p_{x_1}\h\Psi)^2+(\p_{x_2}\h\Psi)^2+(\p_{x_3}\h\Psi)^2
-2\x a_3(x_1)\p_{x_1}\h\psi\h\Psi
-\x a_4(x_1)\h\Psi^2
\bigg)\de x_1\de x'\\
\end{aligned}
\end{equation*}\begin{equation}\label{3-38}
\begin{aligned}
&\geq\iiint_{\m}
\bigg(
\frac12\x a_1(x_1)(\p_{x_1}\h\psi)^2
+\x a_2(x_1)(\p_{x_2}\h\psi)^2
+\x a_2(x_1)(\p_{x_3}\h\psi)^2\\
&\qquad
+(\p_{x_1}\h\Psi)^2
+(\p_{x_2}{\h\Psi})^2
+(\p_{x_3}{\h\Psi})^2
-\frac{2\bar\rho}{\bar c^2-\bar u^2}\h\Psi^2
\bigg)\de x_1\de x'\\
&\geq\iiint_{\m}
\bigg(
\frac12\x a_1(x_1)(\p_{x_1}\h\psi)^2
+\x a_2(x_1)(\p_{x_2}\h\psi)^2
+\x a_2(x_1)(\p_{x_3}\h\psi)^2\\
&\qquad
+(\p_{x_2}{\h\Psi})^2
+(\p_{x_3}{\h\Psi})^2
+\delta_{sub}(\p_{x_1}\h\Psi)^2
\bigg)\de x_1\de x'\\
&\geq \mc_1\iiint_{{\m}}
\bigl(|\n\h\psi|^2+|\n\h\Psi|^2\bigr)\de x_1\de x'.
\end{aligned}
\end{equation}
This, together with the Poincar\'e inequality, shows that
\begin{equation}\label{3-39}
\mathcal B[(\h\psi,\h\Psi),(\h\psi,\h\Psi)]
\geq \mc_1\|(\h\psi,\h\Psi)\|_{H^1(\m)}^2,
\end{equation}
where   $\mc_1>0$ is a constant depending only on the data and $\delta_{sub}$.

\par For every $(\zeta_1,\zeta_2)\in\mathbb H$, the H\"older
inequality gives
\begin{equation}\label{3-40}
\left|\langle(\mf_3,\mf_4),(\zeta_1,\zeta_2)\rangle\right|
\leq
\mc_2\|(\zeta_1,\zeta_2)\|_{H^1(\m)}
\|(\mf_3,\mf_4)\|_{L^2(\m)}.
\end{equation}
By the Lax-Milgram theorem, there exists a unique
$(\h\psi,\h\Psi)\in\mathbb H$ satisfying \eqref{3-34}.
Taking $(\zeta_1,\zeta_2)=(\h\psi,\h\Psi)$ in
\eqref{3-34} and using \eqref{3-39}-\eqref{3-40} give
\begin{equation}\label{3-41}
\|(\h\psi,\h\Psi)\|_{H^1(\m)}
\leq \frac{\mc_2}{\mc_1}\|(\mf_3,\mf_4)\|_{L^2(\m)}.
\end{equation}
Then the definitions of
$(\mf_3,\mf_4)$ give
\begin{equation*}
\|(\psi,\Psi)\|_{H^1(\m)}
\leq \mc\left(
\|(\mf_1,\mf_2)\|_{L^2(\m)}
+\|f_1\|_{H^{\frac92}(\Md)}
+\|f_2\|_{H^4(\Md)}
+\|(f_3,f_4)\|_{H^{3}(\Md)}
\right),
\end{equation*}
where $\mc>0$ depends only on the data and $\delta_{sub}$.
\end{proof}
\subsubsection{The  higher order energy estimates for the linearized elliptic system  }\label{3-2-well}\noindent
\par In the following, we use the method of separation of variables
to derive {higher order derivative estimates}
for the weak solution.
\begin{lemma}\label{pro6}
Assume that the background solution satisfies the condition
\eqref{bck}. There exists a constant $\mc$ depending on
the data and $\delta_{sub}$ such that the weak solution
$(\psi,\Psi)$ obtained in Lemma \ref{le-h1} satisfies
\begin{equation}\label{4-46}
\begin{aligned}
\|\psi\|_{H_\ast^5(\m)}+\|\Psi\|_{H_\ast^4(\m)}
&\leq \mc\bigg(
\|\mf_1\|_{H_\ast^3(\m)}
+\|\mf_2\|_{H^2(\m)}
+\|\mf_2(0,\cdot)\|_{H^2(\Md)}\\
&\qquad
+\|f_1\|_{H^{9/2}(\Md)}
+\|f_2\|_{H^4(\Md)}
+\|(f_3,f_4)\|_{H^{3}(\Md)}
\bigg).
\end{aligned}
\end{equation}
\end{lemma}
\begin{proof}
The proof is divided into five steps.
\par {\bf Step 1. The Fourier series expansion.}
\par Let $\{\vartheta_j(x')\}_{j=0}^{\infty}$
be a family of all eigenfunctions associated to the eigenvalue problem
\begin{equation}\label{ei}
\begin{cases}
-(\p_{x_2}^2+\p_{x_3}^2)u(x')
=\lambda u(x'),
&x'\in\Md,\\
(n_2\p_{x_2}+n_3\p_{x_3})u=0,
&\text{on }\p\Md.
\end{cases}
\end{equation}
It is well-known that the eigenvalue problem \eqref{ei}
has a family of eigenvalues
$0=\lambda_0<\lambda_1\leq\lambda_2\leq\cdots$
and $\lambda_j\to+\infty$ as $j\to+\infty$,
with corresponding {eigenfunctions}
$(\vartheta_j(x'))_{j=0}^{\infty}$,
which constitute an orthonormal basis in $L^2(\Md)$
and an orthogonal basis in $H^1(\Md)$.

\par Since
$(\mf_1,\mf_2,f_1,f_2,f_3,f_4)
\in H_\ast^3(\m)\times H^2(\m)
\times H^{\frac92}(\Md)
{\times H^4(\Md)\times(H^3(\Md))^2}$,
we have the following $L^2$ expansions:
\begin{equation*}
\begin{aligned}
\mf_i(x_1,x')
=\sum_{j=0}^{\infty}
\mf_{i,j}(x_1)\vartheta_j(x'),
\quad i=1,2,\ \
f_l(x')
=\sum_{j=0}^{\infty}f_{l,j}\vartheta_j(x'),
\quad l=1,2,3,4,
\end{aligned}
\end{equation*}
where
\begin{equation*}
\begin{aligned}
\mf_{i,j}(x_1)
=\iint_{\Md}\mf_i(x_1,x')\vartheta_j(x')\de x',
\quad x_1\in[0,L],\ \
f_{l,j}
=\iint_{\Md}f_l(x')\vartheta_j(x')\de x'.
\end{aligned}
\end{equation*}
{
Then $(\mf_{1,j},\mf_{2,j})\in \left(H^2(0,L)\right)^2$ and
$\mf_{1,j}\in H^3(0,L-d)$ for every $0<d<L$.
}
Furthermore,
\begin{equation*}
\begin{aligned}
\|\mf_i\|_{L^2(\m)}^2
=\int_0^L\sum_{j=0}^{\infty}
|\mf_{i,j}|^2\de x_1,\ \
\|\mf_i\|_{H^1(\m)}^2
=\int_0^L\sum_{j=0}^{\infty}
\left(
|\mf_{i,j}'|^2+\lambda_j|\mf_{i,j}|^2
\right)\de x_1
+\|\mf_i\|_{L^2(\m)}^2,
\quad i=1,2.
\end{aligned}
\end{equation*}
For the axial derivatives, Parseval's identity gives
\begin{gather*}
\|\p_{x_1}^k\mf_1\|_{L^2(\m)}^2
=\int_0^L\sum_{j=0}^{\infty}
|\mf_{1,j}^{(k)}|^2\de x_1,
\ \ k=0,1,2,\ \
\|\p_{x_1}^k\mf_2\|_{L^2(\m)}^2
=\int_0^L\sum_{j=0}^{\infty}
|\mf_{2,j}^{(k)}|^2\de x_1,
\ \ k=0,1,2,\\
\|\p_{x_1}^3\mf_1\|_{L^2(\m_{L-d})}^2
=\int_0^{L-d}\sum_{j=0}^\infty|\mf_{1,j}^{(3)}|^2\de x_1,\ \ 0<d<L.
\end{gather*}
For the boundary data, one has
\begin{equation*}
\|f_l\|_{H^1(\Md)}^2
=\sum_{j=0}^{\infty}
(1+\lambda_j)|f_{l,j}|^2,
\ \ l=1,2,3,4.
\end{equation*}
Note that $(\psi,\Psi)\in(H^1(\m))^2$.
Then $(\psi,\Psi)$ can be represented as
\begin{equation*}
\psi(x_1,x')
=\sum_{j=0}^{\infty}A_j(x_1)\vartheta_j(x'),
\quad
\Psi(x_1,x')
=\sum_{j=0}^{\infty}B_j(x_1)\vartheta_j(x'),
\quad (x_1,x')\in\m,
\end{equation*}
where
\begin{equation*}
\begin{aligned}
A_j(x_1)
=\iint_{\Md}\psi(x_1,x')\vartheta_j(x')\de x',\ \
B_j(x_1)
=\iint_{\Md}\Psi(x_1,x')\vartheta_j(x')\de x',
\quad x_1\in[0,L].
\end{aligned}
\end{equation*}
Then $(A_j,B_j)\in\bigg(H^1([0,L])\bigg)^2$.
Furthermore, it follows from \eqref{3-ell} that
\begin{equation*}
\begin{cases}
(\x a_1A_j')'-\x a_2\lambda_jA_j
=\mf_{1,j}+(\bar a_3B_j)',
&x_1\in(0,L),\\
B_j''-\lambda_jB_j
=\mf_{2,j}-\bar a_3A_j'-\x a_4B_j,
&x_1\in(0,L),\\
A_j(0)=f_{1,j},\quad A_j'(L)=f_{3,j},\\
B_j(0)=f_{2,j},\quad B_j(L)=f_{4,j}.
\end{cases}
\end{equation*}
By applying the argument of Lemma \ref{le-h1}, there holds
\begin{equation}\label{dc26-4}
\begin{aligned}
&\int_0^L
\left(
|A_j'|^2+(1+\lambda_j)|A_j|^2
+(1+\lambda_j)|B_j|^2+|B_j'|^2
\right)\de x_1\\
&\quad\leq
\mc\bigg(
\int_0^L
\left(|\mf_{1,j}|^2+|\mf_{2,j}|^2\right)\de x_1
+
(1+\lambda_j)\sum_{l=1}^4|f_{l,j}|^2
\bigg),
\end{aligned}
\end{equation}
where $\mc$ is independent of $j$.

\par {\bf Step 2. The $H^2$ estimate for $\Psi$.}
\par  By choosing $\zeta_1=0$ in
{the weak formulation \eqref{3-34}},
$\Psi$ can be regarded as a weak solution to the problem
\begin{equation}\label{3-ell-e1}
\begin{cases}
\Delta\Psi+\bar a_4(x_1)\Psi
=\mf_2-\bar a_3(x_1)\p_{x_1}\psi,
&{\rm{in}}\ \m,\\
\Psi(0,x')=f_2(x'),
&{\rm{on}}\ \Gamma_0,\\
\Psi(L,x')=f_4(x'),
&{\rm{on}}\ \Gamma_L,\\
(n_2\p_{x_2}+n_3\p_{x_3})\Psi(x_1,x')=0,
&{\rm{on}}\ \Gamma_w.
\end{cases}
\end{equation}
Then $B_j(x_1)$ satisfies
\begin{equation}\label{4-51}
\begin{cases}
B_j''-\lambda_jB_j
=\e\mf_{2,j}
:=\mf_{2,j}-\bar a_3A_j'-\x a_4B_j,
\ \ x_1\in(0,L),\\
B_j(0)=f_{2,j},\quad B_j(L)=f_{4,j}.
\end{cases}
\end{equation}
Next, we decompose
$B_j(x_1)=B_{j,1}(x_1)+B_{j,2}(x_1)$,
where $B_{j,1}(x_1)$ and $B_{j,2}(x_1)$ satisfy
\begin{equation}\label{4-52-A}
\begin{cases}
B_{j,1}''-\lambda_jB_{j,1}=0,
\quad x_1\in(0,L),\\
B_{j,1}(0)=f_{2,j},\quad B_{j,1}(L)=f_{4,j},
\end{cases}
\end{equation}
and
\begin{equation}\label{4-53}
\begin{cases}
B_{j,2}''-\lambda_jB_{j,2}
=\e\mf_{2,j},
\quad x_1\in(0,L),\\
B_{j,2}(0)=0,\quad B_{j,2}(L)=0,
\end{cases}
\end{equation}
respectively.

\par {\bf Step 2.1. The  estimates for $B_{j,1}$.}
\par For $j\geq1$, one can solve \eqref{4-52-A}
to obtain that $B_{j,1}(x_1)$ has the form
\begin{equation*}
\begin{aligned}
B_{j,1}(x_1)
&=\frac{f_{4,j}}
{e^{\sqrt{\lambda_j}L}-e^{-\sqrt{\lambda_j}L}}
\bigg(
e^{\sqrt{\lambda_j}x_1}
-e^{-\sqrt{\lambda_j}x_1}
\bigg)+
\frac{f_{2,j}}
{e^{\sqrt{\lambda_j}L}-e^{-\sqrt{\lambda_j}L}}
\bigg(
e^{-\sqrt{\lambda_j}(x_1-L)}
-e^{\sqrt{\lambda_j}(x_1-L)}
\bigg).
\end{aligned}
\end{equation*}
Using the equation in
{\eqref{4-52-A}},
simple calculations show that
\begin{equation}\label{dc26}
\begin{aligned}
&\int_0^L\bigg(
|B_{j,1}^{(4)}|^2
+\lambda_j|B_{j,1}^{(3)}|^2
+\lambda_j^2|B_{j,1}''|^2
+2\lambda_j^3|B_{j,1}'|^2
+\lambda_j^4|B_{j,1}|^2
\bigg)\de x_1\\
&\quad=
3\lambda_j^3\int_0^L
\bigg(
|B_{j,1}'|^2+\lambda_j|B_{j,1}|^2
\bigg)\de x_1=
3\lambda_j^3
\bigg(
B_{j,1}(L)B_{j,1}'(L)
-B_{j,1}(0)B_{j,1}'(0)
\bigg)\\
&\quad{=
3\lambda_j^{\frac72}
\bigg(
\frac{e^{\sqrt{\lambda_j}L}
      +e^{-\sqrt{\lambda_j}L}}
     {e^{\sqrt{\lambda_j}L}
      -e^{-\sqrt{\lambda_j}L}}
(f_{2,j}^2+f_{4,j}^2)
-\frac{4f_{2,j}f_{4,j}}
{e^{\sqrt{\lambda_j}L}
-e^{-\sqrt{\lambda_j}L}}
\bigg)}\\
&\quad\leq
\mc\bigg(
(1+\lambda_j)^{\frac72}f_{4,j}^2
+(1+\lambda_j)^{\frac72}f_{2,j}^2
\bigg).
\end{aligned}
\end{equation}
Similarly, one can derive
\begin{equation}\label{dc26-1}
\begin{cases}
\int_0^L\bigg(
|B_{j,1}^{(3)}|^2
+\lambda_j|B_{j,1}''|^2
+\lambda_j^2|B_{j,1}'|^2
+\lambda_j^3|B_{j,1}|^2
\bigg)\de x_1
\leq
\mc(1+\lambda_j)^{{\frac52}}
(f_{4,j}^2+f_{2,j}^2),\\
\int_0^L\bigg(
|B_{j,1}''|^2
+\lambda_j|B_{j,1}'|^2
+\lambda_j^2|B_{j,1}|^2
\bigg)\de x_1
\leq
\mc(1+\lambda_j)^{{\frac32}}
(f_{4,j}^2+f_{2,j}^2),\\
\int_0^L\bigg(
|B_{j,1}'|^2
+\lambda_j|B_{j,1}|^2
+|B_{j,1}|^2
\bigg)\de x_1\leq
\mc(1+\lambda_j)^{{\frac12}}
(f_{4,j}^2+f_{2,j}^2).
\end{cases}
\end{equation}
For $j=0$, one has
\[
B_{0,1}(x_1)
=\frac{L-x_1}{L}f_{2,0}
+\frac{x_1}{L}f_{4,0},
\]
which yields
\[
\sum_{i=0}^4
\|B_{0,1}^{(i)}\|_{L^2(0,L)}^2
\leq C(L)(f_{2,0}^2+f_{4,0}^2).
\]
 The constants are independent of $j$.
\par {\bf Step 2.2. The $H^2$ estimate for $B_{j,2}$.}
\par Squaring the equation in \eqref{4-53}
and integrating over $[0,L]$ gives
\[
\int_0^L
\bigg(
|B_{j,2}''|^2
+2\lambda_j|B_{j,2}'|^2
+\lambda_j^2|B_{j,2}|^2
\bigg)\de x_1
=
\int_0^L|\e\mf_{2,j}|^2\de x_1.
\]
Together with \eqref{dc26-4}, this yields
\begin{equation}\label{4-52}
\begin{aligned}
&\int_0^L\bigg(
|B_{j,2}''|^2
+\lambda_j|B_{j,2}'|^2
+\lambda_j^2|B_{j,2}|^2
\bigg)\de x_1\leq
\int_0^L{|\e\mf_{2,j}|^2}\de x_1\\
&\quad\leq
\mc\int_0^L
\bigg(
|\mf_{2,j}|^2+|B_j|^2+|A_j'|^2
\bigg)\de x_1\\
&\leq
\mc\bigg(
\int_0^L
\bigg(
|\mf_{1,j}|^2+|\mf_{2,j}|^2
\bigg)\de x_1
+
{
(1+\lambda_j)\sum_{l=1}^4|f_{l,j}|^2}
\bigg).
\end{aligned}
\end{equation}
For $j=0$, $\lambda_0=0$.
It follows from {\eqref{4-53}}
and the Poincar\'e inequality that
\begin{equation*}
\int_0^L(B_{0,2}')^2\de x_1
=
-\int_0^L\e\mf_{2,0}B_{0,2}\de x_1
\leq
\mc\|\e\mf_{2,0}\|_{L^2(0,L)}
\|B_{0,2}'\|_{L^2(0,L)}.
\end{equation*}
Thus, using {\eqref{4-53}}
and the Poincar\'e inequality again, one obtains
\begin{equation}\label{an2}
\begin{aligned}
&\int_0^L
\bigg(
|B_{0,2}''|^2+|B_{0,2}'|^2+|B_{0,2}|^2
\bigg)\de x_1\leq
\mc\int_0^L|\e\mf_{2,0}|^2\de x_1\\
&\quad\leq
\mc\bigg(
\int_0^L\sum_{i=1}^2|\mf_{i,0}|^2\de x_1
+\sum_{l=1}^4|f_{l,0}|^2
\bigg).
\end{aligned}
\end{equation}
Noting that $f_2,f_4\in H^2(\Md)$ and
$(n_2\p_{x_2} + n_3\p_{x_3})f_2=(n_2\p_{x_2} + n_3\p_{x_3})f_4=0$ on $\partial\Md$,
Green's identity gives
\[
\begin{aligned}
\iint_{\Md}\Delta_{x'}f_l\,\vartheta_j\de x'
=-\iint_{\Md}
\n_{x'}f_l\cdot\n_{x'}\vartheta_j\de x'
=\iint_{\Md}f_l\Delta_{x'}\vartheta_j\de x'
=-\lambda_jf_{l,j}.
\end{aligned}
\]
Thus it follows from  Parseval's identity that
\[
\|f_l\|_{L^2(\Md)}^2
=\sum_{j=0}^{\infty}|f_{l,j}|^2 \ \ {\rm{and}} \ \
\|\Delta_{x'}f_l\|_{L^2(\Md)}^2
=\sum_{j=0}^{\infty}\lambda_j^2|f_{l,j}|^2.
\]
Moreover, integration by parts yields
\[
\begin{aligned}
\|\n_{x'}f_l\|_{L^2(\Md)}^2
&=-\iint_{\Md}f_l\Delta_{x'}f_l\de x'
=\sum_{j=0}^{\infty}\lambda_j|f_{l,j}|^2.
\end{aligned}
\]
Consequently, for $l=2,4$, one has
\begin{equation}\label{an2-bo}
\begin{aligned}
&\sum_{j=0}^{\infty}
(1+\lambda_j)^{\frac32}|f_{l,j}|^2
\leq
\sum_{j=0}^{\infty}
(1+2\lambda_j+\lambda_j^2)|f_{l,j}|^2\\
&=\|f_l\|_{L^2(\Md)}^2
+2\|\n_{x'}f_l\|_{L^2(\Md)}^2
+\|\Delta_{x'}f_l\|_{L^2(\Md)}^2
\leq\mc\|f_l\|_{H^2(\Md)}^2.
\end{aligned}
\end{equation}
For almost every $x_1$, the elliptic  estimates for the Neumann problem
\cite[Theorems 2.4.2.7 and 2.5.1.1]{Grisvard85} on $\Md$
give
\[
\|\Psi(x_1,\cdot)\|_{H^2(\Md)}^2
\leq
\mc\left(
\|\Delta_{x'}\Psi(x_1,\cdot)\|_{L^2(\Md)}^2
+\|\Psi(x_1,\cdot)\|_{L^2(\Md)}^2
\right).
\]
Together with Parseval's identity yields
\[
\|\Psi\|_{H^2(\m)}^2
\leq
\mc\int_0^L\sum_{j=0}^{\infty}
\bigg(
|B_j''|^2
+(1+\lambda_j)|B_j'|^2
+(1+\lambda_j)^2|B_j|^2
\bigg)\de x_1.
\]
{
Combining \eqref{dc26-1}, \eqref{4-52}, \eqref{an2},
\eqref{an2-bo}, the estimate for $B_{0,1}$, and \eqref{3-35}
gives
}
\begin{equation}\label{an27}
\begin{aligned}
\|\Psi\|_{H^2(\m)}^2
&\leq
\mc\bigg(
\int_0^L\sum_{j=0}^{\infty}
{|\e\mf_{2,j}|^2}\de x_1
+
{
\sum_{j=0}^{\infty}
(1+\lambda_j)^{\frac32}
(f_{2,j}^2+f_{4,j}^2)}
+\|\Psi\|_{H^1(\m)}^2
\bigg)\\
&{\leq
\mc\bigg(
\|\mf_2\|_{L^2(\m)}^2
+\|(\psi,\Psi)\|_{H^1(\m)}^2
+\|(f_2,f_4)\|_{H^2(\Md)}^2
\bigg)}\\
&\leq
\mc\left(
\|(\mf_1,\mf_2)\|_{L^2(\m)}
+\|f_1\|_{H^{\frac92}(\Md)}
+\|f_2\|_{H^4(\Md)}+\|(f_3,f_4)\|_{H^3(\Md)}
\right)^2.
\end{aligned}
\end{equation}
\par {\bf Step 3. The $H^3$ estimate for $\psi$.}
\par  By choosing $\zeta_2=0$ in
the weak formulation \eqref{3-34},
$\psi$ can be regarded as a weak solution to the problem
\begin{equation}\label{3-ell-e3}
\begin{cases}
\p_{x_1}(\bar a_1(x_1)\p_{x_1}\psi)
+\bar a_2(x_1)(\p_{x_2}^2+\p_{x_3}^2)\psi
=\mf_1+\p_{x_1}(\bar a_3(x_1)\Psi),
&{\rm{in}}\ \m,\\
\psi(0,x')=f_1(x'),
&{\rm{on}}\ \Gamma_0,\\
\p_{x_1}\psi(L,x')=f_3(x'),
&{\rm{on}}\ \Gamma_L,\\
(n_2\p_{x_2}+n_3\p_{x_3})\psi(x_1,x')=0,
&{\rm{on}}\ \Gamma_w.
\end{cases}
\end{equation}
Then $A_j(x_1)$ satisfies
\begin{equation}\label{4-51-3}
\begin{cases}
(\x a_1A_j')'-\x a_2\lambda_jA_j
=\mf_{1,j}+(\bar a_3B_j)',
\quad x_1\in(0,L),\\
A_j(0)=f_{1,j},\quad A_j'(L)=f_{3,j}.
\end{cases}
\end{equation}
Similar to {\bf Step 2}, we decompose
$A_j(x_1)=A_{j,1}(x_1)+A_{j,2}(x_1)$,
where $A_{j,1}(x_1)$ and $A_{j,2}(x_1)$ satisfy
\begin{equation}\label{4-52-3}
\begin{cases}
A_{j,1}''-\lambda_jA_{j,1}=0,
\quad x_1\in(0,L),\\
A_{j,1}(0)=f_{1,j},\quad A_{j,1}'(L)=f_{3,j},
\end{cases}
\end{equation}
and
\begin{equation}\label{4-53-s}
\begin{cases}
\begin{aligned}
(\x a_1A_{j,2}')'-\x a_2\lambda_jA_{j,2}
=\e\mf_{1,j} :=\mf_{1,j}+(\bar a_3B_j)'
-(\x a_1A_{j,1}')'
+\x a_2\lambda_jA_{j,1},\ \ x_1\in(0,L),\\
\end{aligned}\\
A_{j,2}(0)=0,\quad A_{j,2}'(L)=0,
\end{cases}
\end{equation}
respectively.

\par {\bf Step 3.1. {Estimates for $A_{j,1}$.}}
\par For $j\geq1$, the function $A_{j,1}(x_1)$
has the form
\begin{equation*}
\begin{aligned}
A_{j,1}(x_1)
=
\frac{f_{3,j}
\left(e^{\sqrt{\lambda_j}x_1}
-e^{-\sqrt{\lambda_j}x_1}\right)}
{\sqrt{\lambda_j}
\left(e^{\sqrt{\lambda_j}L}
+e^{-\sqrt{\lambda_j}L}\right)}
+
\frac{f_{1,j}
\left(e^{-\sqrt{\lambda_j}(x_1-L)}
+e^{\sqrt{\lambda_j}(x_1-L)}\right)}
{e^{\sqrt{\lambda_j}L}+e^{-\sqrt{\lambda_j}L}}.
\end{aligned}
\end{equation*}
Using the equation in \eqref{4-52-3},
simple calculations give
\begin{equation}\label{dc26-a}
\begin{aligned}
&\int_0^L\bigg(
|A_{j,1}^{(5)}|^2
+\lambda_j|A_{j,1}^{(4)}|^2
+\lambda_j^2|A_{j,1}^{(3)}|^2
+2\lambda_j^3|A_{j,1}''|^2
+2\lambda_j^4|A_{j,1}'|^2
+\lambda_j^5|A_{j,1}|^2
\bigg)\de x_1\\
&=
4\lambda_j^4\int_0^L
\left(
|A_{j,1}'|^2+\lambda_j|A_{j,1}|^2
\right)\de x_1=
4\lambda_j^4
\left(
A_{j,1}(L)A_{j,1}'(L)
-A_{j,1}(0)A_{j,1}'(0)
\right)\\
&=
\frac{
4\lambda_j^{\frac92}f_{1,j}^2
+4\lambda_j^{\frac72}f_{3,j}^2}
{e^{\sqrt{\lambda_j}L}+e^{-\sqrt{\lambda_j}L}}
\left(
e^{\sqrt{\lambda_j}L}-e^{-\sqrt{\lambda_j}L}
\right)\leq
\mc\left(
(1+\lambda_j)^{\frac92}f_{1,j}^2
+(1+\lambda_j)^{\frac72}f_{3,j}^2
\right).
\end{aligned}
\end{equation}
Similarly, one can derive
\begin{equation}\label{dc26-b}
\begin{cases}
\int_0^L\bigg(
|A_{j,1}^{(4)}|^2
+\lambda_j|A_{j,1}^{(3)}|^2
+\lambda_j^2|A_{j,1}''|^2
+\lambda_j^3|A_{j,1}'|^2
+\lambda_j^4|A_{j,1}|^2
\bigg)\de x_1
\leq
\mc\left(
(1+\lambda_j)^{{\frac72}}f_{1,j}^2
+(1+\lambda_j)^{{\frac52}}f_{3,j}^2
\right),\\
\int_0^L\bigg(
|A_{j,1}^{(3)}|^2
+\lambda_j|A_{j,1}''|^2
+\lambda_j^2|A_{j,1}'|^2
+\lambda_j^3|A_{j,1}|^2
\bigg)\de x_1\leq
\mc\left(
(1+\lambda_j)^{{\frac52}}f_{1,j}^2
+(1+\lambda_j)^{{\frac32}}f_{3,j}^2
\right),\\
\int_0^L\bigg(
|A_{j,1}''|^2
+\lambda_j|A_{j,1}'|^2
+\lambda_j^2|A_{j,1}|^2
\bigg)\de x_1\leq
\mc\left(
(1+\lambda_j)^{{\frac32}}f_{1,j}^2
+(1+\lambda_j)^{{\frac12}}f_{3,j}^2
\right),\\
\int_0^L\bigg(
|A_{j,1}'|^2
+\lambda_j|A_{j,1}|^2
+|A_{j,1}|^2
\bigg)\de x_1\leq
\mc\left(
(1+\lambda_j)^{{\frac12}}f_{1,j}^2
+(1+\lambda_j)^{{\frac12}}f_{3,j}^2
\right).
\end{cases}
\end{equation}
For $j=0$, one has
\[
A_{0,1}(x_1)=f_{1,0}+x_1f_{3,0},
\]
which gives
\[
\sum_{i=0}^5\|A_{0,1}^{(i)}\|_{L^2(0,L)}^2
\leq C(L)(f_{1,0}^2+f_{3,0}^2).
\]
 The constants are independent of $j$.
\newpage
\par {\bf Step 3.2. Estimates for $A_{j,2}$.}
\par Multiplying \eqref{4-53-s} by $-A_{j,2}$
and integrating by parts give
\[
\int_0^L
\left(
\x a_1|A_{j,2}'|^2
+\x a_2\lambda_j|A_{j,2}|^2
\right)\de x_1
=
-\int_0^L\e\mf_{1,j}A_{j,2}\de x_1.
\]
Note that $A_{j,2}(0)=0$ and $\x a_1,\x a_2$
are uniformly positive, the Poincar\'e inequality yields
\[
\begin{aligned}
(1+\lambda_j)\|A_{j,2}\|_{L^2(0,L)}
\leq\mc\|\e\mf_{1,j}\|_{L^2(0,L)},\
(1+\lambda_j)\|A_{j,2}'\|_{L^2(0,L)}^2
\leq\mc\|\e\mf_{1,j}\|_{L^2(0,L)}^2.
\end{aligned}
\]
Using
$\x a_1A_{j,2}''
=\e\mf_{1,j}-\x a_1'A_{j,2}'
+\x a_2\lambda_jA_{j,2},
$
we therefore obtain
\begin{equation}\label{dc26-c}
\begin{aligned}
&\int_0^L\bigg(
|A_{j,2}''|^2
+(1+\lambda_j)|A_{j,2}'|^2
+(1+\lambda_j)^2|A_{j,2}|^2
\bigg)\de x_1
\leq
\mc\int_0^L|\e\mf_{1,j}|^2\de x_1.
\end{aligned}
\end{equation}
For $j=0$, differentiating the equation once gives
\begin{equation}\label{an2-a}
\int_0^L\sum_{i=0}^3|A_{0,2}^{(i)}|^2\de x_1
\leq
\mc\int_0^L
\left(
|\e\mf_{1,0}'|^2+|\e\mf_{1,0}|^2
\right)\de x_1.
\end{equation}
Since $(n_2\p_{x_2} + n_3\p_{x_3})f_1=(n_2\p_{x_2} + n_3\p_{x_3})f_3=0$ on $\partial\Md$,
the same arguments as in Step 2 give
\begin{equation}\label{dc26-boundary-h2}
\sum_{j=0}^{\infty}
(1+\lambda_j)^{3/2}|f_{l,j}|^2
\leq\mc\|f_l\|_{H^2(\Md)}^2,\quad l=1,3.
\end{equation}
By \eqref{4-53-s}, the second-order estimate in \eqref{dc26-b},
and the estimate for $A_{0,1}$, one gets
\begin{equation}\label{dc26-source-h2}
\begin{aligned}
\int_0^L\sum_{j=0}^\infty|\e\mf_{1,j}|^2\de x_1
&\leq \mc\bigg(
\|\mf_1\|_{L^2(\m)}^2+\|\Psi\|_{H^1(\m)}^2
+\sum_{j=0}^\infty
\left[(1+\lambda_j)^{3/2}|f_{1,j}|^2
+(1+\lambda_j)^{1/2}|f_{3,j}|^2\right]\bigg).
\end{aligned}
\end{equation}
Using the Fourier expansion of $\psi$ and
$A_j=A_{j,1}+A_{j,2}$, we have
\begin{equation}\label{an27-A}
\begin{aligned}
\|\psi\|_{H^2(\m)}^2
&\leq\mc\int_0^L\sum_{j=0}^\infty
\left(|A_j''|^2+(1+\lambda_j)|A_j'|^2
+(1+\lambda_j)^2|A_j|^2\right)\de x_1\\
&\leq\mc\bigg(
\int_0^L\sum_{j=0}^\infty|\e\mf_{1,j}|^2\de x_1+\sum_{j=0}^\infty
\left[(1+\lambda_j)^{3/2}|f_{1,j}|^2
+(1+\lambda_j)^{1/2}|f_{3,j}|^2\right]\bigg)\\
&\leq\mc\left(
\|\mf_1\|_{L^2(\m)}^2+\|\Psi\|_{H^1(\m)}^2
+\|(f_1,f_3)\|_{H^2(\Md)}^2\right)\\
&\leq\mc\left(
\|(\mf_1,\mf_2)\|_{L^2(\m)}
+\|f_1\|_{H^{\frac92}(\Md)}
+{\|f_2\|_{H^4(\Md)}+\|(f_3,f_4)\|_{H^3(\Md)}}
\right)^2.
\end{aligned}
\end{equation}
The second inequality follows from \eqref{dc26-b},
the estimate for $A_{0,1}$, and \eqref{dc26-c}.
The last two follow from \eqref{dc26-boundary-h2},
\eqref{dc26-source-h2}, and \eqref{3-35}.

\par Next, differentiating \eqref{4-53-s} gives
\begin{equation*}
\x a_1A_{j,2}^{(3)}
=
\e\mf_{1,j}'
-2\x a_1'A_{j,2}''
-\x a_1''A_{j,2}'
+\x a_2\lambda_jA_{j,2}'
+\lambda_j\x a_2'A_{j,2}.
\end{equation*}
Multiplying \eqref{dc26-c} by $1+\lambda_j$
and using this identity yields
\begin{equation}\label{dc26-c-b}
\begin{aligned}
&\int_0^L\bigg(
|A_{j,2}^{(3)}|^2
+(1+\lambda_j)|A_{j,2}''|^2
+(1+\lambda_j)^2|A_{j,2}'|^2
+(1+\lambda_j)^3|A_{j,2}|^2
\bigg)\de x_1\\
&\quad\leq
\mc\int_0^L
\bigg(
|\e\mf_{1,j}'|^2
+(1+\lambda_j)|\e\mf_{1,j}|^2
\bigg)\de x_1.
\end{aligned}
\end{equation}
Here
\[
\e\mf_{1,j}'
=
\mf_{1,j}'
+(\bar a_3B_j)''
-(\x a_1A_{j,1}')''
+\lambda_j(\x a_2A_{j,1})'.
\]
Using \eqref{dc26-b} and the estimate for $A_{0,1}$ gives
\begin{equation}\label{dc26-source}
\begin{aligned}
&\int_0^L
\bigg(
|\e\mf_{1,j}'|^2
+(1+\lambda_j)|\e\mf_{1,j}|^2
\bigg)\de x_1\\
&\quad\leq
\mc\int_0^L\bigg(
|\mf_{1,j}'|^2
+(1+\lambda_j)|\mf_{1,j}|^2
+|B_j''|^2
+(1+\lambda_j)|B_j'|^2
+(1+\lambda_j)^2|B_j|^2
\bigg)\de x_1\\
&\qquad+
\mc\bigg(
(1+\lambda_j)^{\frac52}|f_{1,j}|^2
+(1+\lambda_j)^{\frac32}|f_{3,j}|^2
\bigg).
\end{aligned}
\end{equation}
To sum these estimates, note that
$(n_2\p_{x_2}+n_3\p_{x_3})f_1
=(n_2\p_{x_2}+n_3\p_{x_3})\vartheta_j=0$
on $\partial\Md$.
Hence Green's identity gives
\[
\begin{aligned}
\iint_{\Md}\Delta_{x'}f_1\,\vartheta_j\de x'
=-\iint_{\Md}
\n_{x'}f_1\cdot\n_{x'}\vartheta_j\de x'
=\iint_{\Md}f_1\Delta_{x'}\vartheta_j\de x'
=-\lambda_jf_{1,j}.
\end{aligned}
\]
Since $\Delta_{x'}f_1\in H^1(\Md)$,
the $H^1$ expansion in the Neumann eigenfunctions yields
\[
\begin{aligned}
\|\Delta_{x'}f_1\|_{H^1(\Md)}^2
&=\sum_{j=0}^{\infty}(1+\lambda_j)
\left|
\iint_{\Md}\Delta_{x'}f_1\,\vartheta_j\de x'
\right|^2
=\sum_{j=0}^{\infty}
(1+\lambda_j)\lambda_j^2|f_{1,j}|^2.
\end{aligned}
\]
Using
$(1+\lambda_j)^3
\leq4\big(1+(1+\lambda_j)\lambda_j^2\big)$
and Parseval's identity, we obtain
\begin{equation}\label{dc26-boundary}
\begin{aligned}
\sum_{j=0}^{\infty}
(1+\lambda_j)^{\frac52}|f_{1,j}|^2
&\leq
\sum_{j=0}^{\infty}
(1+\lambda_j)^3|f_{1,j}|^2
\leq
4\sum_{j=0}^{\infty}|f_{1,j}|^2
+4\sum_{j=0}^{\infty}
(1+\lambda_j)\lambda_j^2|f_{1,j}|^2\\
&=4\|f_1\|_{L^2(\Md)}^2
+4\|\Delta_{x'}f_1\|_{H^1(\Md)}^2
\leq\mc\|f_1\|_{H^3(\Md)}^2.
\end{aligned}
\end{equation}
Similarly, since
$(n_2\p_{x_2}+n_3\p_{x_3})f_3=0$ on $\partial\Md$, there holds
\begin{equation}\label{dc26-boundary-f3}
\sum_{j=0}^{\infty}
(1+\lambda_j)^{\frac32}|f_{3,j}|^2
\leq
\mc\|f_3\|_{H^2(\Md)}^2.
\end{equation}
Furthermore, the  elliptic estimates for the Neumann problem
on $\Md$
and Parseval's identity give
\begin{equation}\label{dc26-psi}
\begin{aligned}
\|\psi\|_{H^3(\m)}^2
&\leq
\mc\int_0^L\bigg(
\|\Delta_{x'}\psi\|_{H^1(\Md)}^2
+\|\psi\|_{L^2(\Md)}^2
+\|\Delta_{x'}\p_{x_1}\psi\|_{L^2(\Md)}^2\\
&\qquad\qquad
+\|\p_{x_1}\psi\|_{L^2(\Md)}^2
+\|\p_{x_1}^2\psi\|_{H^1(\Md)}^2
+\|\p_{x_1}^3\psi\|_{L^2(\Md)}^2
\bigg)\de x_1\\
&\leq
\mc\int_0^L\sum_{j=0}^{\infty}\bigg(
|A_j^{(3)}|^2
+(1+\lambda_j)|A_j''|^2
+(1+\lambda_j)^2|A_j'|^2
+(1+\lambda_j)^3|A_j|^2
\bigg)\de x_1.
\end{aligned}
\end{equation}
By Parseval's identity and the wall condition for $\Psi$,
\begin{equation}\label{dc26-Psi-modes-h2}
\begin{aligned}
&\int_0^L\sum_{j=0}^\infty
\left(|B_j''|^2+(1+\lambda_j)|B_j'|^2
+(1+\lambda_j)^2|B_j|^2\right)\de x_1\\
&\qquad =
\|\p_{x_1}^2\Psi\|_{L^2(\m)}^2
+\int_0^L\|\p_{x_1}\Psi(x_1,\cdot)\|_{H^1(\Md)}^2\de x_1\\
&\qquad\quad +\|\Psi-\Delta_{x'}\Psi\|_{L^2(\m)}^2
\leq\mc\|\Psi\|_{H^2(\m)}^2.
\end{aligned}
\end{equation}
Substituting $A_j=A_{j,1}+A_{j,2}$ into \eqref{dc26-psi}
and applying \eqref{dc26-b}, the estimate for $A_{0,1}$,
\eqref{dc26-c-b}-\eqref{dc26-Psi-modes-h2} give
\begin{equation}\label{an27-A-a}
\begin{aligned}
\|\psi\|_{H^3(\m)}^2
&\leq
\mc\bigg(
\|\mf_1\|_{H^1(\m)}^2
+\|\Psi\|_{H^2(\m)}^2
+\|f_1\|_{H^3(\Md)}^2
+\|f_3\|_{H^2(\Md)}^2
\bigg)\\
&\leq
\mc\left(
\|\mf_1\|_{H^1(\m)}
+\|\mf_2\|_{L^2(\m)}
+\|f_1\|_{H^{\frac92}(\Md)}
+{\|f_2\|_{H^4(\Md)}+\|(f_3,f_4)\|_{H^3(\Md)}}
\right)^2.
\end{aligned}
\end{equation}
\par {\bf Step 4. The $H_\ast^4$ estimate for $\Psi$.}
\par Set $Z=\p_{x_1}^2\Psi$. Then $Z$ satisfies
\begin{equation}\label{3-ell-e1-aa}
\begin{cases}
\Delta Z=\p_{x_1}^2\mf_3,
&{\rm{in}}\ \m,\\
Z(0,x')=d_0(x'),
&{\rm{on}}\ \Gamma_0,\\
Z(L,x')=d_L(x'),
&{\rm{on}}\ \Gamma_L,\\
(n_2\p_{x_2}+n_3\p_{x_3})Z(x_1,x')=0,
&{\rm{on}}\ \Gamma_w,
\end{cases}
\end{equation}
where
\begin{equation*}
\begin{aligned}
\mf_3(x_1,x')&
=\mf_2-\bar a_3\p_{x_1}\psi-\bar a_4\Psi,\ \ &(x_1,x')\in\m,\\
d_0(x')
&=\mf_2(0,x')-\bar a_3(0)
 \p_{x_1}\psi(0,x')
 -\bar a_4(0)f_2(x')-\Delta_{x'}f_2(x'),\ &x'\in\Md,\\
d_L(x')
&=\mf_2(L,x')-\bar a_3(L)f_3(x')
 -\bar a_4(L)f_4(x')-\Delta_{x'}f_4(x'),\ &x'\in\Md.\\
\end{aligned}
\end{equation*}
Then a simple computation yields
\begin{equation}\label{step4-G-h2}
\|\mf_3\|_{H^2(\m)}
\leq
\mc\left(
\|\mf_2\|_{H^2(\m)}
+\|\psi\|_{H^3(\m)}
+\|\Psi\|_{H^2(\m)}
\right).
\end{equation}
\par Let $\mf_{3,j}$, $d_{0,j}$, and $d_{L,j}$ be the Fourier
coefficients of $\mf_3$, $d_0$, and $d_L$, respectively.
By \eqref{4-51}, $Z_j=B_j''$ satisfies
\begin{equation}\label{step4-Z-modal}
\begin{cases}
Z_j''-\lambda_j Z_j=\mf_{3,j}'',\ \ x_1\in(0,L),\\
Z_j(0)=d_{0,j},\ \
Z_j(L)=d_{L,j},
\end{cases}
\end{equation}
where
\begin{equation*}
d_{0,j}=\mf_{2,j}(0)-\bar a_3(0)A_j'(0)
-\bar a_4(0)f_{2,j}+\lambda_j f_{2,j},\ \ d_{L,j}
=\mf_{2,j}(L)-\bar a_3(L)f_{3,j}
-\bar a_4(L)f_{4,j}+\lambda_j f_{4,j}.
\end{equation*}
 Since $N_1(0,\cdot)=0$,  one has $\mf_2(0,\cdot)=F_5(0,\cdot)$.
 The entrance compatibility conditions give
\[
(n_2\p_{x_2}+n_3\p_{x_3})
\bigl(\mf_2(0,\cdot),f_2,\Delta_{x'}f_2\bigr)=0
\ \ {\rm on}\  \ \p\Md.
\]
Then one can apply the estimate in \eqref{an2-bo} to the three
functions above gives
\begin{equation}\label{step4-A-trace1}
\begin{aligned}
\sum_{j=0}^\infty (1+\lambda_j)^{3/2}
\left(
|\mf_{2,j}(0)|^2+|f_{2,j}|^2+|\lambda_j f_{2,j}|^2
\right)
&\leq \mc\left(
\|\mf_2(0,\cdot)\|_{H^2(\Md)}^2+\|f_2\|_{H^4(\Md)}^2
\right).
\end{aligned}
\end{equation}
For $A_j'(0)$, the one-dimensional trace inequality yields
\begin{equation}\label{step4-A-trace}
\begin{aligned}
\sum_{j=0}^\infty(1+\lambda_j)^{3/2}|A_j'(0)|^2
\leq \mc\int_0^L\sum_{j=0}^\infty
\left(
(1+\lambda_j)|A_j''|^2
+(1+\lambda_j)^2|A_j'|^2
\right)\de x_1.
\end{aligned}
\end{equation}
Then it follows from  \eqref{step4-A-trace1}-\eqref{step4-A-trace} and the  estimates in { \bf Step 3} that
\begin{equation}\label{step4-d0}
\begin{aligned}
\sum_{j=0}^\infty(1+\lambda_j)^{3/2}|d_{0,j}|^2
&\leq \mc\bigg(
\|\mf_2(0,\cdot)\|_{H^2(\Md)}^2+\|f_2\|_{H^4(\Md)}^2
+\|\mf_1\|_{H^1(\m)}^2+\|\Psi\|_{H^2(\m)}^2\\
&\qquad\quad
+\|f_1\|_{H^3(\Md)}^2+\|f_3\|_{H^2(\Md)}^2
\bigg).
\end{aligned}
\end{equation}
At the exit, $d_L=\mf_3(L,\cdot)-\Delta_{x'}f_4$.
By the trace theorem, there holds
\begin{equation}\label{step4-dL}
\begin{aligned}
\|d_L\|_{H^1(\Md)}
\leq
\|\mf_3(L,\cdot)\|_{H^1(\Md)}
+\|\Delta_{x'}f_4\|_{H^1(\Md)}\leq \mc\left(
\|\mf_3\|_{H^2(\m)}
+\|f_4\|_{H^{3}(\Md)}
\right).
\end{aligned}
\end{equation}

\par Next, we decompose $Z_j=Z_{j,1}+Z_{j,2}+Z_{j,3}$, where $Z_{j,i}$ $(i=1,2,3)$ satisfy
\begin{equation*}
\begin{cases}
Z_{j,1}''-\lambda_j Z_{j,1}=\mf_{3,j}'', \ x_1\in(0,L),\\
Z_{j,1}(0)=Z_{j,1}(L)=0,
\end{cases}
\
\begin{cases}
Z_{j,2}''-\lambda_j Z_{j,2}=0,\  x_1\in(0,L),\\
Z_{j,2}(0)=d_{0,j}, \ Z_{j,2}(L)=0,
\end{cases}
\
\begin{cases}
Z_{j,3}''-\lambda_j Z_{j,3}=0,\  x_1\in(0,L),\\
Z_{j,3}(0)=0,\ Z_{j,3}(L)=d_{L,j}.
\end{cases}
\end{equation*}
For $Z_{j,1}$ and $Z_{j,2}$, one can  apply the estimates of {\bf Step 2} to derive
\begin{equation}\label{step4-Z-first-two}
\begin{aligned}
&\int_0^L\sum_{j=0}^\infty\sum_{i=1}^2
\left(
|Z_{j,i}''|^2+(1+\lambda_j)|Z_{j,i}'|^2
+(1+\lambda_j)^2|Z_{j,i}|^2
 \right)\de x_1\\ &\leq \mc\bigg(
\|\p_{x_1}^2\mf_3\|_{L^2(\m)}^2
+\sum_{j=0}^\infty(1+\lambda_j)^{3/2}|d_{0,j}|^2
\bigg).
\end{aligned}
\end{equation}
 For $j\geq1$, the function $Z_{j,3}(x_1)$
has the form
\begin{equation*}
Z_{j,3}(x_1)=d_{L,j}
\frac{e^{\sqrt{\lambda_j}x_1}-e^{-\sqrt{\lambda_j}x_1}}
     {e^{\sqrt{\lambda_j}L}-e^{-\sqrt{\lambda_j}L}}.
\end{equation*}
Differentiating this formula and integrating give
\begin{equation}\label{step4-Z-exit}
\begin{cases}
\int_0^{L-d}
\left(
|Z_{j,3}''|^2+(1+\lambda_j)|Z_{j,3}'|^2
+(1+\lambda_j)^2|Z_{j,3}|^2
\right)\de x_1\\
\leq
\mc(1+\lambda_j)^{3/2}e^{-2\sqrt{\lambda_j}d}|d_{L,j}|^2,
\quad 0<d<L,\\
\int_0^L
\left(|Z_{j,3}'|^2+(1+\lambda_j)|Z_{j,3}|^2\right)\de x_1
\leq \mc(1+\lambda_j)^{1/2}|d_{L,j}|^2.
\end{cases}
\end{equation}
Multiplying the first inequality in \eqref{step4-Z-exit} by $d$
and summing over $j\geq1$ yield
\[
\begin{aligned}
&d\int_0^{L-d}\sum_{j=1}^\infty
\left(
|Z_{j,3}''|^2+(1+\lambda_j)|Z_{j,3}'|^2
+(1+\lambda_j)^2|Z_{j,3}|^2
\right)\de x_1\\
&\quad\leq
\mc d\sum_{j=1}^\infty(1+\lambda_j)^{3/2}
e^{-2\sqrt{\lambda_j}d}|d_{L,j}|^2
\leq \mc\|d_L\|_{H^1(\Md)}^2.
\end{aligned}
\]
The second inequality in \eqref{step4-Z-exit} is summed directly.
For $j=0$, we use $Z_{0,3}(x_1)=x_1d_{L,0}/L$.
Combining the estimates for $Z_{j,3}$ with
\eqref{step4-Z-first-two} and \eqref{step4-d0}, and applying the elliptic
estimate for the Neumann problem
\cite[Theorems 2.4.2.7 and 2.5.1.1]{Grisvard85} obtain
\begin{equation}\label{step4-Z-h2}
\begin{aligned}
&\|Z\|_{H^1(\m)}
+\sup_{0<d<L}d^{1/2}\|Z\|_{H^2(\m_{L-d})}\\
&\leq \mc\bigg(
\|\p_{x_1}^2\mf_3\|_{L^2(\m)}
+\|d_L\|_{H^1(\Md)}
+\|\mf_2(0,\cdot)\|_{H^2(\Md)}
+\|f_2\|_{H^4(\Md)}\\
&\qquad
+\|\mf_1\|_{H^1(\m)}+\|\Psi\|_{H^2(\m)}
+\|f_1\|_{H^3(\Md)}+\|f_3\|_{H^2(\Md)}\bigg).
\end{aligned}
\end{equation}

\par Finally,  it follows from  $\Delta\Psi=\mf_3$ that
\begin{equation}\label{step4-transverse}
\begin{cases}
\Delta_{x'}\Psi=\mf_3-Z, &{\rm{in}}\ \Md,\\
(n_2\p_{x_2}+n_3\p_{x_3})\Psi=0, &{\rm{on}}\ \p\Md,
\end{cases}
\qquad
\begin{cases}
\Delta_{x'}\p_{x_1}\Psi=\p_{x_1}(\mf_3-Z), &{\rm{in}}\ \Md,\\
(n_2\p_{x_2}+n_3\p_{x_3})\p_{x_1}\Psi=0, &{\rm{on}}\ \p\Md.
\end{cases}
\end{equation}
Then one can  utilize  the elliptic regularity for the Neumann problem
\cite[Theorems 2.4.2.7 and 2.5.1.1]{Grisvard85} and integrate
over $(0,L)$ for the $H^3$ bound and over $(0,L-d)$ for the
$H^4$ bound to get \begin{equation}\label{step4-transverse-est}
\begin{cases}
\|\Psi\|_{H^3(\m)}
\leq \mc\left(
\|\mf_3\|_{H^1(\m)}
+\|Z\|_{H^1(\m)}
+\|\Psi\|_{H^1(\m)}
\right),\\
d^{1/2}\|\Psi\|_{H^4(\m_{L-d})}
\leq \mc d^{1/2}\left(
\|\mf_3\|_{H^2(\m_{L-d})}
+\|Z\|_{H^2(\m_{L-d})}
+\|\Psi\|_{H^1(\m_{L-d})}
\right),\ \ 0<d<L,
\end{cases}
\end{equation}
where $\mc$ is independent of $d$.
Combining
\eqref{step4-transverse-est} with \eqref{step4-G-h2},
\eqref{step4-dL}, \eqref{step4-Z-h2}, and the estimates in
{\bf Steps 1-3} leads to
\begin{equation}\label{step4-Psi-h4}
\begin{aligned}
\|\Psi\|_{H_\ast^4(\m)}
&\leq \mc\bigg(
\|\mf_1\|_{H^1(\m)}
+\|\mf_2\|_{H^2(\m)}+\|\mf_2(0,\cdot)\|_{H^2(\Md)}
+\|f_1\|_{H^{9/2}(\Md)}\\
&\qquad\quad
+\|f_2\|_{H^4(\Md)}
+\|(f_3,f_4)\|_{H^{3}(\Md)}
\bigg).
\end{aligned}
\end{equation}
\par {\bf Step 5. The $H_\ast^5$ estimate for $\psi$.}

\par Set $T=\bar a_1\p_{x_1}\psi$. Dividing the first equation
in \eqref{3-ell} by $\bar a_2$ and differentiating with respect
to $x_1$ gives
\begin{equation}\label{step5-V}
\begin{cases}
\p_{x_1}^2T+b\p_{x_1}T+c\Delta_{x'}T=\mf_4,
&{\rm in}\ \m,\\
\p_{x_1}T(0,x')=g_0(x'), &{\rm on}\ \Gamma_0,\\
T(L,x')=g_L(x'), &{\rm on}\ \Gamma_L,\\
(n_2\p_{x_2}+n_3\p_{x_3})T=0, &{\rm on}\ \Gamma_w,
\end{cases}
\end{equation}
where
\[
\begin{aligned}
&\mf_4(x_1,x')
=\bar a_2(x_1)\p_{x_1}\left(
\frac{\mf_1+\p_{x_1}(\bar a_3(x_1)\Psi)}{\bar a_2(x_1)}
\right), &(x_1,x')\in\m,\\
&b(x_1)=-\frac{\bar a_2'}{\bar a_2}(x_1),\ \
c(x_1)=\frac{\bar a_2}{\bar a_1}(x_1),& x_1\in[0,L],\\
&g_0(x')
=\bigl(\mf_1+\p_{x_1}(\bar a_3\Psi)\bigr)(0,x')
-\bar a_2(0)\Delta_{x'}f_1(x'),\ \
g_L(x')=\bar a_1(L)f_3(x') & x'\in\Md.
\end{aligned}
\]
The compatibility conditions give
\[
(n_2\p_{x_2}+n_3\p_{x_3})(g_0,g_L)=0
\ \ {\rm on}\ \ \p\Md.
\]
Indeed, $\Psi$ is $H^4$ near the entrance by \eqref{step4-Psi-h4}.
Differentiating $\p_n\Psi=0$ along the wall and taking the entrance
trace gives $\p_n[\p_{x_1}(\bar a_3\Psi)(0,\cdot)]=0$. The
compatibility of $\mf_1(0,\cdot)-\bar a_2(0)\Delta_{x'}f_1$ thus
gives $\p_n g_0=0$, while $\p_n g_L=0$ follows from $\p_n f_3=0$.
By the definitions of $\mf_4$, $g_0$, and $g_L$ and the
trace theorem near the entrance, there holds
\begin{equation}\label{step5-R}
\begin{aligned}
&\|\mf_4\|_{H_\ast^2(\m)}
+\|g_0\|_{H^{5/2}(\Md)}
+\|g_L\|_{H^{{3}}(\Md)}\\
&\quad\leq \mc\left(
\|\mf_1\|_{H_\ast^3(\m)}
+\|\Psi\|_{H_\ast^4(\m)}
+\|f_1\|_{H^{9/2}(\Md)}
+\|f_3\|_{H^{{3}}(\Md)}
\right).
\end{aligned}
\end{equation}

\par Let $T_j$, $\mf_{4,j}$, $g_{0,j}$, and $g_{L,j}$ be the
Fourier coefficients of $T$, $\mf_4$, $g_0$, and $g_L$,
respectively. Then
\[
\begin{cases}
T_j''+bT_j'-c\lambda_jT_j=\mf_{4,j}, \ \ 0<x_1<L,\\
T_j'(0)=g_{0,j},\ \ T_j(L)=g_{L,j}.
\end{cases}
\]
We decompose $T_j=T_{1,j}+T_{2,j}$, where
\[
\begin{cases}
T_{1,j}''-\lambda_jT_{1,j}=0, \ \ x_1\in(0,L),\\
T_{1,j}'(0)=g_{0,j},\ \ T_{1,j}(L)=g_{L,j},
\end{cases}
\quad
\begin{cases}
T_{2,j}''+bT_{2,j}'-c\lambda_jT_{2,j}=Q_j,\ \ x_1\in(0,L),\\
T_{2,j}'(0)=T_{2,j}(L)=0,
\end{cases}
\]
and
\[
Q_j=\mf_{4,j}-bT_{1,j}'+(c-1)\lambda_jT_{1,j}.
\]
For $j\geq1$,  $T_{1,j}$ has the form
\[
\begin{aligned}
T_{1,j}(x_1)
=g_{L,j}
\frac{e^{\sqrt{\lambda_j}x_1}+e^{-\sqrt{\lambda_j}x_1}}
     {e^{\sqrt{\lambda_j}L}+e^{-\sqrt{\lambda_j}L}}
+\frac{g_{0,j}}{\sqrt{\lambda_j}}
\frac{e^{\sqrt{\lambda_j}(x_1-L)}
      -e^{-\sqrt{\lambda_j}(x_1-L)}}
     {e^{\sqrt{\lambda_j}L}+e^{-\sqrt{\lambda_j}L}}.
\end{aligned}
\]
For $j=0$, we have $T_{1,0}(x_1)=g_{L,0}+(x_1-L)g_{0,0}$.
Differentiating these expressions and integrating over $(0,L)$ gives
\begin{equation}\label{step5-R1}
\int_0^L\sum_{i=0}^3(1+\lambda_j)^{3-i}|T_{1,j}^{(i)}|^2\de x_1
\leq \mc\left(
(1+\lambda_j)^{3/2}|g_{0,j}|^2+(1+\lambda_j)^{5/2}|g_{L,j}|^2
\right).
\end{equation}
Next, multiplying the equation for $T_{2,j}$ by $-T_{2,j}/\bar a_2$
and integrating by parts  yields
\[
\int_0^L\left(
\frac{|T_{2,j}'|^2}{\bar a_2}
+\frac{\lambda_j|T_{2,j}|^2}{\bar a_1}
\right)\de x_1
=-\int_0^L\frac{Q_jT_{2,j}}{\bar a_2}\de x_1.
\]
Then one can use $T_{2,j}(L)=0$ and the equation for $T_{2,j}''$ to obtain
\[
\int_0^L\left(
|T_{2,j}''|^2+(1+\lambda_j)|T_{2,j}'|^2+(1+\lambda_j)^2|T_{2,j}|^2
\right)\de x_1
\leq \mc\int_0^L|Q_j|^2\de x_1.
\]
Multiplying the above estimate by $(1+\lambda_j)$ and using
\[
T_{2,j}'''=Q_j'-bT_{2,j}''-b'T_{2,j}'
+c\lambda_jT_{2,j}'+c'\lambda_jT_{2,j},
\]
we obtain
\begin{equation}\label{step5-R2}
\int_0^L\sum_{i=0}^3(1+\lambda_j)^{3-i}|T_{2,j}^{(i)}|^2\de x_1
\leq \mc\int_0^L
\left(|Q_j'|^2+(1+\lambda_j)|Q_j|^2\right)\de x_1.
\end{equation}
Substituting the expressions of  $Q_j$ and $T_j$ into  \eqref{step5-R2} and using  \eqref{step5-R1} and the Neumann estimates on $\Md$ lead to
\begin{equation}\label{step5-V-h3}
\begin{aligned}
\|T\|_{H^3(\m)}^2
&\leq \mc\int_0^L\sum_{j=0}^\infty
\left(
|T_j'''|^2+(1+\lambda_j)|T_j''|^2
+(1+\lambda_j)^2|T_j'|^2+(1+\lambda_j)^3|T_j|^2
\right)\de x_1\\
&\leq \mc\bigg(
\|\mf_4\|_{H^1(\m)}^2
+\sum_{j=0}^\infty
\bigl((1+\lambda_j)^{3/2}|g_{0,j}|^2+(1+\lambda_j)^{5/2}|g_{L,j}|^2\bigr)
\bigg)\\
&\leq \mc\bigg(
\|\mf_4\|_{H^1(\m)}^2
+\|g_0\|_{H^{5/2}(\Md)}^2+\|g_L\|_{H^{{3}}(\Md)}^2
\bigg),
\end{aligned}
\end{equation}
where the last inequality follows from
\begin{equation*}
\begin{aligned}
\sum_{j=0}^\infty(1+\lambda_j)^{3/2}|g_{0,j}|^2
&\leq \sum_{j=0}^\infty(1+\lambda_j)^2|g_{0,j}|^2
=\|g_0-\Delta_{x'}g_0\|_{L^2(\Md)}^2
\leq \mc\|g_0\|_{H^{5/2}(\Md)}^2,\\
\sum_{j=0}^\infty(1+\lambda_j)^{5/2}|g_{L,j}|^2
&\leq \sum_{j=0}^\infty(1+\lambda_j)^3|g_{L,j}|^2
=\|g_L-\Delta_{x'}g_L\|_{H^1(\Md)}^2
\leq \mc\|g_L\|_{H^{{3}}(\Md)}^2.
\end{aligned}
\end{equation*}
\par Set $Y=\p_{x_1}^2T$, so that $Y_j=T_j''$.
Differentiating the equation for $T_j$ twice gives
\begin{equation}\label{step5-Y-modal}
\begin{cases}
Y_j''-c\lambda_jY_j=\mathcal R_j, \ x_1\in(0,L),\\
Y_j'(0)=h_{0,j},\ \ Y_j(L)=h_{L,j},
\end{cases}
\end{equation}
where
\[
\begin{aligned}
\mathcal R_j
&=\mf_{4,j}''-bY_j'-2b'Y_j-b''T_j'
  +2c'\lambda_jT_j'+c''\lambda_jT_j,\\
h_{0,j}
&=\mf_{4,j}'(0)-(bY_j)(0)-(b'T_j')(0)
        +\lambda_j(cT_j')(0)+\lambda_j(c'T_j)(0),\\
h_{L,j}
&=\mf_{4,j}(L)-b(L)T_j'(L)+c(L)\lambda_jg_{L,j}.
\end{aligned}
\]
By \eqref{step5-V-h3} and the one-dimensional trace inequality
used in \eqref{step4-A-trace}, the traces of $T_j$, $T_j'$, and
$T_j''$ are controlled with weights $(1+\lambda_j)^{5/2}$, $(1+\lambda_j)^{3/2}$,
and $(1+\lambda_j)^{1/2}$, respectively. The entrance trace of
$\p_{x_1}\mf_4$ is in $H^{1/2}(\Md)$ by local $H^2$ regularity.
Since $\p_n g_0=\p_n g_L=0$,
\[
\sum_{j=0}^\infty(1+\lambda_j)^{1/2}\lambda_j^2|g_{0,j}|^2
+\sum_{j=0}^\infty(1+\lambda_j)\lambda_j^2|g_{L,j}|^2
\leq \mc\left(
\|g_0\|_{H^{5/2}(\Md)}^2+\|g_L\|_{H^3(\Md)}^2
\right).
\]
Here we use the $H^{1/2}$ and $H^1$ Neumann spectral estimates
for $\Delta_{x'}g_0$ and $\Delta_{x'}g_L$, respectively
\cite[Theorem~2.2]{Grubb16}. Together with \eqref{step5-R}, these
bounds give
\begin{equation}\label{step5-Y-data}
\begin{aligned}
&\sup_{0<d<L}d\int_0^{L-d}
 \sum_{j=0}^\infty|\mathcal R_j|^2\de x_1
 +\sum_{j=0}^\infty(1+\lambda_j)^{1/2}|h_{0,j}|^2
 +\sum_{j=0}^\infty(1+\lambda_j)|h_{L,j}-\mf_{4,j}(L)|^2\\
&\qquad\leq \mc\left(
\|\mf_4\|_{H_\ast^2(\m)}^2
+\|g_0\|_{H^{5/2}(\Md)}^2
+\|g_L\|_{H^{{3}}(\Md)}^2
\right).
\end{aligned}
\end{equation}
Next, we  decompose $Y_j={Y_{1,j}+Y_{2,j}+Y_{3,j}}$, where {$Y_{i,j}$} $(i=1,2,3)$ satisfy
\[
\begin{cases}
Y_{1,j}''-c\lambda_jY_{1,j}=0,\ x_1\in(0,L),\\
Y_{1,j}'(0)=h_{0,j}, \  Y_{1,j}(L)=0,
\end{cases}
\
\begin{cases}
Y_{2,j}''-c\lambda_jY_{2,j}=0,\ x_1\in(0,L),\\
Y_{2,j}'(0)=0,\ Y_{2,j}(L)=h_{L,j},
\end{cases}
\
\begin{cases}
Y_{3,j}''-c\lambda_jY_{3,j}=\mathcal R_j,\ x_1\in(0,L),\\
Y_{3,j}'(0)=Y_{3,j}(L)=0.
\end{cases}
\]
Testing the first equation  with $Y_{1,j}$ and using
the Poincar\'e and trace inequalities, we obtain
\begin{equation}\label{step5-Y-inlet-h2}
\begin{aligned}
&\int_0^L\sum_{j=0}^\infty
\left(
|Y_{1,j}''|^2+(1+\lambda_j)|Y_{1,j}'|^2+(1+\lambda_j)^2|Y_{1,j}|^2
\right)\de x_1\leq \mc\sum_{j=0}^\infty(1+\lambda_j)^{1/2}|h_{0,j}|^2.
\end{aligned}
\end{equation}
To estimate $Y_{2,j}$, let $\xi_j$ solve
\[ \begin{cases}
\xi_j''=c\lambda_j\xi_j,\ x_1\in (0,L),\\
\xi_j(0)=1,\ \ \xi_j'(0)=0. \end{cases}
\]
Since $c(x_1)>0$, we have $\xi_j\geq1$ on $[0,L]$ and
$Y_{2,j}(x_1)=h_{L,j}\frac{\xi_j(x_1)}{\xi_j(L)}.
$
For $0<\eta\leq\sqrt{\min_{[0,L]}c(x_1)}$, the comparison principle gives
\[
\frac{\xi_j(x_1)}{\xi_j(L)}
\leq
\frac{e^{\eta\sqrt{\lambda_j}x_1}
      +e^{-\eta\sqrt{\lambda_j}x_1}}
     {e^{\eta\sqrt{\lambda_j}L}
      +e^{-\eta\sqrt{\lambda_j}L}}
\leq 2e^{-\eta\sqrt{\lambda_j}(L-x_1)}.
\]
For $j=0$, we have $Y_{2,0}(x_1)=h_{L,0}$.
Using $Y_{2,j}''=c\lambda_jY_{2,j}$ and
$Y_{2,j}'(x_1)=\lambda_j\int_0^{x_1}c(s)Y_{2,j}(s)\de s$,
we obtain
\[
|Y_{2,j}|+\lambda_j^{-1/2}|Y_{2,j}'|
+\lambda_j^{-1}|Y_{2,j}''|
\leq \mc e^{-\eta\sqrt{\lambda_j}(L-x_1)}|h_{L,j}|.
\]
Squaring  the preceding bounds and integrating over $(0,L-d)$
give
\begin{equation}\label{step5-Y-exit-sum}
\begin{aligned}
&d\int_0^{L-d}\sum_{j=1}^\infty
\left(|Y_{2,j}''|^2+(1+\lambda_j)|Y_{2,j}'|^2+(1+\lambda_j)^2|Y_{2,j}|^2
\right)\de x_1\\
&\leq \mc d\sum_{j=1}^\infty
(1+\lambda_j)^{3/2}e^{-2\eta\sqrt{\lambda_j}d}|h_{L,j}|^2,
\quad 0<d<L.
\end{aligned}
\end{equation}
 For $j\geq1$ and $s=\tfrac12,1,\tfrac54$, one has
\begin{equation}\label{step5-exit-weight}
\begin{aligned}
d(1+\lambda_j)^{3/2}e^{-2\eta\sqrt{\lambda_j}d}
=d^{2s-2}(1+\lambda_j)^s
(d\sqrt{(1+\lambda_j)})^{3-2s}e^{-2\eta\sqrt{\lambda_j}d}
\leq \mc d^{2s-2}(1+\lambda_j)^s.
\end{aligned}
\end{equation}
By \eqref{step5-exit-weight} with $s=1$ and
\eqref{step5-Y-data},
\[
\begin{aligned}
&d\sum_{j=1}^\infty (1+\lambda_j)^{3/2}e^{-2\eta\sqrt{\lambda_j}d}
|h_{L,j}-\mf_{4,j}(L)|^2
\leq \mc\sum_{j=0}^\infty
(1+\lambda_j)|h_{L,j}-\mf_{4,j}(L)|^2\\
&\leq \mc\left(
\|\mf_4\|_{H_\ast^2(\m)}^2
+\|g_0\|_{H^{5/2}(\Md)}^2
+\|g_L\|_{H^{{3}}(\Md)}^2
\right).
\end{aligned}
\]
 To estimate the term $\mf_{4,j}(L)$, for $0<h<L/4$, define
\[
\mf_4^{(h)}(x_1,x')=
\begin{cases}
\mf_4(x_1,x'), & 0<x_1\leq L-h,\\[2pt]
3\mf_4\bigl(2(L-h)-x_1,x'\bigr)
-2\mf_4\bigl(3(L-h)-2x_1,x'\bigr){,}
& L-h<x_1<L,
\end{cases}
\]
{At $x_1=L-h$, the extension has the same values and first
derivatives on both sides.} Then there holds
\begin{equation}\label{step5-extension-h2}
\|\mf_4^{(h)}\|_{H^2(\m)}
\leq \mc\|\mf_4\|_{H^2(\m_{L-h})}
\leq \mc h^{-1/2}\|\mf_4\|_{H_\ast^2(\m)}.
\end{equation}
Set $I_\ell=(L-2^{-\ell}h,L-2^{-\ell-1}h)$. Then a direct computation yields that
\[
\begin{aligned}
\|D^2(\mf_4-\mf_4^{(h)})\|_{L^2(I_\ell\times\Md)}
\leq
\|D^2\mf_4\|_{L^2(\m_{L-2^{-\ell-1}h})}
+\|\mf_4^{(h)}\|_{H^2(\m)}\leq \mc(2^{-\ell}h)^{-1/2}\|\mf_4\|_{H_\ast^2(\m)}.
\end{aligned}
\]
Since $\mf_4-\mf_4^{(h)}$ and its first derivatives vanish at
$x_1=L-h$, the preceding bound gives
\begin{equation}\label{step5-extension-h1}
\begin{aligned}
\|\mf_4-\mf_4^{(h)}\|_{H^1(\m)}
&\leq \mc\int_{L-h}^L (L-t)^{1/2}
\|D^2(\mf_4-\mf_4^{(h)})(t,\cdot)\|_{L^2(\Md)}\de t\\
&\leq \mc\sum_{\ell=0}^\infty
(2^{-\ell}h)^{1/2}|I_\ell|^{1/2}
\|D^2(\mf_4-\mf_4^{(h)})\|_{L^2(I_\ell\times\Md)}\\
&\leq \mc\|\mf_4\|_{H_\ast^2(\m)}
\sum_{\ell=0}^\infty(2^{-\ell}h)^{1/2}
\leq \mc h^{1/2}\|\mf_4\|_{H_\ast^2(\m)}.
\end{aligned}
\end{equation}
Set $h_\ell=2^{-\ell}L/8$.
By  \eqref{step5-extension-h2} and \eqref{step5-extension-h1}, one gets
\[
\begin{aligned}
\|\mf_4^{(h_{\ell+1})}-\mf_4^{(h_\ell)}\|_{H^1(\m)}
&\leq
\|\mf_4^{(h_{\ell+1})}-\mf_4\|_{H^1(\m)}
+\|\mf_4-\mf_4^{(h_\ell)}\|_{H^1(\m)}
\leq \mc h_\ell^{1/2}\|\mf_4\|_{H_\ast^2(\m)},\\
\|\mf_4^{(h_{\ell+1})}-\mf_4^{(h_\ell)}\|_{H^2(\m)}
&\leq
\|\mf_4^{(h_{\ell+1})}\|_{H^2(\m)}
+\|\mf_4^{(h_\ell)}\|_{H^2(\m)}
\leq \mc h_\ell^{-1/2}\|\mf_4\|_{H_\ast^2(\m)}.
\end{aligned}
\]
The trace theorem and interpolation give
\[
\begin{aligned}
&\|\mf_4^{(h_{\ell+1})}(L,\cdot)-\mf_4^{(h_\ell)}(L,\cdot)\|_{H^{1/2}(\Md)}
+h_\ell^{3/4}\|\mf_4^{(h_{\ell+1})}(L,\cdot)-\mf_4^{(h_\ell)}(L,\cdot)\|_{H^{5/4}(\Md)}\\
&\quad\leq \mc\left(
\|\mf_4^{(h_{\ell+1})}-\mf_4^{(h_\ell)}\|_{H^1(\m)}
+h_\ell^{3/4}\|\mf_4^{(h_{\ell+1})}-\mf_4^{(h_\ell)}\|_{H^1(\m)}^{1/4}{\|\mf_4^{(h_{\ell+1})}-\mf_4^{(h_\ell)}\|_{H^2(\m)}^{3/4}}
\right)
\leq \mc h_\ell^{1/2}\|\mf_4\|_{H_\ast^2(\m)}.
\end{aligned}
\]
{
By \eqref{step5-extension-h1} and the trace theorem,
\[
\mf_4(L,\cdot)=\mf_4^{(h_0)}(L,\cdot)
+\sum_{\ell=0}^\infty
\bigl(\mf_4^{(h_{\ell+1})}(L,\cdot)-\mf_4^{(h_\ell)}(L,\cdot)\bigr)
\quad\text{in }H^{1/2}(\Md).
\]
The triangle inequality, \eqref{step5-exit-weight}, and
\cite[Theorem~2.2]{Grubb16} give
}
\begin{equation}\label{step5-extension-h11}
\begin{aligned}
&\bigg(d\sum_{j=1}^\infty
(1+\lambda_j)^{3/2}e^{-2\eta\sqrt{\lambda_j}d}
|\mf_{4,j}(L)|^2\bigg)^{1/2}\leq \mc d^{1/4}
\|\mf_4^{(h_0)}(L,\cdot)\|_{H^{5/4}(\Md)}\\
&\quad
+\mc d^{-1/2}\sum_{h_\ell\leq d}
\|\mf_4^{(h_{\ell+1})}(L,\cdot)
  -\mf_4^{(h_\ell)}(L,\cdot)\|_{H^{1/2}(\Md)}\\
&\quad+\mc d^{1/4}\sum_{h_\ell>d}
\|\mf_4^{(h_{\ell+1})}(L,\cdot)
  -\mf_4^{(h_\ell)}(L,\cdot)\|_{H^{5/4}(\Md)}\\
&\quad\leq \mc\|\mf_4\|_{H_\ast^2(\m)}
\bigg(
1+\sum_{h_\ell\leq d}\bigg(\frac{h_\ell}{d}\bigg)^{1/2}
+\sum_{h_\ell>d}\bigg(\frac{d}{h_\ell}\bigg)^{1/4}
\bigg)\leq \mc\|\mf_4\|_{H_\ast^2(\m)}.
\end{aligned}
\end{equation}
Combining these estimates with \eqref{step5-Y-exit-sum} and
using $Y_{2,0}=h_{L,0}$ for the zero mode
{(controlled by \eqref{step5-Y-data} and the
$H^1(\m)$ trace of $\mf_4$)} gives
\begin{equation}\label{step5-Y-exit-h2}
\begin{aligned}
&d\int_0^{L-d}\sum_{j=0}^\infty
\left(
|Y_{2,j}''|^2+(1+\lambda_j)|Y_{2,j}'|^2+(1+\lambda_j)^2|Y_{2,j}|^2
\right)\de x_1\\
&\quad\leq \mc\left(
\|\mf_4\|_{H_\ast^2(\m)}^2
+\|g_0\|_{H^{5/2}(\Md)}^2
+\|g_L\|_{H^{{3}}(\Md)}^2
\right),\quad 0<d<L.
\end{aligned}
\end{equation}
\par We next estimate the source term $Y_{3,j}$. Set
\[
M^2=\sup_{0<s<L}s\int_0^{L-s}
\sum_{j=0}^\infty|\mathcal R_j|^2\de x_1.
\]
For $0<d<L$, write $\mathcal R_j=R_{1,j}+R_{2,j}$, where
\[
R_{1,j}(x_1)=
\begin{cases}
\mathcal R_j(x_1), & 0<x_1<L-d/2,\\
0, & L-d/2<x_1<L,
\end{cases}
\qquad
R_{2,j}(x_1)=
\begin{cases}
0, & 0<x_1<L-d/2,\\
\mathcal R_j(x_1), & L-d/2<x_1<L.
\end{cases}
\]
 By the definition of $M$ and the Cauchy--Schwarz inequality, it holds that
\[
\begin{aligned}
&\int_0^L\sum_{j=0}^\infty |R_{1,j}|^2\de x_1
=\int_0^{L-d/2}\sum_{j=0}^\infty|\mathcal R_j|^2\de x_1
\leq \mc d^{-1}{M^2},\\
&\int_0^{d/2}t^{1/2}
\bigg(\sum_{j=0}^\infty|R_{2,j}(L-t)|^2\bigg)^{1/2}\de t
\leq
\bigg(\int_0^{d/2}t^{-1/2}\de t\bigg)^{1/2}
\bigg(\int_0^{d/2}t^{3/2}
\sum_{j=0}^\infty|R_{2,j}(L-t)|^2\de t\bigg)^{1/2}\\
&=
\left(\int_0^{d/2}t^{-1/2}\de t\right)^{1/2}
\left(\frac32\int_0^{d/2}s^{1/2}
\int_s^{d/2}\sum_{j=0}^\infty|R_{2,j}(L-t)|^2
\de t\,\de s\right)^{1/2}\\
&\leq
\mc M\left(\int_0^{d/2}t^{-1/2}\de t\right)^{1/2}
\left(\int_0^{d/2}s^{-1/2}\de s\right)^{1/2}
\leq \mc d^{1/2}M.
\end{aligned}
\]
Let $U_j$ be the weak solution of
\[
\begin{cases}
U_j''-c\lambda_jU_j=R_{2,j},  \ x_1\in(0,L),\\
U_j'(0)= U_j(L)=0.
\end{cases}
\]
Since $U_j(L)=0$, we have
\begin{equation}\label{step5-U-pointwise}
\bigg(\sum_{j=0}^\infty|U_j(x_1)|^2\bigg)^{1/2}
\leq (L-x_1)^{1/2}
\bigg(\int_0^L\sum_{j=0}^\infty|U_j'|^2\de x_1\bigg)^{1/2}.
\end{equation}
Testing by $-U_j$ and using the Poincar\'e inequality,
\eqref{step5-U-pointwise}, and the preceding estimate for $R_{2,j}$ give
\begin{equation}\label{step5-Y-source-energy}
\begin{aligned}
&\int_0^L\sum_{j=0}^\infty
\bigg(|U_j'|^2+(1+\lambda_j)|U_j|^2\bigg)\de x_1\leq
 \mc dM^2.
\end{aligned}
\end{equation}
Let $\chi$ be a smooth function satisfying  $\chi=1$ on $(0,L-d)$,
$\chi=0$ on $(L-d/2,L)$, and
$|\chi'|\leq\mc/d$, $|\chi''|\leq\mc/d^2$.
Since $\chi R_{2,j}=0$, we have
\[
\begin{cases}
\bigl(Y_{3,j}-U_j+\chi U_j\bigr)''
-c\lambda_j\bigl(Y_{3,j}-U_j+\chi U_j\bigr)
=R_{1,j}+2\chi'U_j'+\chi''U_j,
 \  \ x_1\in(0,L),\\
\bigl(Y_{3,j}-U_j+\chi U_j\bigr)'(0)=
\bigl(Y_{3,j}-U_j+\chi U_j\bigr)(L)=0.
\end{cases}\]
Using the bounds for $\chi'$, $\chi''$, and $R_{1,j}$ together
with \eqref{step5-U-pointwise} and \eqref{step5-Y-source-energy},
we obtain
\begin{equation}\label{step5-Y-source-rhs}
\begin{aligned}
&\int_0^L\sum_{j=0}^\infty
|R_{1,j}+2\chi'U_j'+\chi''U_j|^2\de x_1
\leq \mc\int_0^L\sum_{j=0}^\infty|R_{1,j}|^2\de x_1\\
&\quad
+\mc\left(
d^{-2}+d^{-4}\int_{L-d}^{L-d/2}(L-x_1)\de x_1
\right)
\int_0^L\sum_{j=0}^\infty|U_j'|^2\de x_1
\leq \mc d^{-1}M^2.
\end{aligned}
\end{equation}
Since $\chi=1$ on $(0,L-d)$, the second-order estimate for
$Y_{3,j}-U_j+\chi U_j$ and \eqref{step5-Y-source-rhs} give
\begin{equation}\label{step5-Y-source-h2}
d\int_0^{L-d}\sum_{j=0}^\infty
\left(
|Y_{3,j}''|^2+(1+\lambda_j)|Y_{3,j}'|^2+(1+\lambda_j)^2|Y_{3,j}|^2
\right)\de x_1
\leq \mc M^2.
\end{equation}
This, together with  \eqref{step5-Y-data}-\eqref{step5-Y-inlet-h2} and \eqref{step5-Y-exit-h2},
 yields that
\begin{equation}\label{step5-Y-h2}
\begin{aligned}
&\sup_{0<d<L}d\int_0^{L-d}\sum_{j=0}^\infty
\left(
|Y_j''|^2+(1+\lambda_j)|Y_j'|^2+(1+\lambda_j)^2|Y_j|^2
\right)\de x_1\\
&\leq \mc\left(
\|\mf_4\|_{H_\ast^2(\m)}^2
+\|g_0\|_{H^{5/2}(\Md)}^2
+\|g_L\|_{H^{{3}}(\Md)}^2
\right).
\end{aligned}
\end{equation}

\par
For almost every $x_1\in(0,L)$, we have
\[
\begin{cases}
c\Delta_{x'}T=\mf_4-Y-b\p_{x_1}T, & {\rm in}\ \Md,\\
(n_2\p_{x_2}+n_3\p_{x_3})T(x_1,x')=0, & {\rm on}\ \p\Md,
\end{cases}
\]
and
\[
\begin{cases}
c\Delta_{x'}\p_{x_1}T
=\p_{x_1}\mf_4-\p_{x_1}Y-b'\p_{x_1}T-bY-c'\Delta_{x'}T,
& {\rm in}\ \Md,\\
(n_2\p_{x_2}+n_3\p_{x_3})\p_{x_1}T(x_1,x')=0,
& {\rm on}\ \p\Md.
\end{cases}
\]
The Neumann estimates on $\Md$ give
\begin{equation}\label{step5-Y-h222}
\begin{cases}
\|T(x_1,\cdot)\|_{H^4(\Md)}
\leq \mc\left(
\|\mf_4-Y-b\p_{x_1}T\|_{H^2(\Md)}
+\|T(x_1,\cdot)\|_{L^2(\Md)}\right),\\
\|\p_{x_1}T(x_1,\cdot)\|_{H^3(\Md)}
\leq \mc\left(
\|\p_{x_1}(\mf_4-Y-b\p_{x_1}T)-c'\Delta_{x'}T\|_{H^1(\Md)}
+\|\p_{x_1}T(x_1,\cdot)\|_{L^2(\Md)}\right).
\end{cases}
\end{equation}
Integrating the squared estimates over $(0,L-d)$ and using
$Y=\p_{x_1}^2T$ lead to
\[
\begin{aligned}
d\|T\|_{H^4(\m_{L-d})}^2
&\leq \mc d\int_0^{L-d}
\left(
\|T(x_1,\cdot)\|_{H^4(\Md)}^2
+\|\p_{x_1}T(x_1,\cdot)\|_{H^3(\Md)}^2
\right)\de x_1+\mc d\|Y\|_{H^2(\m_{L-d})}^2\\
&\leq \mc d\left(
\|\mf_4\|_{H^2(\m_{L-d})}^2
+\|Y\|_{H^2(\m_{L-d})}^2
+\|T\|_{H^3(\m)}^2
\right).
\end{aligned}
\]
Hence, by \eqref{step5-V-h3} and \eqref{step5-Y-h2}, there holds
\begin{equation}\label{step5-T-h4}
\|T\|_{H_\ast^4(\m)}
\leq \mc\left(
\|\mf_4\|_{H_\ast^2(\m)}
+\|g_0\|_{H^{5/2}(\Md)}
+\|g_L\|_{H^{{\color{red}3}}(\Md)}
\right).
\end{equation}
{Finally, $\p_{x_1}\psi=T/\bar a_1$ and $\psi$ satisfies}
\[
\begin{cases}
\displaystyle
\Delta_{x'}\psi
=\frac{\mf_1+\p_{x_1}(\bar a_3\Psi)-\p_{x_1}T}{\bar a_2},
& {\rm in}\ \Md,\\
(n_2\p_{x_2}+n_3\p_{x_3})\psi(x_1,x')=0, & {\rm on}\ \p\Md.
\end{cases}
\]
By the Neumann estimate on $\Md$, one gets
\begin{equation}\label{step5-Y-h2221}
\begin{cases}
\|\psi\|_{H^4(\m)}^2\leq \mc\int_0^L\|\psi(x_1,\cdot)\|_{H^4(\Md)}^2\de x_1
+\mc\|\p_{x_1}\psi\|_{H^3(\m)}^2\\
\leq \mc\left(
\|\mf_1\|_{H^2(\m)}^2+\|\Psi\|_{H^3(\m)}^2
+\|T\|_{H^3(\m)}^2+\|\psi\|_{L^2(\m)}^2
\right),\\
d\|\psi\|_{H^5(\m_{L-d})}^2
\leq \mc d\int_0^{L-d}
\|\psi(x_1,\cdot)\|_{H^5(\Md)}^2\de x_1
+\mc d\|\p_{x_1}\psi\|_{H^4(\m_{L-d})}^2\\
\leq \mc d\left(
\|\mf_1\|_{H^3(\m_{L-d})}^2
+\|\Psi\|_{H^4(\m_{L-d})}^2
+\|T\|_{H^4(\m_{L-d})}^2
+\|\psi\|_{L^2(\m)}^2
\right).
\end{cases}
\end{equation}
Combining these estimates with \eqref{step5-T-h4} and
\eqref{step5-R}, we obtain
\begin{equation}\label{step5-psi-h5}
\begin{aligned}
\|\psi\|_{H_\ast^5(\m)}
\leq \mc\bigg(
\|\mf_1\|_{H_\ast^3(\m)}
+\|\Psi\|_{H_\ast^4(\m)}
+\|f_1\|_{H^{9/2}(\Md)}
+\|f_3\|_{H^{{3}}(\Md)}
+\|\psi\|_{L^2(\m)}
\bigg).
\end{aligned}
\end{equation}
Combining \eqref{step5-psi-h5} with \eqref{step4-Psi-h4}
and completes the proof.
\end{proof}
\begin{remark}{\it
The compatibility conditions at the entrance give
$\p_n d_0=0$. By \eqref{an2-bo} and \eqref{step4-A-trace},
we obtain \eqref{step4-d0}. Then the separation of variables
yields the $H^2$ estimate for $Z$ near the entrance,
and the Neumann estimates give $\Psi\in H^4(\m_t)$ for
every $0<t<L$. Similarly, the entrance condition
$\p_n g_0=0$ and the estimates in {\bf Step 5} give
$\psi\in H^5(\m_t)$.
At the exit, the assumptions do not ensure $\p_n d_L=0$.
Thus the same argument does not yield the $H^4(\m)$ estimate
for $\Psi$. For $\psi$, the exit data also contain
$\mf_4(L,\cdot)$, whose regularity provided by
$\mf_4\in H_\ast^2(\m)$ is insufficient for the $H^5(\m)$
estimate. We therefore use $H_\ast^4(\m)$ for $\Psi$
and $H_\ast^5(\m)$ for $\psi$. These weighted estimates give the usual $H^4$ and $H^5$
regularity near the entrance without requiring additional
compatibility conditions at the exit.}
\end{remark}
\par By Lemmas \ref{le-h1} and \ref{pro6}, we have
the following corollary.
\begin{corollary}\label{cor1}
Assume that the background solution satisfies the condition \eqref{bck}. Then the problem \eqref{3-17-3} with the
boundary conditions \eqref{3-18-3} has a unique solution
$(V_1,V_2,V_3,V_6)\in {\left(H_\ast^4(\m)\right)^4}$
and it satisfies
\begin{equation}\label{an27-A-a-a-a-a-a}
\begin{aligned}
{\|(V_1,V_2,V_3,V_6)\|_{H_\ast^4(\m)}}
&\leq \mc_5^\star\bigg(
{\|(F_2,F_3,F_4)\|_{H_\ast^4(\m)}}
+\|F_5\|_{H^2(\m)}
+{\|F_5(0,\cdot)\|_{H^2(\Md)}}\\
&\qquad\quad
+{\|(\om_1,\om_2,\om_3)\|_{H_\ast^3(\m)}}
+\sigma_p\bigg)
\end{aligned}
\end{equation}
for some constant $\mc_5^\star>0$ depending only on the data
and $\delta_{sub}$.
\end{corollary}

\begin{proof}
By Lemmas \ref{le-h1} and \ref{pro6}, for each
$\hat{\bf V}\in\mj$, the linear boundary value problem \eqref{3-ell}
has a unique solution
$(\psi,\Psi)\in H_\ast^5(\m)\times H_\ast^4(\m)$
satisfying \eqref{4-46}. Set
\begin{equation*}
V_i=\p_{x_i}\psi+N_i,\quad i=1,2,3,\qquad
V_6=\Psi\quad {\rm in}\ \m.
\end{equation*}
Since $N_1(0,\cdot)=0$, we have
$\mf_2(0,\cdot)=F_5(0,\cdot)$.
The estimate \eqref{an27-A-a-a-a-a-a} follows from the
weighted estimate \eqref{v1}, the inlet estimate \eqref{dc21},
and \eqref{4-46}.
Finally, the boundary conditions give
$n_2V_2+n_3V_3=(n_2\p_{x_2}+n_3\p_{x_3})V_6=0$
on $\Gamma_w$. By \eqref{3-b-b-b} and the identity preceding
\eqref{v1-cp}, we have
\[
\begin{aligned}
\p_{x_2}V_3-\p_{x_3}V_2&=\om_1=0,\ \
(n_2\p_{x_2}+n_3\p_{x_3})V_1
=\p_{x_1}\bigl((n_2\p_{x_2}+n_3\p_{x_3})\psi\bigr)
 +(n_2\p_{x_2}+n_3\p_{x_3})N_1=0
\ \ {\rm on}\ \Gamma_w.
\end{aligned}
\]
Thus \eqref{3-2} holds.

\end{proof}
 \subsection{Nonlinear stability of subsonic flows with self-gravitation
in $\m$}\noindent
\par So far, for any given $\h{\bf V}\in\mj$, we have obtained
a new ${\bf V}$ solving \eqref{3-3}, \eqref{3-4}, and \eqref{3-17-3}.
It follows from \eqref{3-a}, \eqref{3-b-b}, \eqref{3-b},
\eqref{3-b-est}, and \eqref{an27-A-a-a-a-a-a} that
\begin{equation}\label{4-100}
\|{\bf V}\|_{H_\ast^4(\m)}
\leq \mc_6^\star(\delta^2+\delta\sigma_p+\sigma_p),
\end{equation}
where
$\mc_6^\star=\mc_5^\star\bigl(1+\sum_{j=1}^4\mc_j^\star\bigr)$
depends only on the data and $\delta_{sub}$.
Define the map $\mt$ by
\begin{equation}\label{4-101}
\mt(\h{\bf V})={\bf V},
\qquad \h{\bf V}\in\mj.
\end{equation}
Let
\[
\sigma_0^\star
=\frac1{2\left(2(\mc_6^\star)^2+\mc_6^\star+1\right)},
\quad
\delta=2\mc_6^\star\sigma_p.
\]
If $\sigma_p\leq\sigma_0^\star$, then
\[
\|{\bf V}\|_{H_\ast^4(\m)}\leq\delta.
\]
Together with the boundary conditions established above,
this shows that $\mt$ maps $\mj$ into itself.

\par Next, we show that $\mt$ is a contraction in $\mj$.
Let $\h{\bf V}^i\in\mj$, $i=1,2$, and set
\[
{\bf V}^i=\mt(\h{\bf V}^i),\qquad
\h{\bf Y}=\h{\bf V}^1-\h{\bf V}^2,\qquad
{\bf Y}={\bf V}^1-{\bf V}^2.
\]
We first estimate $Y_4$ and $Y_5$.
By \eqref{3-3} and \eqref{3-4},
\begin{equation}\label{3-53}
\begin{cases}
\begin{aligned}
&\p_{x_1}Y_4
+\frac{\h V_2^1}{\bar u+\h V_1^1}\p_{x_2}Y_4
+\frac{\h V_3^1}{\bar u+\h V_1^1}\p_{x_3}Y_4\\
&=-\bigg(
\frac{\h V_2^1}{\bar u+\h V_1^1}
-\frac{\h V_2^2}{\bar u+\h V_1^2}
\bigg)\p_{x_2}V_4^2
-\bigg(
\frac{\h V_3^1}{\bar u+\h V_1^1}
-\frac{\h V_3^2}{\bar u+\h V_1^2}
\bigg)\p_{x_3}V_4^2,
\quad {\rm in}\ \m,\\
&Y_4(0,x')=0,\quad {\rm on}\ \Gamma_0,
\end{aligned}
\end{cases}
\end{equation}
and
\begin{equation}\label{3-54}
\begin{cases}
\begin{aligned}
&\p_{x_1}Y_5
+\frac{\h V_2^1}{\bar u+\h V_1^1}\p_{x_2}Y_5
+\frac{\h V_3^1}{\bar u+\h V_1^1}\p_{x_3}Y_5\\
&=-\bigg(
\frac{\h V_2^1}{\bar u+\h V_1^1}
-\frac{\h V_2^2}{\bar u+\h V_1^2}
\bigg)\p_{x_2}V_5^2
-\bigg(
\frac{\h V_3^1}{\bar u+\h V_1^1}
-\frac{\h V_3^2}{\bar u+\h V_1^2}
\bigg)\p_{x_3}V_5^2,
\quad {\rm in}\ \m,\\
&Y_5(0,x')=0,\quad {\rm on}\ \Gamma_0.
\end{aligned}
\end{cases}
\end{equation}
The weighted transport estimate gives
\begin{equation}\label{3-55}
\|(Y_4,Y_5)\|_{H_\ast^3(\m)}
\leq \mc_7^\star\|{\bf V}^2\|_{H_\ast^4(\m)}
\|\h{\bf Y}\|_{H_\ast^3(\m)}
\leq \mc_7^\star\delta\|\h{\bf Y}\|_{H_\ast^3(\m)}.
\end{equation}

\par Next, we estimate the difference of the vorticity. Define
\[
(\omega_1^d,\omega_2^d,\omega_3^d)
=(\omega_1^1-\omega_1^2,\omega_2^1-\omega_2^2,
\omega_3^1-\omega_3^2).
\]
It follows from \eqref{3-13} that
\begin{equation}\label{3-56}
\begin{cases}
\begin{aligned}
&\bigg(
\p_{x_1}
+\frac{\h V_2^1}{\bar u+\h V_1^1}\p_{x_2}
+\frac{\h V_3^1}{\bar u+\h V_1^1}\p_{x_3}
\bigg)\omega_1^d+\mu^1\omega_1^d\\
&=F_1^1-F_1^2
-\bigg(
\frac{\h V_2^1}{\bar u+\h V_1^1}
-\frac{\h V_2^2}{\bar u+\h V_1^2}
\bigg)\p_{x_2}\omega_1^2\\
&\quad-\bigg(
\frac{\h V_3^1}{\bar u+\h V_1^1}
-\frac{\h V_3^2}{\bar u+\h V_1^2}
\bigg)\p_{x_3}\omega_1^2
-(\mu^1-\mu^2)\omega_1^2,
\quad {\rm in}\ \m,\\
&\omega_1^d(0,x')=0,\quad {\rm on}\ \Gamma_0,
\end{aligned}
\end{cases}
\end{equation}
where $\mu^i$ and $F_1^i$, $i=1,2$, are defined as in
\eqref{3-13}, with
$(\hat V_1,\hat V_2,\hat V_3,V_4,V_5,\hat V_6)$ replaced by
$(\hat V_1^i,\hat V_2^i,\hat V_3^i,$\\$V_4^i,V_5^i,\hat V_6^i)$.
Furthermore, \eqref{3-14-1} gives
\begin{equation*}
\begin{aligned}
\omega_2^d
&=\frac{\h V_2^1\omega_1^d+\p_{x_3}Y_4}{\bar u+\h V_1^1}
-\frac{
K_0+V_4^1-(\bar\Phi+\h V_6^1)
-\frac12\left((\bar u+\h V_1^1)^2+(\h V_2^1)^2+(\h V_3^1)^2\right)
}{\gamma(\bar u+\h V_1^1)}\p_{x_3}Y_5\\
&\quad-\bigg(
\frac{
K_0+V_4^1-(\bar\Phi+\h V_6^1)
-\frac12\left((\bar u+\h V_1^1)^2+(\h V_2^1)^2+(\h V_3^1)^2\right)
}{\gamma(\bar u+\h V_1^1)}\\
\end{aligned}
\end{equation*}\begin{equation}\label{3-57}
\begin{aligned}
&\qquad\qquad-
\frac{
K_0+V_4^2-(\bar\Phi+\h V_6^2)
-\frac12\left((\bar u+\h V_1^2)^2+(\h V_2^2)^2+(\h V_3^2)^2\right)
}{\gamma(\bar u+\h V_1^2)}
\bigg)\p_{x_3}V_5^2\\
&\quad+\bigg(
\frac{\h V_2^1}{\bar u+\h V_1^1}
-\frac{\h V_2^2}{\bar u+\h V_1^2}
\bigg)\omega_1^2
+\bigg(
\frac1{\bar u+\h V_1^1}
-\frac1{\bar u+\h V_1^2}
\bigg)\p_{x_3}V_4^2,
\quad {\rm in}\ \m,
\end{aligned}
\end{equation}
and
\begin{equation}\label{3-57-1}
\begin{aligned}
\omega_3^d
&=\frac{\h V_3^1\omega_1^d-\p_{x_2}Y_4}{\bar u+\h V_1^1}
+\frac{
K_0+V_4^1-(\bar\Phi+\h V_6^1)
-\frac12\left((\bar u+\h V_1^1)^2+(\h V_2^1)^2+(\h V_3^1)^2\right)
}{\gamma(\bar u+\h V_1^1)}\p_{x_2}Y_5\\
&\quad+\bigg(
\frac{
K_0+V_4^1-(\bar\Phi+\h V_6^1)
-\frac12\left((\bar u+\h V_1^1)^2+(\h V_2^1)^2+(\h V_3^1)^2\right)
}{\gamma(\bar u+\h V_1^1)}\\
&\qquad\qquad-
\frac{
K_0+V_4^2-(\bar\Phi+\h V_6^2)
-\frac12\left((\bar u+\h V_1^2)^2+(\h V_2^2)^2+(\h V_3^2)^2\right)
}{\gamma(\bar u+\h V_1^2)}
\bigg)\p_{x_2}V_5^2\\
&\quad+\bigg(
\frac{\h V_3^1}{\bar u+\h V_1^1}
-\frac{\h V_3^2}{\bar u+\h V_1^2}
\bigg)\omega_1^2
-\bigg(
\frac1{\bar u+\h V_1^1}
-\frac1{\bar u+\h V_1^2}
\bigg)\p_{x_2}V_4^2,
\quad {\rm in}\ \m.
\end{aligned}
\end{equation}
By the same argument as in Lemma \ref{proposition3-2},
we  use
\eqref{3-55}, \eqref{3-57}, and \eqref{3-57-1} to obtain
\begin{equation}\label{3-59}
\begin{aligned}
\|(\omega_1^d,\omega_2^d,\omega_3^d)\|_{H_\ast^2(\m)}
&\leq \mc_7^\star\bigg(
\|\h{\bf Y}\|_{H_\ast^3(\m)}
\|(\omega_1^2,V_4^2,V_5^2)\|_{H_\ast^3(\m)}
+\|\h{\bf V}^1\|_{H_\ast^3(\m)}
\|(Y_4,Y_5)\|_{H_\ast^3(\m)}
\bigg)\\
&\leq \mc_7^\star\delta\|\h{\bf Y}\|_{H_\ast^3(\m)}.
\end{aligned}
\end{equation}

\par Finally, we estimate $(Y_1,Y_2,Y_3,Y_6)$.
It follows from \eqref{3-17-3} and \eqref{3-18-3} that
\begin{equation}\label{7-17-4}
\begin{cases}
\partial_{x_1}(\bar a_1(x_1)Y_1)
+\partial_{x_2}(\bar a_2(x_1)Y_2)
+\p_{x_3}(\bar a_2(x_1)Y_3)
-\p_{x_1}(\bar a_3(x_1)Y_6)\\
=\partial_{x_1}(F_2^1-F_2^2)
+\p_{x_2}(F_3^1-F_3^2)
+\p_{x_3}(F_4^1-F_4^2),
\quad &{\rm in}\ \m,\\
\p_{x_2}Y_3-\p_{x_3}Y_2=\omega_1^d,
\quad &{\rm in}\ \m,\\
\p_{x_3}Y_1-\p_{x_1}Y_3=\omega_2^d,
\quad &{\rm in}\ \m,\\
\p_{x_1}Y_2-\p_{x_2}Y_1=\omega_3^d,
\quad &{\rm in}\ \m,\\
\Delta Y_6+\bar a_3(x_1)Y_1+\bar a_4(x_1)Y_6
=F_5^1-F_5^2,
\quad &{\rm in}\ \m,\\
Y_2(0,x')=Y_3(0,x')=Y_6(0,x')=0,
\quad &{\rm on}\ \Gamma_0,\\
Y_1(L,x')=Y_6(L,x')=0,
\quad &{\rm on}\ \Gamma_L,\\
(n_2Y_2+n_3Y_3)(x_1,x')
=(n_2\p_{x_2}Y_6+n_3\p_{x_3}Y_6)(x_1,x')=0,
\quad &{\rm on}\ \Gamma_w,
\end{cases}
\end{equation}
where $F_j^i$ $(i=1,2,\ j=2,3,4,5)$ are defined as in
\eqref{3-17-3}, with
$(\hat V_1,\hat V_2,\hat V_3,V_4,V_5,\hat V_6)$ replaced by
$(\hat V_1^i,\hat V_2^i,\hat V_3^i,V_4^i,V_5^i,\hat V_6^i)$.
By the div-curl decomposition and the arguments in
Lemmas \ref{le-h1} and \ref{pro6}, we obtain the following
$H_\ast^3(\m)$ estimate:
\begin{equation}\label{7-1}
\begin{aligned}
\|(Y_1,Y_2,Y_3,Y_6)\|_{H_\ast^3(\m)}
&\leq \mc_7^\star\bigg(
\|(F_2^1-F_2^2,F_3^1-F_3^2,F_4^1-F_4^2)\|_{H_\ast^3(\m)}
+\|F_5^1-F_5^2\|_{H^1(\m)}\\
&\qquad\quad
+\|(F_5^1-F_5^2)(0,\cdot)\|_{H^1(\Md)}
+\|(\omega_1^d,\omega_2^d,\omega_3^d)\|_{H_\ast^2(\m)}
\bigg)\\
&\leq \mc_7^\star\delta\|\h{\bf Y}\|_{H_\ast^3(\m)}.
\end{aligned}
\end{equation}
The constant $\mc_7^\star>0$ depends only on the data and
$\delta_{sub}$. Combining the preceding estimates gives
\begin{equation}\label{contraction-cy}
\|{\bf Y}\|_{H_\ast^3(\m)}
\leq 3\mc_7^\star\delta\|\h{\bf Y}\|_{H_\ast^3(\m)}.
\end{equation}
Set
\[
\sigma_1^\star
=\min\left\{\sigma_0^\star,
\frac1{12\mc_6^\star\mc_7^\star}\right\}.
\]
For $\sigma_p\leq\sigma_1^\star$, we have
$
3\mc_7^\star\delta
=6\mc_6^\star\mc_7^\star\sigma_p\leq\frac12.
$
Hence $\mt$ is a contraction on $\mj$ with respect to the
$H_\ast^3(\m)$ norm so that there exists a unique fixed point   $ {\bf V}\in \mj$. The proof of Theorem \ref{th1} is completed.

\section{ The stability analysis in the circular cylinder }\noindent
\par In this section, we establish the structural stability of
one-dimensional smooth subsonic flows with self-gravitation
under axisymmetric perturbations of suitable boundary conditions.

\subsection{The reformulation of 3-D axisymmetric self-gravitating flows}\noindent
\par For the three-dimensional axisymmetric
self-gravitating Euler-Poisson system, the angular
momentum $rw$, the pseudo-Bernoulli quantity $K$, and the
entropy $S$ satisfy the following transport equations:
\begin{align}\label{2-1-ax}
&\bigg(\p_x+\frac vu\p_r\bigg)(rw)=0,\\\label{2-z-ax}
&\bigg(\p_x+\frac vu\p_r\bigg)K=0,\\\label{2-x-ax}
&\bigg(\p_x+\frac vu\p_r\bigg)S=0.
\end{align}
The deformation-curl-Poisson system \eqref{dc} reduces to
\begin{equation}\label{dc-ax}
\begin{cases}
\begin{aligned}
&\partial_x\bigg(r\mh(K,S,\Phi,{\bf u})u\bigg)
+\partial_r\bigg(r\mh(K,S,\Phi,{\bf u})v\bigg)=0,\\
&u(\p_xv-\p_ru)
=w\p_rw+\frac{w^2}{r}
+\frac{e^S\rho^{\gamma-1}}{\gamma-1}\p_r S-\p_rK,\\
&\bigg(\p_x^2+\p_r^2+\frac1r\p_r\bigg)\Phi
=\mh(K,S,\Phi,{\bf u}).
\end{aligned}
\end{cases}
\end{equation}

\par Set
\begin{gather*}
(W_1,W_2,W_3)(x,r)=(u,v,w)(x,r)-(\bar u(x),0,0),
\quad (x,r)\in\mn,\\
(W_4,W_5,W_6)(x,r)=(K,S,\Phi)(x,r)-(K_0,S_0,\bar\Phi(x)),
\quad (x,r)\in\mn.
\end{gather*}
Define the solution space $\ma$ which consists of
${\bf W}=(W_1,\cdots,W_6)\in
\left(C^{2,\alpha}(\overline\mn)\right)^6$
satisfying the estimate
\begin{equation}\label{5-1}
\|{\bf W}\|_{C^{2,\alpha}(\overline\mn)}
:=\sum_{i=1}^6\|W_i\|_{C^{2,\alpha}(\overline\mn)}
\leq\delta,
\end{equation}
and the following compatibility conditions:
\begin{equation}\label{5-2}
\begin{cases}
(\p_rW_1,\p_rW_4,\p_rW_5,\p_rW_6)(x,0)
=
(W_2,W_3)(x,0)=(\p_r^2W_2,\p_r^2W_3)(x,0)
=0
& x\in[0,L],\\
(\p_rW_1,\p_rW_4,\p_rW_5,\p_rW_6)(x,1)
=
(W_2,W_3)(x,1)=
(\p_r^2W_2+\p_rW_2)(x,1)=0,
&x\in[0,L].
\end{cases}
\end{equation}
where $\delta>0$ is a constant to be determined later.
Given $\hat{\bf W}\in\ma$, we will construct an iterative
procedure that generates a new ${\bf W}$, and thus one can
define a mapping from $\ma$ to itself by choosing a suitably
small positive constant $\delta$.

\subsection{Solving the linearized transport equations }\noindent
\par The angular momentum, the
pseudo-Bernoulli quantity, and the entropy will be determined
by the following linearized transport equations:
\begin{equation}\label{5-7}
\begin{cases}
\begin{aligned}
&\bigg(\p_x+\frac{\h W_2}{\bar u+\h W_1}\p_r\bigg)
(rW_3,W_4,W_5)=0,
&&{\rm in}\ \mn,\\
&(W_3,W_4,W_5)(0,r)
=(w_{en},K_{en},S_{en})(r)-(0,K_0,S_0),
&&{\rm on}\ \Gamma_0.
\end{aligned}
\end{cases}
\end{equation}
{For any $(x,r)\in\mn$, the quantities
$rW_3$, $W_4$, and $W_5$ are constant along the
characteristic determined by}
\begin{equation}\label{5-10}
\begin{cases}
\displaystyle\frac{\mathrm d}{\mathrm ds}\hat\eta(s;x,r)
=I(s,\hat\eta(s;x,r)),\\
\hat\eta(x;x,r)=r,
\end{cases}
\end{equation}
where
\[
I(x,r)=\frac{\h W_2}{\bar u+\h W_1},
\qquad (x,r)\in\mn.
\]
Since $\hat{\bf W}\in\ma$ satisfies the compatibility
conditions \eqref{5-2}, one has
\begin{equation}\label{5-11}
I(x,0)=\p_r^2 I(x,0)=I(x,1)=0,\qquad x\in[0,L].
\end{equation}
Denote
\[
\eta_0(x,r)=\hat\eta(0;x,r),\qquad (x,r)\in\mn.
\]
{The standard theory of ordinary differential
equations gives a unique solution $\hat\eta(s;x,r)$ of
\eqref{5-10} for $s\in[0,L]$, with
$\hat\eta(s;x,r)\in[0,1]$ for $r\in[0,1]$. In particular,
\[
\hat\eta(s;x,0)=0,\qquad \hat\eta(s;x,1)=1.
\]
The estimates for the characteristic equation give}
\begin{equation}\label{5-13}
\|\eta_0-r\|_{C^{2,\alpha}(\overline\mn)}
\leq\mc\|\h{\bf W}\|_{C^{2,\alpha}(\overline\mn)}.
\end{equation}
Differentiating \eqref{5-10} twice with respect
to $r$ and setting $r=0$ gives
\begin{equation}\label{5-14}
\begin{cases}
\frac{\mathrm d}{\mathrm ds}\p_r^2\hat\eta(s;x,0)
=\p_r^2 I(s,\hat\eta(s;x,0))
  (\p_r\hat\eta(s;x,0))^2
+\p_r I(s,\hat\eta(s;x,0))\p_r^2\hat\eta(s;x,0)\\
=\p_r I(s,\hat\eta(s;x,0))\p_r^2\hat\eta(s;x,0),\\
\p_r^2\hat\eta(x;x,0)=0,
\end{cases}
\end{equation}
from which one concludes that $\p_r^2\hat\eta(s;x,0)=0$
for any $s\in[0,L]$ and $x\in[0,L]$. Thus
\[
\p_r^2\eta_0(x,0)=0,\qquad x\in[0,L].
\]

\par Since $rW_3$, $W_4$, and $W_5$ are conserved along
the trajectory, one has
\begin{equation}\label{5-15}
\begin{cases}
rW_3(x,r)=\eta_0(x,r)w_{en}(\eta_0(x,r)),
&(x,r)\in\mn,\\
W_4(x,r)=K_{en}(\eta_0(x,r))-K_0,
&(x,r)\in\mn,\\
W_5(x,r)=S_{en}(\eta_0(x,r))-S_0,
&(x,r)\in\mn.
\end{cases}
\end{equation}
Set
\begin{equation}\label{5-16}
W_3(x,r)=
\begin{cases}
\displaystyle\frac{\eta_0(x,r)w_{en}(\eta_0(x,r))}{r},
&(x,r)\in[0,L]\times(0,1],\\[4pt]
0,&(x,r)\in[0,L]\times\{0\}.
\end{cases}
\end{equation}
Then direct computation yields
\begin{equation*}
\begin{aligned}
&\p_rW_3
=\p_r\eta_0\frac{w_{en}}r
+w_{en}'\p_r\eta_0\frac{\eta_0}r
-\frac{w_{en}}r\frac{\eta_0}r,\\
&\p_r^2W_3
=\p_r^2\eta_0\frac{w_{en}}r
+2(\p_r\eta_0)^2\frac{w_{en}'}r
+w_{en}''(\p_r\eta_0)^2\frac{\eta_0}r
+w_{en}'\p_r^2\eta_0\frac{\eta_0}r\\
&\quad-2\p_r\eta_0\frac{w_{en}}{r^2}
-2w_{en}'\p_r\eta_0\frac{\eta_0}{r^2}
+\frac{2\eta_0w_{en}}{r^3},\\
&
\p_rW_4=K_{en}'(\eta_0)\p_r\eta_0,\quad
\p_r^2W_4=K_{en}''(\eta_0)(\p_r\eta_0)^2
+K_{en}'(\eta_0)\p_r^2\eta_0,\\
&
\p_rW_5=S_{en}'(\eta_0)\p_r\eta_0,\quad
\p_r^2W_5=S_{en}''(\eta_0)(\p_r\eta_0)^2
+S_{en}'(\eta_0)\p_r^2\eta_0.
\end{aligned}
\end{equation*}
Thus it holds that
\begin{equation}\label{5-17}
\begin{cases}
\begin{aligned}
& \lim_{r\rightarrow 0^+}\p_r^2W_3(x,r)=2\p_r^2 \eta_0(x,0)\p_r \eta_0(x,0)w_{en}'(0)+ (\p_r \eta_0(x,0))^3w_{en}''(0)=0, \ \ x\in[0,L],\\
&(\p_rW_4
,\p_rW_5)(x,0)=
 W_3(x,1)=(\p_rW_4,\p_rW_5)(x,1)=0, \ \ x\in[0,L].
\end{aligned}
\end{cases}
\end{equation}
Therefore, one can conclude from \eqref{5-13}-\eqref{5-17} that
\begin{equation}\label{5-18}
\begin{aligned}
\|(W_3,W_4,W_5)\|_{C^{2, \alpha}(\overline\mn)}
\leq \mc_1^\flat\sigma_v,
\end{aligned}
\end{equation}
and
\begin{equation}\label{5-19}
\begin{cases}
W_3(x,0)=\p_r^2W_3(x,0)=(\p_rW_4,\p_rW_5)(x,0)=0,\ \ x\in[0,L],\\
W_3(x,1)=(\p_rW_4,\p_rW_5)(x,1)=0, \ \ x\in[0,L].\\
\end{cases}
\end{equation}
The estimate constant $\mc_1^\flat>0$ depends only on the data and $\alpha$.
\subsection{ Solving the linearized elliptic system }\label{4-2-ell}\noindent
\par It follows from \eqref{dc-ax}  that $(W_1,W_2,W_6)$ satisfies  \begin{equation}\label{5-21}
\begin{cases}
\begin{aligned}
&\p_x (r\x a_1(x)W_1) + \p_r (r\x a_2(x)W_2)-\p_x (r\x a_3(x)W_6)=\p_x (rH_1)+\p_r (rH_2),&{\rm{in}} \  \ \mn,\\
&\p_x W_2-\p_r W_1= H_3,&{\rm{in}} \  \ \mn,\\
&\bigg(\p_x^2+\p_r^2+\frac1r{\p_r}\bigg) W_6+\bar a_3(x)W_1+\bar a_4(x)W_6=H_4 ,&{\rm{in}} \  \ \mn,\\
&W_2(0,r)=v_{en}(r),\ \ W_6(0,r)= \Phi_{en}(r),\qquad \quad &{\rm{on}} \  \ \Gamma_0,\\
&W_1(L,r)= {u_{ex}}(r)-\bar u(L), \ \  W_6(L,r)= \Phi_{ex}(r)-\bar\Phi(L),\ \ &{\rm{on}} \  \ \Gamma_L,\\
&W_2(x,0)=\p_r W_6(x,0)=0,\ \ &{\rm{on}} \  \ \Gamma_a,\\
& W_2(x,1)= \p_r W_6(x,1)=0,\ \ &{\rm{on}} \  \ \Gamma_w,\\
\end{aligned}
\end{cases}
\end{equation}
where
 \begin{equation*}
\begin{aligned}
&\x a_1(x)=\bar\rho (1-\bar M^2), \ \ \bar M^2(x)=\frac{\bar u^2}{\bar c^2}, \ \ \x a_2(x)=\bar \rho,\ \
\x a_3(x)=\frac{\bar \rho \bar u}{\bar c^2}, \ \
 \x a_4(x)=\frac{\bar \rho}{\bar c^2}, \ \ x\in [0,L],\\
  &H_1(x,r)=-\bar u\bigg(\mh( W_4+K_0, W_5+ S_0,{\h W_6}+\bar\Phi,\h W_1+\bar u,\h W_2, W_3 )
-\mh( K_0,S_0,\bar\Phi,\bar u )
+ \frac{\bar\rho\bar u}{\bar c^2}\h W_1
+\frac{\bar \rho}{\bar c^2}\h W_6\bigg)\\
&\quad\qquad\quad \ \ -\bigg(\mh( W_4+K_0, W_5+ S_0,\h W_6+\bar\Phi,\h W_1+\bar u,\h W_2, W_3)
-\mh(K_0,S_0,\bar\Phi,\bar u  )\bigg)\h W_1,\ \ (x,r)\in \mn,\\
\end{aligned}
\end{equation*}
\begin{equation*}
\begin{aligned}
& H_2(x,r)
=-\bigg(\mh( W_4+K_0, W_5+ S_0,\h W_6+\bar\Phi,\h W_1+\bar u,\h W_2, W_3)
-\mh(K_0,S_0,\bar\Phi,\bar u )\bigg)\h W_2,\ \ (x,r)\in \mn,\\
&H_3(x,r)
=\frac1{\bar u+\h W_1}
\bigg(\frac{e^{W_5+S_0}\mh^{\gamma-1}(W_4+K_0, W_5+ S_0,\h W_6+\bar\Phi,\h W_1+\bar u,\h W_2, W_3 ) }{\gamma-1}\p_r W_5+W_3\p_rW_3\\
&\qquad\qquad\qquad\qquad+
\frac{W_3^2}{r}-\p_rW_4\bigg),\ \ (x,r)\in \mn,\\
&H_4(x,r)
=\mh( W_4+K_0, W_5+ S_0,\h W_6+\bar\Phi,\h W_1+\bar u,\h W_2, W_3)-\mh(K_0,S_0,\bar\Phi,\bar u  )
+ \frac{\bar\rho\bar u}{\bar c^2}\h W_1\\
&\qquad\qquad\quad+\frac{\bar \rho}{\bar c^2}\h W_6, \  \ (x,r)\in \mn.\\
\end{aligned}
\end{equation*}
{By the definitions of} $ H_j(j=1,\cdots,4) $ and
\eqref{5-18}-\eqref{5-19}, there holds
\begin{equation}\label{5-23}
\|( H_1, H_2, H_4)\|_{C^{2, \alpha}(\overline\mn)}+\| H_3\|_{C^{1, \alpha}(\overline\mn)}
 \leq \mc_2^\flat(\delta^2+\delta\sigma_v+\sigma_v)
\end{equation}
and
\begin{equation}\label{5-22}
\begin{cases}
{(H_2,H_3)(x,0)=(\p_rH_1,\p_rH_4)(x,0)=(0,0),\quad \p_r^2H_2(x,0)=0}, &x\in[0,L],\\
{(H_2,H_3)(x,1)=(\p_rH_1,\p_rH_4)(x,1)=(0,0),\quad \p_r^2H_2(x,1)+\p_rH_2(x,1)=0}, &x\in[0,L].\\
\end{cases}
\end{equation}
The estimate constant     $ \mc_2^\flat>0 $  depends only on the data and $ \alpha $.
\subsubsection{Homogenizing the boundary data }\noindent
 \par To solve the linear boundary value  problem \eqref{5-21}, we first homogenize the boundary data. Set
 \begin{gather}\label{5-d}
\bar W_1(x,r)= W_1(x,r)-({u_{ex}}(r)-\bar u(L)), \ \ \bar W_2(x,r)=W_2(x,r)-v_{en}(r),\ \ (x,r)\in\mn,\\\label{5-f}
\Psi(x,r)=W_6(x,r)- \bigg(\frac{L-x}{L}\Phi_{en}(r)+ \frac{x}{L} (\Phi_{ex}(r)-\bar\Phi(L))\bigg),\ \  (x,r)\in\mn.
 \end{gather}
Then \eqref{5-21} is equivalent to
\begin{equation}\label{5-25}
\begin{cases}
\begin{aligned}
&\p_x (r\x a_1(x)\x W_1) + \p_r (r\x a_2(x)\x W_2)-\p_x (r\x a_3(x)\Psi)=\p_x (r\x H_1)+\p_r (r\x H_2),&{\rm{in}} \  \ \mn,\\
&\p_x \x W_2-\p_r \x W_1= \x H_3,&{\rm{in}} \  \ \mn,\\
&\bigg(\p_x^2+\p_r^2+\frac1r{\p_r}\bigg) \Psi+\bar a_3(x)\x W_1+\bar a_4(x)\Psi=\x H_4 ,&{\rm{in}} \  \ \mn,\\
&\x W_2(0,r)=\Psi(0,r)= 0,\qquad \quad &{\rm{on}} \  \ \Gamma_0,\\
&\x W_1(L,r)= \Psi(L,r)= 0,\ \ &{\rm{on}} \  \ \Gamma_L,\\
&\x W_2(x,0)=\p_r\Psi(x,0)=0,\ \ &{\rm{on}} \  \ \Gamma_a,\\
&\x W_2(x,1)= \p_r\Psi(x,1)=0,\ \ &{\rm{on}} \  \ \Gamma_w,\\
\end{aligned}
\end{cases}
\end{equation}
where
\begin{equation*}
\begin{aligned}
 \bar H_1(x,r)&={-\x a_1(x)(u_{ex}-\bar u(L))
 +\x a_3(x)\bigg(\frac{L-x}{L}\Phi_{en}
 +\frac{x}{L}(\Phi_{ex}-\bar\Phi(L))\bigg)} +H_1,\ \ (x,r)\in\mn,\\
 \bar H_2(x,r)&={-\x a_2(x)v_{en}+H_2,\ \ \bar H_3(x,r)=u_{ex}'+H_3},\ \ (x,r)\in\mn,\\
\bar  H_4(x,r)&=- \bigg(\frac{L-x}{L}\bigg(\Phi_{en}''+\frac{\Phi_{en}'}{r}\bigg)+ \frac{x}{L} \bigg(\Phi_{ex}''+\frac{\Phi_{ex}'}{r}\bigg)\bigg)-\x a_3({u_{ex}}-\bar u(L))\\
&\quad -\x a_4 \bigg(\frac{L-x}{L}\Phi_{en}+ \frac{x}{L} (\Phi_{ex}-\bar\Phi(L))\bigg)
+ H_4, \ \ (x,r)\in\mn.\\
\end{aligned}
\end{equation*}
\par To solve \eqref{5-25},  we first consider the following problem:
\begin{equation}\label{5-26}
\begin{cases}
(\p_x^2+\p_r^2)\phi=-\bar H_3,&{\rm in}\ \mn,\\
\p_x\phi(0,r)=0,&{\rm on}\ \Gamma_0,\\
\phi(L,r)=0,&{\rm on}\ \Gamma_L,\\
\phi(x,0)=0,&{\rm on}\ \Gamma_a,\\
\phi(x,1)=0,&{\rm on}\ \Gamma_w.
\end{cases}
\end{equation}
By  the estimate \eqref{5-23} and the compatibility condition \eqref{5-22}, there hold $ \bar H_3\in C^{1, \alpha}(\overline\mn) $ and
\begin{equation}\label{5-g}
\bar H_3(x,0)=\bar H_3(x,1)=0, \ \ x\in[0,L].
\end{equation}
   Then the standard  elliptic theory in \cite{GT98} shows that the problem \eqref{5-26} has a unique solution $ \phi\in C^{3,\alpha}(\mn)\cap
 C^{2,\alpha}(\overline\mn) $. To deal with the singularity near the corner, one can use the standard symmetric extension
technique to extend $ \phi $ and $ \bar H_3 $ as follows:
\begin{equation}\label{5-27}
(\phi^e,\bar H_3^e)(x,r)=
\begin{cases}
(\phi,\bar H_3)(x,r), \ \ &{\rm{for}}\ \ (x,r)\in [0,L]\times[0,1],\\
-(\phi,\bar H_3)(x,-r), \ \ &{\rm{for}}\ \ (x,r)\in [0,L]\times[-1,0],\\
-(\phi,\bar H_3)(x,2-r), \ \ &{\rm{for}}\ \ (x,r)\in [0,L]\times[1,2].\\
\end{cases}
\end{equation}
Then   $ \phi^e $ satisfies
\begin{equation}\label{5-28}
\begin{cases}
(\p_x^2+\p_r^2)\phi^e=-\bar H_3^e, \ \ {\rm{in}}\ \ \Omega^e=(0,L)\times(-1,2), \\
\p_x\phi^e(0,r)=\phi^e(L,r)=0, \ \ r\in[-1,2],\\
\phi^e(x,-1)=\phi^e(x,2)=0,\ \ x\in[0,L].
\end{cases}
\end{equation}
 Thus the regularity of $\phi $ on $\overline\mn $ can be improved to be
$ C^{3,\alpha}(\overline\mn) $ with the estimate
\begin{equation}\label{5-29}
\|\phi\|_{C^{3, \alpha}(\overline\mn)}\leq \mc(L)\|\bar H_3\|_{C^{1, \alpha}(\overline\mn)}
\end{equation}
and the  compatibility conditions
\begin{equation}\label{5-30}
\begin{cases}
\p_r^2\phi(x,0)=\p_r^2\phi(x,1)=0,\ \ x\in[0,L],\\
\p_x\phi(x,0)=\p_x\phi(x,1)=0,\ \ x\in[0,L],\\
\p_r^2\p_x\phi(x,0)=\p_r^2\p_x\phi(x,1)=0,\ \ x\in[0,L].\\
\end{cases}
\end{equation}
\par Define
\begin{equation}\label{5-31-a}
\e W_1=\bar W_1-\p_r \phi,\ \ \e W_2=\bar W_2+\p_x \phi\ \ {\rm{in}}\ \ \mn.
\end{equation}
 Then \eqref{5-25} can be transformed to
\begin{equation}\label{5-31}
\begin{cases}
\begin{aligned}
&\p_x (r\x a_1(x)\e W_1) + \p_r (r\x a_2(x)\e W_2)-\p_x (r\x a_3(x)\Psi)=\p_x(r\e H_1)+\p_r(r\e H_2),&{\rm{in}} \  \ \mn,\\
&\p_x \e W_2-\p_r \e W_1=0,&{\rm{in}} \  \ \mn,\\
&\bigg(\p_x^2+\p_r^2+\frac1r\p_r\bigg) \Psi+\x a_3(x)\e W_1+\x a_4(x)\Psi =\e H_4,&{\rm{in}} \  \ \mn,\\
&\e W_2(0,r)= \Psi(0,r)=0,\ \ &{\rm{on}} \  \ \Gamma_0,\\
&\e W_1(L,r)=\Psi(L,r)=0,\ \ &{\rm{on}} \  \ \Gamma_L,\\
&\e W_2(x,0)=\p_r\Psi(x,0)=0,\ \ &{\rm{on}} \  \ \Gamma_a,\\
&\e W_2(x,1)= \p_r\Psi(x,1)=0,\ \ &{\rm{on}} \  \ \Gamma_w,\\
\end{aligned}
\end{cases}
\end{equation}
where
\begin{equation*}
\begin{aligned}
\e H_1(x,r)
={\bar H_1}-\x a_1\p_r \phi, \ \
\e H_2(x,r)=\bar H_2+\x a_2\p_x \phi,\ \
\e H_4(x,r)
{=\bar H_4-\x a_3\p_r\phi},\ \ (x,r)\in\mn. \end{aligned}
\end{equation*}
Note that $\frac{\Phi_{en}'}{r}$ and
   $\frac{\Phi_{ex}'}{r}$ in $\e H_4$  need a further analysis. Due to $ \Phi_{en}'(0)=\Phi_{ex}'(0)=0 $, there holds
   \begin{eqnarray*}
   &&\bigg\|\frac{\Phi_{en}'}{r}
   \bigg\|_{C^{0,\alpha}([0,1])}=
   \bigg\|\int_0^1
   \Phi_{en}''(sr)\de s
   \bigg\|_{C^{0,\alpha}([0,1])}
   \leq  \|{\Phi_{en}''}
   \|_{C^{0,\alpha}([0,1])}, \\
   &&\bigg\|\frac{\Phi_{ex}'}{r}
   \bigg\|_{C^{0,\alpha}([0,1])}=
   \bigg\|\int_0^1
   \Phi_{ex}''(sr)\de s
   \bigg\|_{C^{0,\alpha}([0,1])}
   \leq  \|{\Phi_{ex}''}
   \|_{C^{0,\alpha}([0,1])}.
   \end{eqnarray*}
   \par The second equation in \eqref{5-31} implies that there exists a potential function $ \psi$ such that
   \begin{equation}\label{5-32-a}
 {\p_r\psi=\e W_2,\quad \p_x\psi=\e W_1\quad {\rm in}\ \mn,\quad \psi(0,0)=0.}
 \end{equation}
 Then $ \psi$ and $\Psi $ satisfy the following elliptic system:
\begin{equation}\label{5-32}
\begin{cases}
\begin{aligned}
&\p_x (r\x a_1(x)\p_x\psi) + \p_r (r\x a_2(x)\p_r\psi)-\p_x (r\x a_3(x)\Psi)=\p_x(r\e H_1)+\p_r(r\e H_2),&{\rm{in}} \  \ \mn,\\
&\bigg(\p_x^2+\p_r^2+\frac1r{\p_r}\bigg) \Psi+\x a_3(x)\p_x\psi+\x a_4(x)\Psi =\e H_4,&{\rm{in}} \  \ \mn,\\
&\psi(0,r)= \Psi(0,r)=0,\qquad &{\rm{on}} \  \ \Gamma_0,\\
&\p_x\psi(L,r)=  \Psi(L,r)=0,\ \ &{\rm{on}} \  \ \Gamma_L,\\
&\p_r\psi(x,0)= \p_r \Psi(x,0)=0, \ \ &{\rm{on}} \  \ \Gamma_a,\\
&\p_r\psi(x,1)= \p_r\Psi(x,1)=0, \ \ &{\rm{on}} \  \ \Gamma_w.\\
\end{aligned}
\end{cases}
\end{equation}
Obviously, the coefficients of equations in \eqref{5-32} tends to infinity as $ r $ goes to $ 0 $. To deal with the singularity near $ r=0 $, we rewrite the problem \eqref{5-32} in the three dimensional
setting. Define
\begin{equation*}
y_1=x,\ y_2=r\cos\tau,\ y_3=r\sin\tau,\ \tau\in[0,2\pi],
\end{equation*}
and
\begin{equation*}
\begin{aligned}
\mn_1&=\{(y_1,y_2,y_3):0<y_1<L,\ y_2^2+y_3^2< 1\},\quad
 \mn_2=\{y^{\prime}=(y_2,y_3): y_2^2+y_3^2< 1\}\\
\Sigma_{0}&=\{(y_1,y_2,y_3):y_1=0,\ y_2^2+y_3^2< 1\},\qquad \ \ \ \
\Sigma_{L}=\{(y_1,y_2,y_3):y_1=L,\ y_2^2+y_3^2< 1\},\\
\Sigma_{w}&=\{(y_1,y_2,y_3):0<y_1<L,\ y_2^2+y_3^2= 1\}.
\end{aligned}
\end{equation*}
Let
$$ \e \psi({\textbf y})
=\psi(y_1,|y^{\prime}|), \ \ {\rm{and}} \ \ \e \Psi({\textbf y})
=\Psi(y_1,|y^{\prime}|), \ \ {\textbf y}\in\mn_1.$$  Then $ (\e \psi,\e\Psi) $ satisfies
\begin{equation}\label{5-34}
\begin{cases}
\begin{aligned}
&\p_{y_1} (\x a_1(y_1)\p_{y_1}\e\psi) + \x a_2(y_1)(\p_{y_2}^2+\p_{y_3}^2)\e\psi-\p_{y_1} (\x a_3(y_1)\e\Psi)\\
&=\p_{y_1}\e H_1(y_1,|y^{\prime}|)+
\sum_{i=2}^3\p_{y_i}\bigg(\frac{y_i\e H_2(y_1,|y^{\prime}|)}
{|y^{\prime}|}\bigg),&{\rm{in}} \  \ \mn_1,\\
&\Delta_{{\textbf y}} \e\Psi{+\x a_3(y_1)\p_{y_1}\e\psi+\x a_4(y_1)\e\Psi} =\e H_4(y_1,|y^{\prime}|), &{\rm{in}} \  \ \mn_1,\\
&\e\psi(0,y^{\prime})=  \e\Psi(0,y^{\prime})=0,\ \ &{\rm{on}} \  \ \Sigma_0,\\
&\p_{y_1}\e\psi(L,y^{\prime})=  \e\Psi(L,y^{\prime})=0, \ \ &{\rm{on}} \  \ \Sigma_L,\\
&(y_2\p_{y_2}+y_3\p_{y_3})\e\psi(y_1,y^{\prime})
= (y_2\p_{y_2}+y_3\p_{y_3})\e\Psi(y_1,y^{\prime})
=0,\ \ &{\rm{on}} \  \ \Sigma_w.\\
\end{aligned}
\end{cases}
\end{equation}
\par Next, to solve the problem  \eqref{5-34}, we first give some elementary estimates which are often used in the following subsections.
\begin{lemma}\label{le-es}(\cite[Lemmas B.2 and B.4]{LXY10})\begin{enumerate}[ \rm (i)]
 \item If $ \varphi(x,r)\in C^{0,\alpha}(\overline\mn)$ with $0<\alpha<1 $, there exists a    constant $M_1>1 $  depending only on $ (L,\alpha)$   such that
     \begin{equation}\label{4-37-1}
\frac1{M_1}\|\varphi(y_1,|y^{\prime}|)\|_{C^{0,\alpha}(\overline{\mn_1})}\leq \|\varphi(x,r)\|_{C^{0,\alpha}(\overline{\mn})}
\leq M_1\|\varphi(y_1,|y^{\prime}|)\|_{C^{0,\alpha}(\overline{\mn_1})}.
\end{equation}
Furthermore, if $ \varphi(x,r)\in C^{k,\alpha}(\overline\mn)$ with $k=1 $ or  $k=2 $ and $\p_{r}\varphi(x,0)=0 $,  there exists a   constant $M_2>1 $ depending only on $ (L,\alpha)$   such that
     \begin{equation}\label{4-37-2}
\frac1{M_2}\|\varphi(y_1,|y^{\prime}|)\|_{C^{k,\alpha}(\overline{\mn_1})}\leq \|\varphi(x,r)\|_{C^{k,\alpha}(\overline{\mn})}
\leq M_2\|\varphi(y_1,|y^{\prime}|)\|_{C^{k,\alpha}(\overline{\mn_1})}.
\end{equation}
\item If $ \varphi(x,r)\in C^{1,\alpha}(\overline\mn) $ and $ \varphi(x,0)=0 $, then
\begin{equation}\label{5-64}
\sum_{i=2}^3\bigg\|\frac{y_i\varphi(y_1,|y^{\prime}|)}{|y^{\prime}|}\bigg
\|_{C^{1,\alpha}(\overline{\mn_1})} \leq M_3\|\varphi(x,r)
\|_{C^{1,\alpha}(\overline{\mn})}.
\end{equation}
Moreover, if $ \varphi(x,r)\in C^{2,\alpha}(\overline\mn) $ and $ \varphi(x,0)=\p_r^2\varphi(x,0)=0 $, then
    \begin{equation}\label{5-65}
\sum_{i=2}^3\bigg\|\frac{y_i\varphi(y_1,|y^{\prime}|)}{|y^{\prime}|}\bigg
\|_{C^{2,\alpha}(\overline{\mn_1})} \leq M_4\|\varphi(x,r)
\|_{C^{2,\alpha}(\overline{\mn})}.
\end{equation}
\end{enumerate}
The above estimate constants  $M_3>0 $ and $M_4>0 $ depend only on $ (L,\alpha)$.
\end{lemma}
   It follows from \eqref{4-37-1} that
\begin{equation}\label{5-37}
 \begin{aligned}
 \|(\e H_1,\e H_2,\e H_4)\|_{ C^{0,\alpha}(\overline{\mn_1})}
\leq \mc\bigg(\|( H_1, H_2, H_4)\|_{C^{0, \alpha}(\overline\mn)}+\| H_3\|_{C^{1, \alpha}(\overline\mn)}+\sigma_v\bigg)
 \end{aligned}
\end{equation}
for some constant     $ \mc>0 $  depending only on the data and $ \alpha $.

\subsubsection{The $H^1$  estimates for  the linearized elliptic system }\noindent
\par Define the following function space
\begin{eqnarray}\nonumber
\mathbb{H}=\left\{(\zeta_1,\zeta_2)\in [H^1(\mn_1)]^2:  \zeta_1 =0\ {{\rm{on}}} \ \Sigma_{0},\ \zeta_2=0 \ {{\rm{on}}} \ \Sigma_{0}\cup\Sigma_{L}
\right\}.
\end{eqnarray}
For any $(\zeta_1,\zeta_2)\in \mathbb{H}$, we have the following weak formulation for {\color{red}\eqref{5-34}}:
\begin{eqnarray}\label{5-34-a}
\mathcal{I}[(\e\psi,\e\Psi),(\zeta_1,\zeta_2)]=\mathcal{P}(\zeta_1,\zeta_2),
\end{eqnarray}
where
\begin{equation*}
 \begin{aligned}
 \mathcal{I}[(\e\psi,\e\Psi),(\zeta_1,\zeta_2)]&={\iiint_{\mn_1}}
 \bigg( \x a_1(y_1)\p_{y_1}\e\psi\p_{y_1}\zeta_1 +\x a_2(y_1)(\p_{y_2}\e\psi\p_{y_2}\zeta_1+\p_{y_3}\e\psi\p_{y_3}\zeta_1)\\
  &\qquad\qquad - \x a_3(y_1)\e\Psi\p_{y_1}\zeta_1+\p_{y_1}\e\Psi\p_{y_1}\zeta_2+
  \p_{y_2}\e\Psi\p_{y_2}\zeta_2+\p_{y_3}\e\Psi\p_{y_3}\zeta_2\\
&\qquad\qquad - \x a_3(y_1)\p_{y_1}\e\psi\zeta_2
  -\x a_4(y_1)\e\Psi\zeta_2\bigg)\de {\textbf y},\\
 \mathcal{P}(\zeta_1,\zeta_2)&=\iiint_{\mn_1}\bigg(\e H_1
  \p_{y_1}\zeta_1+
\sum_{i=2}^3\frac{y_i \e H_2}{|y^{\prime}|}\p_{y_i}\zeta_1
-\e H_4\zeta_2\bigg) \de{\textbf y}\\
&\quad-\iint_{\mn_2}\e H_1(L,|y^{\prime}|){\zeta_1(L,y^{\prime})}\de y_2 \de y_3.
  \end{aligned}\end{equation*}

\begin{lemma}\label{le-h2}
 Assume  that the background solution satisfies the condition \eqref{bck}. The linear boundary
 value problem \eqref{5-34} has a unique weak solution $ (\e\psi,\e\Psi)\in \left(H^1(\mn_1)\right)^2$ and  it satisfies
 \begin{equation}\label{5-38}
 \|(\e\psi,\e\Psi)\|_{H^1(\mn_1)}\leq \mc    \|(\e H_1,\e H_2,\e H_4)\|_{ C^{0}(\overline{\mn_1})}
 \end{equation}
for some positive constant  $\mc $   depending only on the data and $ \delta_{sub} $.
\end{lemma}
The proof is similar to Lemma \ref{le-h1}, so we omit the details.
\subsubsection{ The $C^{2,\alpha}$ estimate for the gravitational potential }\noindent
\par In this subsection, we   improve the regularity
of weak solution obtained in  Lemma \ref{le-h2}.
 In this subsection, we   improve the regularity
of weak solution obtained in  Lemma \ref{le-h2}.
\begin{proposition}\label{prop3} Assume  that the background solution satisfies the condition \eqref{bck}.
 There exists a constant $\e\alpha\in(0,1)$, such that for any $\alpha\in(0,\e\alpha)$,
 the weak solution  $ (\e \psi,\e\Psi)$ obtained in Lemma \ref{le-h2} satisfies
\begin{equation}\label{C^c}
	\|\e\psi\|_{C^{1,\alpha}(\overline{\mn_1})}
+\|\e\Psi\|_{C^{2,\alpha}(\overline{\mn_1})}
\leq \mc    \|(\e H_1,\e H_2,\e H_4)\|_{ C^{0,\alpha}(\overline{\mn_1})},
 \end{equation}
 where  $\mc $ is a positive constant depending only on the    data and  $(\delta_{sub},\alpha)$.
\end{proposition}
\begin{proof} The proof is divided into three steps.
\par { \bf Step 1. The $C^{0,\alpha}(\overline{\mn_1})$ estimates for $ (\e\psi,\e\Psi)$.}
\par In this step, we prove the $C^{0,\alpha}(\overline{\mn_1})$ regularity of $ (\e\psi,\e\Psi)$ for some $\alpha\in(0,\e \alpha) $ with $ \e \alpha\in(0,1) $.
For $ {\textbf y}_0  \in \overline{\mn_1}$ and $ \chi\in \mathbb{R } $ with $ 0<\chi<\frac{1}{10}\min\{1,L\} $, set
\begin{equation*}
  \begin{aligned}
  B_{\chi}({\textbf y}_0):=\{{\textbf y}_0\in \mathbb{R}^3:
  |{\textbf y}_0-{\textbf y}|<\chi\}, \quad D_{\chi}({\textbf y}_0):= B_{\chi}({\textbf y}_0)\cap \mn_1.\\
  \end{aligned}
 \end{equation*}
Since there exists  a constant $ \kappa\in(0,1/10) $ such that
 \begin{equation*}
 \kappa\leq \frac{|D_{\chi}({\textbf y}_0)|}{|B_{\chi}({\textbf y}_0)|}
 \leq \frac{1}{\kappa},
 \end{equation*}
 we follow the proof of \cite[Theorem 3.8]{HL11} to get
 \begin{equation}\label{5-45}
\begin{aligned}
\iint_{D_{\chi}({\textbf y}_0)}\bigg(|\n\e\psi|^2+|\n\e\Psi|^2\bigg)\de {\textbf y}\leq C\chi^{1+2\alpha}  \|(\e H_1,\e H_2,\e H_4)\|_{ C^{0}(\overline{\mn_1})}
 ^2
\end{aligned}
\end{equation}
for any $ {\textbf y}  \in \overline{\mn_1} $. Once \eqref{5-45} is derived,  \cite[Theorem 3.1]{HL11}  implies that  the following estimate holds:
\begin{equation}\label{5-44}
\|(\e\psi,\e\Psi)\|_{C^{0,\alpha}(\overline{\mn_1})}\leq  \mc  \|(\e H_1,\e H_2,\e H_4)\|_{ C^{0}(\overline{\mn_1})}.
 \end{equation}
\par Now, we prove \eqref{5-45} only for the case $ {\textbf y}_0  \overline{\Sigma_0}\cap\overline{\Sigma_w}$,   the other cases can be obtained  similarly. Let $ {\textbf y}_0  \overline{\Sigma_0}\cap\overline{\Sigma_w}$  and $ \vartheta\in \mathbb{R } $ with $ 0<\vartheta<\frac{1}{10}\min\{1,L\} $. Suppose that $\e\psi_0 $ and $\e\Psi_0$ are the weak solutions of the following  problems:
 \begin{equation}\label{5-46}
\begin{cases}
 \p_{y_1} (\x a_1({\textbf y}_0)\p_{y_1}\e\psi_0) + \x a_2({\textbf y}_0)(\p_{y_2}^2+\p_{y_3}^2)\e\psi_0
  =0, &\ \  {{\rm{in}}} \ \ D_{\vartheta}({\textbf y}_0),\\
 \e\psi_0(0,y^{\prime})=0, &\ \  {{\rm{on}}} \ \  \p D_{\vartheta}({\textbf y}_0)\cap\Sigma_{0},\\
 (y_2\p_{y_2}+y_3\p_{y_3})\e\psi_0(y_1,y^{\prime})=0,&\ \ {{\rm{on}}} \ \ \p D_{\vartheta}({\textbf y}_0)\cap\Sigma_{w},\\
 \e\psi_0(y_1,y^{\prime})=\e\psi, &\ \ {{\rm{on}}} \ \ \p D_{\vartheta}({\textbf y}_0)\cap \mn_1,
  \end{cases}
\end{equation}
and
 \begin{equation}\label{2-47}
\begin{cases}
 \Delta_{{\textbf y}} \e\Psi_0
  =0, &\ \  {{\rm{in}}} \ \ D_{\vartheta}({\textbf y}_0),\\
 \e\Psi_0(0,y^{\prime})=0, &\ \  {{\rm{on}}} \ \  \p D_{\vartheta}({\textbf y}_0)\cap\Sigma_{0},\\
 (y_2\p_{y_2}+y_3\p_{y_3})\e\Psi_0(y_1,y^{\prime})=0,&\ \ {{\rm{on}}} \ \ \p D_{\vartheta}({\textbf y}_0)\cap\Sigma_{w},\\
 \e\Psi_0(y_1,y^{\prime})=\e\Psi, &\ \ {{\rm{on}}} \ \ \p D_{\vartheta}({\textbf y}_0)\cap \mn_1.
  \end{cases}
\end{equation}
Then $(\e\psi_0,\e\Psi_0)$ satisfies
\begin{equation}\label{5-48}
\begin{aligned}
\iiint_{ D_{\vartheta}({\textbf y}_0)}\bigg(\x a_1({\textbf y}_0)\p_{y_1}\e\psi_0\p_{y_1}\xi_1 + \x a_2({\textbf y}_0)\sum_{j=2}^3\p_{y_j}\e\psi_0\p_{y_j}\xi_1 +\sum_{j=1}^3\p_{y_j}\e\Psi_0\p_{y_j}\xi_2\bigg)\de{\textbf y} =0,
\end{aligned}
\end{equation}
for any test function $\xi_i\in\{\xi_i\in H^1(D_{\vartheta}({\textbf y}_0)): \xi_i=0 \ {{\rm{on}}}\  \p D_{\vartheta}({\textbf y}_0) \cap(\mn_1\cup \Sigma_0)\} $ with $i=1,2$.
\par Let $ (\e\psi_p,\e\Psi_p)=(\e\psi,\e\Psi)-(\e\psi_0,\e\Psi_0) $. Then subtracting \eqref{5-48} from \eqref{5-34-a} with $(\zeta_1,\zeta_2)=(\xi_1,\xi_2)$ yields
\begin{equation}\label{5-49}
\begin{aligned}
&\iiint_{ D_{\vartheta}({\textbf y}_0)}\bigg( \x a_1({\textbf y}_0)\p_{y_1}\e\psi_p\p_{y_1}\xi_1 + \x a_2({\textbf y}_0)\sum_{j=2}^3\p_{y_j}\e\psi_p\p_{y_j}\xi_1+
\sum_{j=1}^3\p_{y_j}\e\Psi_p\p_{y_j}\xi_2\bigg)\de {\textbf y}=R_1+R_2,\\
\end{aligned}
\end{equation}
where
\begin{equation*}
\begin{aligned}
R_1&=\iiint_{ D_{\vartheta}({\textbf y}_0)}\bigg((\x a_1({\textbf y}) -\x a_1({\textbf y}_0))\p_{y_1}\e\psi\p_{y_1}\xi_1 + (\x a_2({\textbf y})-\x a_2({\textbf y}_0))\sum_{j=2}^3\p_{y_j}\e\psi\p_{y_j}\xi_1\\
&\qquad\qquad\quad \ \ -\x a_3(y_1)\e\Psi\p_{y_1}\xi_1-\x a_3(y_1)\p_{y_1}\e\psi\xi_2-\x a_4(y_1)\e\Psi\xi_2\bigg)\de {\textbf y},\\
R_2&=\iiint_{D_{\vartheta}({\textbf y}_0)}\bigg(\e H_1
  \p_{y_1}\xi_1+
\sum_{i=2}^3\frac{y_i\e H_2}{|y^{\prime}|}\p_{y_i}\xi_1
-\e H_4\xi_2 \bigg)\de {\textbf y}.\\
\end{aligned}
\end{equation*}
By using  the  H\"{o}lder inequality  and the Poincar\'{e} inequality, $R_1$ can be estimated as follows:
\begin{equation}\label{5-50}
\begin{aligned}
&R_1\leq C\vartheta \bigg(\iiint_{D_{\vartheta}({\textbf y}_0)}
\bigg(|\n \e\psi|^2+|\n \e\Psi|^2\bigg)\de {\textbf y}\bigg)^{\frac12}\bigg(\iiint_{D_{\vartheta}({\textbf y}_0)}
\bigg(|\n \xi_1|^2+|\n \xi_2|^2\bigg)\de {\textbf y}\bigg)^{\frac12}.
\end{aligned}
\end{equation}
Next, one can employ  H\"{o}lder inequality, the trace theorem  and the Poincar\'{e} inequality  to obtain
\begin{equation}\label{5-51}
\begin{aligned}
R_2\leq C\vartheta^{\frac32} \|(\e H_1,\e H_2,\e H_4)\|_{ C^{0}(\overline{\mn_1})}
\bigg(\iiint_{D_{\vartheta}({\textbf y}_0)}
\bigg(|\n \xi_1|^2+|\n \xi_2|^2\bigg)\de {\textbf y}\bigg)^{\frac12}.
\end{aligned}
\end{equation}
\par Taking the test function $ (\xi_1,\xi_2)=(\e\psi_p,\e\Psi_p) $ to \eqref{5-49} and combining \eqref{5-38} and \eqref{5-50}-\eqref{5-51}  lead to
\begin{equation}\label{2-52}
\iiint_{D_{\vartheta}({\textbf y}_0)}
\bigg(|\n \e\psi_p|^2+|\n \e\Psi_p|^2\bigg)\de {\textbf y}\leq C\vartheta^{2} \|(\e H_1,\e H_2,\e H_4)\|_{ C^{0}(\overline{\mn_1})}
^2.
 \end{equation}
 Furthermore,  one can adjust  the proof of   \cite[Lemma 4.12]{HL11} to show that there exist two constants $\e\alpha\in(0,1)$ and $\e C>0$ depending only on the data such that whenever $0<\chi\leq \vartheta$, $(\e\psi_0,\e\Psi_0)$ satisfies
 \begin{equation}\label{2-53}
 	\iiint_{D_{\chi}({\textbf y}_0)}
 	\bigg(|\n \e\psi_0|^2+|\n \e\Psi_0|^2\bigg)\de  {\textbf y}\leq \e C\bigg(\frac{\chi}{\vartheta}\bigg)^{1+2\e\alpha}
 \iiint_{D_{\vartheta}({\textbf y}_0)}\bigg(|\n \e\psi_0|^2+|\n \e\Psi_0|^2\bigg)\de  {\textbf y}.
 \end{equation}
 Therefore, there holds
 \begin{equation}\label{2-54}
 \begin{aligned}
 \iiint_{D_{\chi}({\textbf y}_0)}
 	\bigg(|\n \e\psi|^2+|\n \e\Psi|^2\bigg)\de  {\textbf y}
 &\leq  C\bigg(\frac{\chi}{\vartheta}\bigg)^{1+2\e\alpha}
 \iiint_{D_{\vartheta}({\textbf y}_0)}\bigg(|\n \e\psi|^2+|\n \e\Psi|^2\bigg)\de  {\textbf y}\\
 &\quad+C\vartheta^{2} \|(\e H_1,\e H_2,\e H_4)\|_{ C^{0}(\overline{\mn_1})}
 ^2.
\end{aligned}
\end{equation}
 Finally, for both the cases $1+2\e\alpha\leq 2$ and $1+2\e\alpha> 2$, one can follow from   \cite[Lemmas 3.3 and3.4]{HL11} to find a constant $\alpha\in(0,\e \alpha) $   such that the following estimate holds:
 \begin{equation*}
\begin{aligned}
\iint_{D_{\chi}({\textbf y}_0)}\bigg(|\n\e\psi|^2+|\n\e\Psi|^2\bigg) \de  {\textbf y}\leq \mc\chi^{1+2\alpha}  \|(\e H_1,\e H_2,\e H_4)\|_{ C^{0}(\overline{\mn_1})}
^2.
\end{aligned}
\end{equation*}
\par { \bf Step 2. The $C^{1,\alpha}(\overline{\mn_1})$ estimates for $ (\e\psi,\e \Psi)$.}
\par In order to further establish uniform $C^{1,\alpha}$ estimate of $\e\psi$,  one can view
the system \eqref{5-34} as two individual elliptic equations by leaving only the principal term on
the left-hand side of the equations. By choosing $\zeta_2=0 $ in \eqref{5-34-a},  $ \e \psi$ can be regarded as a weak solution to the problem
\begin{equation}\label{5-55}
\begin{cases}
\begin{aligned}
&\p_{y_1} (\x a_1(y_1)\p_{y_1}\e\psi) + \x a_2(y_1)(\p_{y_2}^2+\p_{y_3}^2)\e\psi\\
&=\p_{y_1}({\e H_1}+\x a_3(y_1)\e\Psi)+
\sum_{i=2}^3\p_{y_i}\bigg(\frac{y_i{\e H_2}}
{|y^{\prime}|}\bigg),\ \ &{{\rm{in}}} \  \ \mn_1,\\
&\e\psi(0,y^{\prime})=0,\ \ &{{\rm{on}} }\  \ \Sigma_0,\\
&\p_{y_1}\e\psi(L,y^{\prime})=0,  \ \ &{{\rm{on}}} \  \ \Sigma_L,\\
&(y_2\p_{y_2}+y_3\p_{y_3})\e\psi(y_1,y^{\prime})
=0,  \ \ &{{\rm{on}}} \  \ \Sigma_w.\\
\end{aligned}
\end{cases}
\end{equation}
By  using the reflection method with respect to $ \Sigma_0$ and $\Sigma_L$  and adjusting  Step 2  in \cite[Lemma 3.6]{BDX16}, one gets
\begin{equation}\label{5-56}
\|\e\psi\|_{C^{1,\alpha}(\overline{\mn_1})}\leq  \mc \|(\e H_1,\e H_2,\e\Psi)\|_{ C^{0,\alpha}(\overline{\mn_1})}
 \end{equation}
 for some constant $\mc>0$  depending only on the    data and  $(\delta_{sub},\alpha)$.
 {\par Taking $\zeta_1=0$ in} \eqref{5-34-a},
 $ \e \Psi$ can be regarded as a weak solution of the problem
\begin{equation}\label{5-57}
\begin{cases}
\begin{aligned}
&\Delta_{{\textbf y}} \e\Psi{+ \x a_4}(y_1)\e\Psi =\e H_4-\x a_3(y_1)\p_{y_1}\e\psi, &{\rm{in}} \  \ \mn_1,\\
&  \e\Psi(0,y^{\prime})=0,\ \ &{\rm{on}} \  \ \Sigma_0,\\
&  \e\Psi(L,y^{\prime})=0, \ \ &{\rm{on}} \  \ \Sigma_L,\\
& (y_2\p_{y_2}+y_3\p_{y_3})\e\Psi(y_1,y^{\prime})
=0,\ \ &{\rm{on}} \  \ \Sigma_w.\\
\end{aligned}
\end{cases}
\end{equation}
Near the nozzle wall $r=1$, we write \eqref{5-57} in
divergence form. Since $\p_r\Psi(x,1)=0$, we extend $\Psi$
by setting $\Psi^e(x,r)=\Psi(x,2-r)$ for $1<r<3/2$. We also
 extend  the right-hand side in the
same way. The corner estimates then follow from the Schauder
estimates on the flat Dirichlet boundaries $x=0$ and $x=L$.
Away from the wall, we use the standard Schauder estimates
in Cartesian coordinates. Therefore, there holds
\begin{equation}\label{4-75-es}
\|\e \Psi\|_{C^{1,\alpha}(\overline{\mn_1}
)}\leq \mc\bigg(\|\e H_4\|_{C^{0,\alpha}(\overline{\mn_1}
)}+\|\e\psi\|_{C^{1,\alpha}(\overline{\mn_1})}\bigg).
\end{equation}
  This, together with \eqref{5-44} and \eqref{5-56}, yields that
\begin{equation*}
\|(\e\psi,\e\Psi)\|_{C^{1,\alpha}(\overline{\mn_1}
)}\leq \mc\|(\e H_1,\e H_2,\e H_4)\|_{ C^{0,\alpha}(\overline{\mn_1})},
\end{equation*}
where  $\mc>0$  is a constant depending only on the    data and $\alpha $. With the estimates \eqref{4-37-1} and \eqref{4-37-2} in Lemma \ref{le-es}, there holds
\begin{equation}\label{4-37-3-30-es}
	\|\psi\|_{C^{1,\alpha}(\overline{\mn})}
+\|\Psi\|_{C^{1,\alpha}(\overline{\mn})}
\leq \mc    \|( \e H_1,\e H_2,\e H_4)\|_{ C^{0,\alpha}(\overline{\mn})}.
 \end{equation}
 \par { \bf Step 3. The $C^{2,\alpha}(\overline{\mn_1})$ estimate for $ \e\Psi$.}
 \par To obtain the   $C^{2,\alpha}(\overline{\mn})$  estimate up to the boundary, set
$$   \mn_{in}=\{(x,r):0<x<L, \ 1/2<r<1 \}. $$
  Then we rewrite \eqref{5-57} in $\mn_{in} $  as
\begin{equation}\label{5-57-e}
\begin{cases}
\begin{aligned}
&\p_x^2\Psi+\p_r^2\Psi{+ \x a_4}(x)\Psi =\mh_4:=\e H_4-\x a_3(x){\p_x\psi-\frac{\p_r\Psi}r},  \ \ {\rm{in}} \  \ \mn_{in},\\
&  \Psi(0,r)= \Psi(L,r)=0,\ \ r\in[1/2,1],\\
& \p_r\Psi(x,1)=0,\qquad \quad\ \ x\in[0,L].\\
\end{aligned}
\end{cases}
\end{equation}
     It is easy to see that $ \mh_4\in C^{0,\alpha}(\overline{\mn_{in}})$. Thus  we extend $\Psi$ and $ \mh_4$ as follows:
\begin{equation*}
(\Psi^e,  \mh_4^e)(x,r)=\begin{cases}
(\Psi,  \mh_4)(x,r), \ &{{\rm{for}}}\ \ 1/2<r<1,\\
(\Psi,  \mh_4)(x,2-r), \ &{{\rm{for}}}\ \ 1<r<3/2.\\
\end{cases}
\end{equation*}
 Then  $
\Psi^e(x,r) $ satisfies
\begin{equation}\label{2-58-ex}
\begin{cases}
\begin{aligned}
&\p_x^2\Psi^e+\p_r^2\Psi^e{+ \x a_4}(x)\Psi^e =\mh_4^e,  \ \ {\rm{in}} \  \ \mn_{in}^e=(0,L)\times (1/2,3/2),\\
&  \Psi^e(0,r)= \Psi^e(L,r)=0,\ \ r\in[1/2,3/2].\\
\end{aligned}
\end{cases}
\end{equation}
    For a connected domain $   \mn_{1,in}=\{(x,r):0<x<L, \ 3/4<r<5/4 \}\subset \mn_{in}^e$, by the Schauder interior estimate  \cite[Theorem 6.2]{GT98} and boundary estimate \cite[Lemma 6.5]{GT98}, one derives
\begin{equation}\label{2-q}
\begin{aligned}
\|\Psi^e\|_{C^{2,\alpha}(\overline{ \mn_{1,in}})}\leq  {\mc\left(\|\mh_4^e\|_{C^{0,\alpha}(\overline{\mn_{in}^e})}+\|\Psi^e\|_{C^0(\overline{\mn_{in}^e})}\right)}.
\end{aligned}
\end{equation}
This  estimate  shows  the $ C^{2,\alpha} $ estimate up to the  corners $(0,1)$ and $(L,1)$. Away from two corners, we have the standard Schauder interior and boundary estimates for the problem \eqref{5-57}.
 Therefore, there holds
\begin{equation}\label{5-59}
\begin{aligned}
\|\Psi\|_{C^{2,\alpha}(\overline{
\mn})}\leq  \mc \|( \e H_1,\e H_2,\e H_4)\|_{ C^{0,\alpha}(\overline{\mn})}.
\end{aligned}
\end{equation}
 This, together with  \eqref{4-37-3-30-es}, yields that
\begin{equation}\label{4-37-3-3}
	\|\psi\|_{C^{1,\alpha}(\overline{\mn})}
+\|\Psi\|_{C^{2,\alpha}(\overline{\mn})}
\leq \mc    \|( \e H_1,\e H_2,\e H_4)\|_{ C^{0,\alpha}(\overline{\mn})}.
 \end{equation}
\end{proof}
\subsubsection{ The $C^{2,\alpha}$ estimate for the velocity field }\noindent
\par It follows from  \eqref{5-f}, \eqref{5-31-a}, \eqref{5-32-a}, {\eqref{5-29}, \eqref{5-37}, and \eqref{4-37-3-3}} that
\begin{equation*}
\bar W_1=\p_x\psi+\p_r \phi, \ \bar W_2=\p_r\psi-\p_x \phi,\ W_6=\Psi+ \bigg(\frac{L-x}{L}\Phi_{en}+ \frac{x}{L} (\Phi_{ex}-\bar\Phi(L))\bigg)
\end{equation*}
satisfy
 \begin{equation}\label{5-60}
\begin{aligned}
\|(\bar W_1,\bar W_2)\|_{C^{0,\alpha}({\overline{\mn}})}+
\|W_6\|_{C^{2,\alpha}({\overline{\mn}})}
 \leq \mc \bigg(\|( H_1, H_2, H_4)\|_{C^{0, \alpha}(\overline\mn)}+\| H_3\|_{C^{1, \alpha}(\overline\mn)}+\sigma_v\bigg).
\end{aligned}
\end{equation}
Next, we derive the $C^{2,\alpha}(\overline{\mn})$ estimates for $(\bar W_1,\bar W_2)$. It follows from \eqref{5-25} that
$ \bar W_1 $ satisfies the following elliptic equation:
\begin{equation}\label{5-62}
\begin{cases}
\begin{aligned}
&\p_x \bigg(\frac{\p_x(r\x a_1\bar W_1)}{\x a_2}\bigg) +\p_r(r\p_r \bar W_1)
=\p_x\bigg({\frac{1}{\x a_2}\bigl(\p_x(r \bar H_1+r\x a_3\Psi)+\p_r(r \bar H_2)\bigr)\bigg)}-\p_r(r \bar H_3)\ \ &{\rm{in}} \  \ \mn,\\
&\p_x (\x a_1\bar W_1)(0,r)=\p_x(\bar H_1+\x a_3\Psi)(0,r)+\frac{\p_r(r\bar H_2)(0,r)}{r}, &{\rm{on}} \  \ \Gamma_0,\\
&\bar W_1(L,r)=0,  &{\rm{on}} \  \ \Gamma_L,\\
&\p_r\bar W_1(x,0)=0, \ \ &{\rm{on}} \  \ \Gamma_a,\\
&\p_r\bar W_1(x,1)=0, \ \ &{\rm{on}} \  \ \Gamma_w.\\
\end{aligned}
\end{cases}
\end{equation}
Similar to \eqref{5-34}, we  deal with the singularity near $ r= 0$ by rewriting the problem \eqref{5-62} in the three dimensional
setting again.  Set $  \mw_1({\textbf y})
=\bar W_1(y_1,|y^{\prime}|) $. Then \eqref{5-62} is transformed into
\begin{equation}\label{2-63}
\begin{cases}
\begin{aligned}
&\p_{y_1} \bigg(\frac{\p_{y_1}(\x a_1\mw_1)}{\x a_2}\bigg) +\sum_{i=2}^3\p_{y_i}^2 \mw_1=\mh_1(y_1,|y^{\prime}|),\ \ &{\rm{in}} \  \ \mn_1,\\
&{\p_{y_1}(\x a_1 \mw_1)}(0,|y^{\prime}|)=\mh_2(0,|y^{\prime}|), &{\rm{on}} \  \ \Sigma_0,\\
&\mw_1(L,|y^{\prime}|)=0,  &{\rm{on}} \  \ \Sigma_L,\\
&(y_2\p_{y_2}+y_3\p_{y_3})\mw_1(y_1,|y^{\prime}|)=0, \ \ &{\rm{on}} \  \ \Sigma_w,\\
\end{aligned}
\end{cases}
\end{equation}
where
\begin{equation*}
\begin{aligned}
\mh_1(y_1,|y^{\prime}|)&=\p_{y_1}\bigg(\frac1{\x a_2}\bigg({\p_{y_1}( \bar H_1+\x a_3\Psi)+\sum_{i=2}^3\p_{y_i}\bigg({\frac{y_i \bar H_2}{|y^{\prime}|}\bigg)}\bigg)\bigg)-\sum_{i=2}^3\p_{y_i}}\bigg(\frac{y_i \bar H_3}{|y^{\prime}|}\bigg),\\
\mh_2(y_1,|y^{\prime}|)&=\p_{y_1}(\bar H_1+\x a_3\Psi)+\sum_{i=2}^3\p_{y_i}\bigg(\frac{y_i \bar H_2}{|y^{\prime}|}\bigg).
\end{aligned}
\end{equation*}
By the   compatibility conditions in \eqref{1-t-2-ax}  and \eqref{5-22}, one has
\begin{equation}\label{2-n}
\begin{cases}
 \bar H_2(x,0)=
\bar H_3(x,0)= \p_r  \bar H_1(x,0)=\p_r^2 \bar H_2(x,0)=0,&x\in[0,L]\\
 \bar H_2(x,1)=
\bar H_3(x,1)=
 \p_r  \bar H_1(x,1)=\p_r^2\bar H_2(x,1)+\p_r\bar H_2(x,1)=0, \ \ &x\in[0,L].
\end{cases}
\end{equation}
  These yield $ \p_r \mh_2(x,1)=0 $ for any $x\in[0,L]$. With the estimates  {\eqref{4-37-2}, \eqref{5-64}, and \eqref{5-65}} in Lemma \ref{le-es},  $\mh_1 $ and  $\mh_2 $ satisfy the following estimate:
\begin{equation}\label{5-67}
\|\mh_1
\|_{C^{0,\alpha}(\overline{\mn_1})}+\|\mh_2
\|_{C^{1,\alpha}(\overline{\mn_1})} \leq C\bigg(\| (\bar H_1,\bar H_2,\Psi)
\|_{C^{2,\alpha}(\overline{\mn})}+\| \bar H_3
\|_{C^{1,\alpha}(\overline{\mn})}\bigg).
\end{equation}
  Then one can apply  the Schauder estimate in \cite[Theorem 4.6]{LG13}
 to derive  that
 \begin{equation}\label{4-88}
 \|\mw_1\|_{C^{1,\alpha}(\overline{\mn_1}
)}\leq \mc\left(\|\mh_1
\|_{C^{0,\alpha}(\overline{\mn_1})}+\|\mh_2
\|_{C^{1,\alpha}(\overline{\mn_1})}+\|\mw_1\|_{C^0(\overline{\mn_1})}\right).
\end{equation}
 To derive the $ C^{2,\alpha}(\overline{\mn}) $ estimate for $ \bar W_1 $,  we  adapt  the  arguments as in {\bf Step 3} of Proposition \ref{prop3} to rewrite \eqref{5-62}. By  utilizing the method of reflection with respect to $\Gamma_w $ and  the Schauder interior estimate  \cite[Theorem 6.2]{GT98} and boundary estimate \cite[Lemma 6.26]{GT98},  the $C^{2,\alpha}$ estimate near the  corners $(0,1)$ and $(L,1)$ can be derived.
Away from the two corners, we have the standard Schauder interior and boundary estimates for the problem \eqref{2-63}. Thus one can conclude
that
\begin{equation}\label{5-72}
\|\bar W_1\|_{C^{2,\alpha}(\overline{\mn})}\leq \mc\bigg(\| (\bar H_1,\bar H_2)
\|_{C^{2,\alpha}(\overline{\mn})}+\| \bar H_3
\|_{C^{1,\alpha}(\overline{\mn})}+\| \bar H_4
\|_{C^{0,\alpha}(\overline{\mn})}+\sigma_v\bigg).
\end{equation}
\par After we have obtained $\bar W_1$, $\bar W_2$ will be determined by the following system:
\begin{equation}\label{5-73}
\begin{cases}
\p_r (r\x a_2 \bar W_2)
=\p_x(-r\x a_1\bar W_1+r \bar H_1{+r\x a_3\Psi)}+\p_r(r \bar H_2),&{\rm{in}} \  \ \mn,\\
\p_x \bar W_2=\p_r \bar W_1+\bar H_3,&{\rm{in}} \  \ \mn,\\
\bar W_2(0,r)=0, &{\rm{on}} \  \ \Gamma_0,\\
\bar W_2(x,0)=0, \ \ &{\rm{on}} \  \ \Gamma_a,\\
 \bar W_2(x,1)=0, \ \ &{\rm{on}} \  \ \Gamma_w.\\
\end{cases}
\end{equation}
 Integrating the first equation of \eqref{5-73} from $0$
to $r$ and using $\bar W_2(x,0)=0$, we obtain
\begin{equation}\label{5-74}
\begin{aligned}
\bar W_2(x,r)
&=\frac{1}{\x a_2(x)r}\int_0^r
\bigg(\p_x\big(-s\x a_1(x)\bar W_1(x,s)
+s\bar H_1(x,s)+s\x a_3(x)\Psi(x,s)\big)\\
&\qquad\qquad\quad\quad
+\p_s(s\bar H_2(x,s))\bigg)\de s,
\quad (x,r)\in\mn.
\end{aligned}
\end{equation}
Since $\bar H_2(x,0)=0$ for $x\in[0,L]$, we set
\begin{equation*}
\begin{aligned}
J(x,r)
&=\frac{1}{\x a_2}
\p_x(-\x a_1\bar W_1+\bar H_1+\x a_3\Psi)
+\frac{1}{\x a_2}
\bigg(\p_r\bar H_2+\frac{\bar H_2}{r}\bigg)\\
&=\frac{1}{\x a_2}
\p_x(-\x a_1\bar W_1+\bar H_1+\x a_3\Psi)
+\frac{1}{\x a_2}
\bigg(\p_r\bar H_2
+\int_0^1\p_r\bar H_2(x,sr)\de s\bigg).
\end{aligned}
\end{equation*}
Then \eqref{5-74} can be rewritten as
\begin{equation}\label{5-76}
\bar W_2(x,r)
=\frac{1}{r}\int_0^r sJ(x,s)\de s
=r\int_0^1 tJ(x,tr)\de t.
\end{equation}
Differentiating \eqref{5-76} with respect to $r$ gives
\begin{equation*}
\begin{aligned}
\p_r\bar W_2(x,r)
&=J(x,r)-\frac{1}{r^2}\int_0^r sJ(x,s)\de s
=J(x,r)-\int_0^1 tJ(x,tr)\de t.
\end{aligned}
\end{equation*}
Then one has
\begin{equation*}
\begin{aligned}
\|\p_r\bar W_2\|_{C^{1,\alpha}(\overline{\mn})}
\leq \mc\|J\|_{C^{1,\alpha}(\overline{\mn})}
\leq \mc\bigg(
\|\bar W_1\|_{C^{2,\alpha}(\overline{\mn})}
+\|(\bar H_1,\bar H_2,\Psi)\|_{C^{2,\alpha}(\overline{\mn})}
\bigg).
\end{aligned}
\end{equation*}
Combining this estimate with the second equation
in \eqref{5-73} and \eqref{5-72} yields
\begin{equation}\label{5-75}
\begin{aligned}
\|\bar W_2\|_{C^{2,\alpha}(\overline{\mn})}
&\leq \mc\bigg(
\|\bar W_1\|_{C^{2,\alpha}(\overline{\mn})}
+\|(\bar H_1,\bar H_2,\Psi)\|_{C^{2,\alpha}(\overline{\mn})}
+\|\bar H_3\|_{C^{1,\alpha}(\overline{\mn})}
\bigg)\\
&\leq \mc\bigg(
\|(\bar H_1,\bar H_2)\|_{C^{2,\alpha}(\overline{\mn})}
+\|\bar H_3\|_{C^{1,\alpha}(\overline{\mn})}
+\|\bar H_4\|_{C^{0,\alpha}(\overline{\mn})}
+\sigma_v\bigg).
\end{aligned}
\end{equation}
\par Next, we verify the compatibility conditions for
$\bar W_2$ on $\Gamma_w$ and $\Gamma_a$.
Differentiating the first equation in \eqref{5-73}
with respect to $r$ and evaluating it at $r=1$,
together with \eqref{2-n} and the homogeneous
conditions in \eqref{5-25} and \eqref{5-62}, gives
\begin{equation}\label{2-r}
\p_r^2\bar W_2(x,1)+\p_r\bar W_2(x,1)=0,
\quad x\in[0,L].
\end{equation}
Note that
\[
\p_r\bar W_1(x,0)=\p_r\Psi(x,0)
=\p_r\bar H_1(x,0)=\p_r^2\bar H_2(x,0)=0,
\quad x\in[0,L].
\]
By \eqref{2-n} and the boundary conditions on $\Gamma_a$
in \eqref{5-25} and \eqref{5-62}, it follows from
the definition of $J$ that
\[
\p_r J(x,0)=0,\quad x\in[0,L].
\]
Differentiating the expression for $\p_r\bar W_2$
with respect to $r$ gives
\[
\p_r^2\bar W_2(x,r)
=\p_r J(x,r)-\int_0^1 t^2\p_r J(x,tr)\de t.
\]
Consequently, it holds that
\[
\p_r^2\bar W_2(x,0)
=\frac{2}{3}\p_r J(x,0)=0,
\quad x\in[0,L].
\]
    Collecting the estimates \eqref{5-72} and \eqref{5-75} together with the expressions of $\bar W_1 $  and $\bar H_i $ yields that
   \begin{equation}\label{5-77}
\begin{aligned}
\|(W_1,W_2)\|_{C^{2,\alpha}(\overline{\mn})}
&\leq  C\bigg( \|( H_1, H_2, H_4)\|_{C^{2, \alpha}(\overline\mn)}+\| H_3\|_{C^{1, \alpha}(\overline\mn)}+\sigma_v\bigg).
\end{aligned}
\end{equation}
Moreover, $(W_1,W_2)$ satisfy the following compatibility conditions:
\begin{equation}\label{5-78}
\begin{cases}
\p_r W_1(x,0)=W_2(x,0)=\p_r^2 W_2(x,0)=0, &x\in[0,L], \\
\p_r W_1(x,1)=
 W_2(x,1)=\p_r^2 W_2(x,1)+\p_r W_2(x,1)=0,&x\in[0,L].
\end{cases}
\end{equation}
\subsection{ Nonlinear stability of subsonic flows with  self-gravitation in $\mn$}\noindent
 \par {So far}, for any given  $\h{{\bf W}}\in \ma  $, we have obtained a new ${{\bf W}} $ to the problem \eqref{5-7} and  \eqref{5-21}. It follows from  \eqref{5-18}, \eqref{5-23}, {\eqref{5-60} and \eqref{5-77}} that ${{\bf W}} $ satisfies
  \begin{equation}\label{5-100}
 ||{\bf W}||_{C^{2,\alpha}(\overline\mn)}\leq \mc_3^\flat (\delta^2+\delta\sigma_v+\sigma_v
),
\end{equation}
where $ \mc_3^\flat $ is a constant depending  only on the    data and $ (\delta_{sub},\alpha) $. Define a map $ \mathfrak{P} $ as follows
\begin{equation}\label{5-101}
\mathfrak{P}(\h{{\bf W}})={{\bf W}}
\ \ {\rm{ for }} \ \ \h{{\bf W}}\in \ma.
\end{equation}
  Let $$\sigma_0^\flat=\frac{1}{2\left(2(\mc_3^\flat)^2+\mc_3^\flat+1\right)} \ \ {\rm{and}} \ \ \delta= 2\mc_3^\flat\sigma_v.$$ Then if $ \sigma_v\leq \sigma_0^\flat $, one has
\begin{equation*}
\begin{aligned}
 ||{\bf W}||_{C^{2,\alpha}(\overline\mn)}\leq \delta. \end{aligned}
\end{equation*}
Hence $ \mathfrak{P} $ maps $ \ma $ into itself.
\par Next, we will show that $ \mathfrak{P} $ is a
  contraction mapping in $ \ma $. Let ${\h{{\bf W}}^{i}\in \ma}$,  $ i=1,2 $, define $ {{\bf W}}^{i}=\mathfrak{P}(\h{{\bf W}}^{i}) $ and set
\begin{equation*}
\h{{\bf Z}}= \h{{\bf W}}^{1}-\h{{\bf W}}^{2},\quad
{{\bf Z}}= {{\bf W}}^{1}-{{\bf W}}^{2}.
\end{equation*}
It follows from \eqref{5-7} that $(Z_3,Z_4,Z_5) $ satisfies
\begin{equation}\label{5-7-d}
\begin{cases}
\begin{aligned}
&\bigg(\p_x + \frac{\h W_2}{\bar u+\h W_1} \p_r\bigg)(r Z_3)=\bigg(\frac{\h W_2^1}{\bar u+\h W_1^1}-\frac{\h W_2^2}{\bar u+\h W_1^2}\bigg)\p_r(rW_3^2), &{\rm{in}} \ \ \mn,\\
&\bigg(\p_x + \frac{\h W_2}{\bar u+\h W_1} \p_r\bigg)Z_4=\bigg(\frac{\h W_2^1}{\bar u+\h W_1^1}-\frac{\h W_2^2}{\bar u+\h W_1^2}\bigg)\p_rW_4^2,&{\rm{in}} \ \ \mn,\\
&\bigg(\p_x + \frac{\h W_2}{\bar u+\h W_1} \p_r\bigg)Z_5=\bigg(\frac{\h W_2^1}{\bar u+\h W_1^1}-\frac{\h W_2^2}{\bar u+\h W_1^2}\bigg)\p_rW_5^2,&{\rm{in}} \ \ \mn,\\
&Z_3(0,r)=Z_4(0,r)=Z_5(0,r)=0, &{\rm{on}} \ \ \Gamma_0.
\end{aligned}
\end{cases}
\end{equation}
By the characteristic method, there holds
\begin{eqnarray}\label{5-84-d}
\|(Z_3,Z_4,Z_5)\|_{C^{1,\alpha}(\overline\mn)}  \leq \mc_4^\flat\|{\bf W}^2\|_{C^{2,\alpha}(\overline \mn)} \|\hat{{\bf Z}}\|_{C^{1,\alpha}(\overline\mn)}
\leq \mc_4^\flat\delta \|\hat{{\bf Z}}\|_{C^{1,\alpha}(\overline\mn)}.
\end{eqnarray}
Next, it follows from \eqref{5-21} that $(Z_1,Z_2,Z_6) $ satisfies
\begin{equation}\label{5-21-d}
\begin{cases}
\begin{aligned}
&\p_x (r\x a_1(x)Z_1) + \p_r (r\x a_2(x)Z_2)-\p_x (r\x a_3(x)Z_6)\\
&=\p_x (rH_1^1-rH_1^2)+\p_r (rH_2^1-rH_2^2),&{\rm{in}} \  \ \mn,\\
&\p_x Z_2-\p_r Z_1= H_3^1-H_3^2,&{\rm{in}} \  \ \mn,\\
&\bigg(\p_x^2+\p_r^2+\frac1r\p_r\bigg) Z_6+\bar a_3(x)Z_1+\bar a_4(x)Z_6=H_4^1-H_4^2 ,&{\rm{in}} \  \ \mn,\\
&Z_2(0,r)= Z_6(0,r)= 0,\qquad \quad &{\rm{on}} \  \ \Gamma_0,\\
&Z_1(L,r)= Z_6(L,r)= 0,\ \ &{\rm{on}} \  \ \Gamma_L,\\
&Z_2(x,0)=\p_r Z_6(x,0)=0,\ \ &{\rm{on}} \  \ \Gamma_a,\\
& Z_2(x,1)= \p_r Z_6(x,1)=0,\ \ &{\rm{on}} \  \ \Gamma_w,\\
\end{aligned}
\end{cases}
\end{equation}
where $ H_j^i$ ($ i=1,2$, $ j=1,2,3,4$) are defined as in \eqref{5-21}  with $(\hat W_1,\hat W_2, W_3,W_4,W_5,\hat W_6)$ replaced by  $(\hat W_1^i,\hat W_2^i, W_3^i,W_4^i,W_5^i,\hat W_6^i)$. By similar analysis  in Subsection \ref{4-2-ell},  there holds
\begin{equation}\label{6-86}
\begin{aligned}
\|(Z_1,Z_2,Z_6)\|_{C^{1,\alpha}(\overline{\mn})}
&\leq  \mc_4^\flat\bigg( \|( H_1^1, H_2^1, H_4^1)-( H_1^2, H_2^2, H_4^2)\|_{C^{1, \alpha}(\overline\mn)}+\| H_3^1-H_3^2\|_{C^{0, \alpha}(\overline\mn)}\bigg)\\
&\leq \mc_4^\flat\delta \|\hat{{\bf Z}}\|_{C^{1,\alpha}(\overline\mn)}.
		\end{aligned}
\end{equation}
The above estimate constant $\mc_4^\flat>0$ depends only on the    data and $ (\delta_{sub},\alpha) $. Collecting all the above  estimates leads to
\begin{eqnarray}\label{contraction}
\|{\bf Z}\|_{C^{1,\alpha}(\overline\mn)}\leq 2 \mc_4^\flat\delta\|\hat{{\bf Z}}\|_{C^{1,\alpha}(\overline\mn)}.
\end{eqnarray}
Setting $$\sigma_1^\flat=\min\left\{\sigma_0^\flat, \frac{1}{12\mc_3^\flat\mc_4^\flat}\right\}. $$ Then for any $\sigma_v\leq \sigma_1^\flat$, $2\mc_4^\flat\delta= 4\mc_3^\flat\mc_4^\flat\sigma_v\leq \frac13$, hence the mapping $\mathfrak{P}$ is a contraction mapping with respect to $C^{1,\alpha}$ norm   so that there exists a unique fixed point   $ {\bf W}\in \ma$. The proof of Theorem \ref{th2} is completed.
\par {\bf Data availability.} No data was used for the research described in the article.
\par {\bf Conflict of interest.} This work does not have any conflicts of interest.
\par {\bf Declaration of AI-assisted tools.} During the preparation of the present paper, the author independently developed the proof framework, performed all mathematical calculations underlying the proofs, and wrote the initial draft. The AI tool (GPT 6.1-Sol) was used primarily during revision to improve grammar and exposition, clarify selected proof details, and identify possible errors. The author takes full responsibility for the accuracy, originality, and integrity of the paper.

 \end{document}